\documentclass[11pt]{article}
\usepackage[top=0.75in, bottom=1in, left=3cm, right=3cm]{geometry}
\usepackage[nosort]{cite}

\usepackage{amssymb,amsfonts,amsmath,amsthm}
\allowdisplaybreaks[4]
\usepackage{esint}
\usepackage{braket}
\usepackage{extarrows}
\usepackage{tensor}
\usepackage{bm}
\usepackage[shortcuts]{extdash}
\usepackage{mathrsfs}
\usepackage{dsfont}
\everymath{\displaystyle}
\usepackage{tikz-cd}
\usepackage{thm-restate}

\usepackage[colorlinks=true,linkcolor=black,citecolor=black,CJKbookmarks=true]{hyperref}
\usepackage{enumitem}

\usepackage{thmtools}
\declaretheoremstyle[
bodyfont=\itshape
]{mystyle}
\declaretheorem[style=mystyle,name=Theorem]{theorem}
\declaretheorem[style=mystyle,name=Lemma,sibling=theorem]{lemma}
\declaretheorem[style=mystyle,name=Corollary,sibling=theorem]{corollary}
\declaretheorem[style=mystyle,name=Proposition,sibling=theorem]{proposition}

\declaretheoremstyle[
]{mystyle1}

\declaretheorem[style=mystyle,name=Definition,sibling=theorem]{definition}
\declaretheorem[style=mystyle1,name=Remark,sibling=theorem]{remark}
\declaretheorem[style=mystyle,name=Example,sibling=theorem]{example}
\usepackage{microtype}

\makeatletter
\renewcommand{\@fnsymbol}[1]{\arabic{footnote}}
\makeatother

\allowdisplaybreaks[4]
\usepackage{cite}		
\providecommand{\noopsort}[1]{}		
\usepackage{xcolor}
\definecolor{mred}{RGB}{220,20,60}
\definecolor{green}{RGB}{34,139,34}
\definecolor{blue}{RGB}{0,136,199}
\definecolor{purple}{RGB}{41,18,171}

\begin{document}
	\boldmath
	\title{\centering\textbf{K-energy for the coupled constant scalar curvature K\"{a}hler equation, II: Coercivity and uniform K-stability}}
	\author{By \text{Akito Futaki\footnote{Yau Mathematical Sciences Center, Tsinghua University, Beijing 100084, China, futaki@tsinghua.edu.cn} } and \text{Jianwei Shi\footnote{Department of Mathematical Sciences, Tsinghua University, Beijing 100084, China, shijw23@mails.tsinghua.edu.cn}}}
\date{\today}
\maketitle
\unboldmath
\begin{abstract}
		Let $(X,(\omega_i)_{i=0}^m)$ be a compact K\"ahler manifold with a tuple of K\"ahler metrics. This paper shows that if there exists a tuple of coupled cscK metrics in $([\omega_i])_{i=0}^m$ as defined by Datar and Pingali \cite{datar2020coupled}, then all finite energy minimizers of the extended coupled K-energy are smooth coupled cscK tuples. A direct application shows that the existence of a tuple of smooth coupled cscK metrics implies the coupled J-properness (coercivity) of the coupled K-energy and coupled $\operatorname{Aut}_0(X)_r$-uniform K-stability.
\end{abstract}
\boldmath
\tableofcontents
\unboldmath
\section{Introduction}
\label{sec:1}

This is the second of a series of our papers on coupled constant scalar curvature K\"ahler (ccscK for short) metrics. The background is briefly reviewed, and the reader may also refer to the introduction in \cite{futaki2026kenergycoupledconstantscalar}. Let $X$ be an $n$-dimensional compact complex manifold with K\"{a}hler classes $\alpha_i,\ i=0,...,m$, on it. Given K\"ahler forms $\omega_i$ in the classes $\alpha_i$ for $i=0,\dots,m$, we say that the K\"{a}hler forms $(\omega_i)_{i=0}^m$ 
	satisfy the ccscK system if \begin{equation}\label{ccscK}
	\begin{aligned}
		&\frac{\omega_0^n}{V_0}=\cdots=\frac{\omega_m^n}{V_m},\\
		&S_{\omega_0}=\operatorname{tr}_{\omega_0}\left(\sum_{i=0}^m\omega_i\right)+\hat{S}
	\end{aligned}
	\end{equation}hold where $V_i=[\omega_i]^n$ and $\hat{S}$ is a topological constant. The system of equations \eqref{ccscK} was introduced by Datar and Pingali \cite{datar2020coupled}, which generalizes the constant scalar curvature K\"ahler (cscK) equation and coupled K\"ahler-Einstein equation (see  \cite{hultgren2019coupled} for the latter).
	
	In the classical cscK setting, Tian proposed characterizing the existence of cscK metrics by properness of the Mabuchi K-energy \cite{Tian1994,Tian2000}. Darvas and Rubinstein \cite{DarvasRubinstein} formulated a precise version in terms of coercivity modulo holomorphic automorphisms. Berman, Darvas and Lu \cite{BDL2020ENS} proved that the existence of a cscK metric implies this coercivity, while Chen and Cheng \cite{ChenCheng} established the converse.

	It is natural to ask whether these results can be generalized to the coupled case. As a preliminary study, in \cite{futaki2026kenergycoupledconstantscalar}, the authors investigated coupled K-energy $\mathcal{M}_{\operatorname{ccscK}}$, which is an analogue of the K-energy in the cscK case. The study includes the Chen--Tian formula (see (\ref{finiteenergyextensionformula}) below), the slope formula, and greatest lower semi-continuous extension to the finite energy class (see Theorem \ref{finiteenergyextension} below). Based on this, the first aim of this paper is to reproduce the full argument of \cite[Theorem 1.5]{BDL2020ENS} for $\mathcal{M}_{\operatorname{ccscK}}$ in the coupled setting. 
	
	Throughout the paper we denote by $\operatorname{Aut}_0(X)$ the identity component of the automorphism group of the compact K\"ahler manifold $X$, by $\mathfrak{h}$ its (real) Lie algebra,
	i.e. the Lie algebra of all (real part of) holomorphic vector fields on $X$, 
	and by $\operatorname{Aut}_0(X)_r$ the reduced automorphism group corresponding to the reduced Lie subalgebra
	$\mathfrak{h}_r:=\{Y\in \mathfrak{h}:Y(p)=0,\text{for some}\ p \in X\}$ of $\mathfrak{h}$ (see for example \cite{Gauduchon2010}). Note that $\operatorname{Aut}_0(X)_r$ is the linear algebraic part
	of $\operatorname{Aut}_0(X)$, and that for an ample line bundle $L \to M$ we have $\operatorname{Aut}_0(X)_r = \operatorname{Aut}_0(X,L)/\mathbb{C}^*$. 
	With these notations we establish the following results:
		\begin{theorem}\label{main}
			Suppose that $(X,(\omega_i)_{i=0}^m)$ is a K\"ahler manifold with a tuple of coupled cscK metrics. Then there exists some $C,D>0$ that\begin{align*}
				\mathcal{M}_{\operatorname{ccscK}}(\vec{u})\geq C\inf_{g\in\operatorname{Aut}_0(X)}\left\{\sum_{i=0}^{m}J_{\omega_i}(g.u_i)\right\}-D
			\end{align*}for any $\vec{u}\in\prod_{i=0}^m\mathcal{H}_{\omega_i}$ where $g.u_i$ is the unique element of $\mathcal{E}^1(X,\omega_i)\cap\operatorname{E}_{\omega_i}^{-1}(0)$ satisfying $\omega_i+dd^c(g.u_i)=g^*(\omega_i+dd^cu_i)$ (for the definition of $E_i,J$ see (\ref{MAfunctionalformula}) and (\ref{Jfunctionalformula}) below).
		\end{theorem}
		\noindent Same as \cite{BDL2020ENS}, our proof is an instance of Darvas--Rubinstein's coercivity principle \cite[Theorem 3.4]{DarvasRubinstein}. Besides Theorem \ref{finiteenergyextension}, the regularity of minimizers of the extended coupled K-energy and a coupled version of the Matsushima--Lichnerowitz theorem ensure the successful execution of this principle. These two results are stated as follows:
		\begin{theorem}\label{Regularity}
			Suppose that $(X,(\omega_i))$ is a K\"{a}hler manifold with a tuple of coupled cscK metrics. If $\vec{v}\in \prod_{i=0}^m\mathcal{E}^1(X,\omega_i)$ minimizes the extended coupled K-energy, then $\vec{v}$ is smooth. In particular there exists $g\in\operatorname{Aut}_0(X)$ that $\omega_i+dd^cv_i=g^*\omega_i$.
		\end{theorem}

		\begin{proposition}\label{Matsushima-Lichnerowicz}Let $(\omega_i)_{i=0}^m$ be a tuple of coupled cscK metrics. Set\begin{align*}
				&\mathfrak{k}:=\{Y\in\mathfrak{h}:\mathcal{L}_Y\omega_i=0,\ 0\leq i\leq m\},\\	
				&\tilde{\mathfrak{k}}:=\{Y\in\mathfrak{h}:\iota_Y\omega_i\text{ exact},\ 0\leq i\leq m\},\\
				&\mathfrak{a}:=\mathfrak{k}\cap J\mathfrak{k},
			\end{align*}
			where $J$ denotes the complex structure of $X$. Then we have\\
			(i) $\mathfrak{h}=\mathfrak{a}\oplus \tilde{\mathfrak{k}}\oplus J\tilde{\mathfrak{k}}$ and $\tilde{\mathfrak{k}},\mathfrak{k}$ are real Lie subalgebras;\\
			(ii) $\mathfrak{k}=\{Y\in\mathfrak{h}:\mathcal{L}_Y\omega_j=0\text{ for some } 0\leq j\leq m\}$ and $\tilde{\mathfrak{k}}=\{Y\in\mathfrak{h}:\mbox{}^\exists p\in X,Y(p)=0 \text{ and }\mathcal{L}_Y\omega_j=0\text{ for some }0\leq j\leq m\}=\{Y\in\mathfrak{h}:\iota_Y\omega_j\text{ exact for some }\ 0\leq j\leq m\}$;\\
			(iii) $\mathfrak{a}=\{Y\in \mathfrak{h}: Y\text{ is parallel for }\omega_i,\ 0\leq i\leq m\}=\{Y\in \mathfrak{h}: Y\text{ is parallel for some }\omega_j,\ 0\leq j\leq m\}$, and is $J$-invariant complex Lie subalgebra contained in the center of $\mathfrak{h}$;\\
			(iv) $\tilde{\mathfrak{k}}\oplus J\tilde{\mathfrak{k}}=\mathfrak{h}_r$;\\
			(v) $\mathfrak{k}=\mathfrak{a}\oplus\tilde{\mathfrak{k}}$.
		\end{proposition}
		
		The proof of Theorem \ref{Regularity} uses the continuity method in the sense of \cite{BDL2020ENS} based on the $L^1$ geometry of $\mathcal{H}_{\omega}$ \cite{Darvas2}, the finite energy pluripotential theory \cite{BBGZ,BBEGZ19,Dinew2009}, and the convexity of $\mathcal{M}_{\operatorname{ccscK}}$. The key difference from \cite{BDL2020ENS} is how to handle the $i>0$ term. In fact, from the coupled Chen-Tian formula \eqref{finiteenergyextensionformula}, we see that $\mathcal{M}_{\operatorname{ccscK}}$ can be decomposed into the sum of the following functionals:\begin{align*}
			\mathcal{M}_0(u_0)&:=\mathcal{M}_{\operatorname{cscK}}(u_0)+\frac{\overline{S}+n}{V_0n!}\operatorname{E}_{\omega_0}(u_0)+\sum_{i=1}^m\frac{1}{V_0(n-1)!}\operatorname{E}^{\omega_i}_{\omega_0}(u_0),\\
			\mathcal{M}_i(u_0,u_i)&:=\frac{1}{V_0n!}\int_Xu_i(\omega_0+dd^cu_0)^n-\frac{1}{V_in!}\operatorname{E}_{\omega_i}(u_i), \ i=1,\cdots,m.
		\end{align*}With the first component $u_0$ fixed, if a minimizer of $\mathcal{M}_i(u_0,u_i)$ with respect to the second component $u_i\in \mathcal{E}^1(X,\omega_i)$ exists, then it satisfies the complex Monge-Amp\`ere equation\begin{align*}
			\frac{(\omega_i+dd^cu_i)^n}{V_i}=\frac{(\omega_0+dd^cu_0)^n}{V_0}
		\end{align*}and is unique up to the addition of a constant, by \cite{BBGZ} and \cite{Dinew2009}. Therefore, for the minimizer $\vec{u}$ of $\mathcal{M}_{\operatorname{ccscK}}$, $u_0$ and $u_i$ are associated through this equation. From this viewpoint, when proving Theorem \ref{Regularity}, including uniqueness, smoothness, and $d_1$-convergence, the proofs are all first gotten for the index $0$ and then pass to $i>0$ using above complex Monge-Amp\`ere equation.

		The second aim of this paper is to derive the uniform stability theorem for the coupled cscK equation. In the classical cscK case, this corresponds to the notion of $\operatorname{Aut}_0(X,L)$-uniform stability. To begin with, we briefly recall the history. When $\operatorname{Aut}_0(X,L)/\mathbb{C}^*$ is trivial, uniform K-stability goes back to Sz\'ekelyhidi \cite{székelyhidi2006extremalmetricskstabilityphd} and was developed by Dervan \cite{Dervan2016} and Boucksom--Hisamoto--Jonsson \cite{boucksom2017uniform} using the minimum norm and the non-Archimedean J-functional, respectively. In the nontrivial automorphism case, Hisamoto \cite{hisamoto2020stabilitycoercivitytoricpolarizations} introduced uniform K-stability modulo automorphisms and proved that cscK existence implies $\operatorname{Aut}_0(X,L)$-uniform stability. Li \cite{Li2022Invent} established the corresponding Yau--Tian--Donaldson correspondence for $\mathbb{Q}$-Fano varieties. Recently, Trusiani \cite[Theorem A]{trusiani2026solutionyautiandonaldsonconjecturespecial} proved that $\operatorname{Aut}_0(X,L)$-uniform stability implies cscK existence for general polarized manifolds, assuming $\operatorname{Aut}_0(X,L)$ is reductive.

		Our aim is to generalize \cite[Theorems 4.2 and 4.3]{hisamoto2020stabilitycoercivitytoricpolarizations} to the coupled cscK case. See also Fujita and Hashimoto \cite{fujita2024coupleddingstabilityyautiandonaldson} for earlier results analogous to ours in the coupled K\"ahler--Einstein setting. To state the results we use the following
		definitions. Our proof is again based on the Darvas--Rubinstein's coercivity principle \cite[Theorem 3.4]{DarvasRubinstein}. More precisely, we establish the following results in the coupled setting. 
		 \begin{theorem}\label{MoreTranscendentalCoercive}
			Suppose that $(X,(\omega_i)_{i=0}^m)$ is a compact K\"ahler manifold with a tuple of coupled cscK metrics, then the following hold.\\
			(i) The reduced automorphism group $\operatorname{Aut}_0(X)_r$ is reductive, and\begin{align*}
				\operatorname{Aut}_0(X)_r=K^\mathbb{C}
			\end{align*}where $K=\{g\in \operatorname{Aut}_0(X)_r : g^*\omega_i=\omega_i\}_0$.\\
			(ii) The coupled K-energy is $\operatorname{Aut}_0(X)_r$-coercive. In other words, there exist $C>0$ and $D>0$ such that\begin{align}\label{MoreTranscendentalCoerciveformula}
				\mathcal{M}_{\operatorname{ccscK}}(\vec{u})\geq C\inf_{g\in T}\left\{\sum_{i=0}^mJ_{i}(g.u_i)\right\}-D
			\end{align}for any $K$-invariant potentials $\vec{u}\in \prod_{i=0}^m(\mathcal{H}(X,\omega_i)\cap\operatorname{E}_i^{-1}(0))^K$, where $T=C(\operatorname{Aut}_0(X)_r)_0$.
		\end{theorem}
		\noindent Theorems \ref{finiteenergyextension}, Theorem \ref{Regularity} and Proposition \ref{Matsushima-Lichnerowicz} remain the main tools for verifying the hypotheses of Darvas--Rubinstein's coercivity principle \cite[Theorem 3.4]{DarvasRubinstein} in order to prove Theorem \ref{MoreTranscendentalCoercive}. After taking asymptotic slopes in (\ref{MoreTranscendentalCoerciveformula}), we obtain our second main theorem:
		\begin{theorem}\label{TranscendentalUniformStability}
			For any $(X,(\alpha_i)_{i=0}^m)$ a compact K\"ahler manifold with a tuple K\"ahler classes on it. If there is a tuple of coupled cscK metrics, then $(X,(\alpha_i)_{i=0}^m)$ is coupled $\operatorname{Aut}_0(X)_r$-uniformly K-stable. More precisely, for any tuple of smooth, dominating, relatively K\"ahler, $\operatorname{Aut}_0(X)_r$-equivariant test configurations $(\overline{\mathcal{X}}_i,\mathcal{A}_i)_{i=0}^m$ of $(X,\alpha_i)$, we have\begin{align*}
				\operatorname{DF}_c((\overline{\mathcal{X}}_i,\mathcal{A}_i)_{i=0}^m)\geq C\inf_{\xi\in N_{\mathbb{Q}}}\left\{\sum_{i=0}^{m}\mathbf{J}_{i}(\overline{\mathcal{X}}_{i,\xi},\mathcal{A}_{i,\xi})\right\}
			\end{align*}for some $C>0$, where $\mathbf{J}_i$ is the $\mathbf{J}$-norm (see Definition \ref{def_Jnorm}) with respect to $\omega_i$ and $\operatorname{DF}_c((\overline{\mathcal{X}}_i,\mathcal{A}_i)_{i=0}^m)$ is the coupled Donaldson-Futaki invariant defined by\begin{small}
				\begin{align*}
					\operatorname{DF}_c((\overline{\mathcal{X}}_i,\mathcal{A}_i)_{i=0}^m):=\operatorname{DF}(\overline{\mathcal{X}}_0, \mathcal{A}_0)+\frac{S}{V_0(n+1)!}(\mathcal{A}_0^{n+1})-\sum_{i=1}^m\frac{1}{V_i(n+1)!}(\mathcal{A}_{i}^{n+1})+\frac{1}{V_0n!}\sum_{i=1}^m(\mathcal{A}_i\cdot\mathcal{A}_0^n),
				\end{align*}
			\end{small}for $N_{\mathbb{Q}}$ see the paragraph before Definition \ref{coho_tc} and for the $\xi$-twist $(\overline{\mathcal{X}}_\xi, \mathcal{A}_\xi)$ see Definition \ref{coho_tc}.
		\end{theorem}
		\noindent The computation of the asymptotic slope of the right-hand side in (\ref{MoreTranscendentalCoerciveformula}) has been considered in \cite[(8)]{fujita2024coupleddingstabilityyautiandonaldson}, which generalizes \cite[Theorem B]{hisamoto2020stabilitycoercivitytoricpolarizations} and \cite[Theorem 3.14]{Li2022Invent} to the coupled setting. For completeness, we also include a proof of \cite[(8)]{fujita2024coupleddingstabilityyautiandonaldson}.
		
		Finally, we would like to point out that the reverse of Theorems \ref{main} and \ref{MoreTranscendentalCoercive} is true. In fact, this is sufficient for the reduced functional $\mathcal{M}_{\operatorname{red}}$ (see Theorem \ref{reducedfiniteenergyextension}). In other words, the reverse of Theorem \ref{ReducedAutJCoercive} and Corollary \ref{ReducedAutRedCoercive} is true. As in the classical case \cite{ChenCheng,ChenChengII,DDN22}, we will perform a prior estimates in \cite{futaki2026kenergycoupledconstantscalar3} to complete this.

\paragraph{Organization of the paper} In section \ref{sec:2}, we recall essential background material, including the space of K\"ahler metrics, the finite energy classes and its strong topology, and the coupled K-energy.
In section \ref{sec:3}, we prove Theorem \ref{main}. Sections \ref{subsec:3} and \ref{subsec:4} are the basic framework of the finite energy continuity method.  In Section \ref{subsec:3}, we generalize \cite[Proposition 3.1]{BDL2020ENS}. In Section \ref{subsec:4}, we prove the coupled Matsushima-Lichnerowicz theorem (Proposition \ref{Matsushima-Lichnerowicz}) by computing the Hessian of $\mathcal{M}_{\operatorname{ccscK}}$ (Proposition \ref{HessofCoupledMabuchi}). Using these tools, we obtain Theorem \ref{Regularity}, i.e. the regularity of weak minimizers of $\mathcal{M}_{\operatorname{ccscK}}$ in Section \ref{subsec:5}. In Section \ref{subsec:6}, we prove that $\mathcal{M}_{\operatorname{ccscK}}$ satisfies the Darvas-Rubinstein’s coercivity principle and prove Theorem \ref{main}.  In Section \ref{subsec:7}, we briefly consider the reduced coupled K-energy, get the greatest lsc extension to $\mathcal{E}^1$ and its coercivity. Finally, in Section \ref{sec:4}, we discuss the twist of cohomological test configurations, generalize \cite[Theorems 4.3 and B]{hisamoto2020stabilitycoercivitytoricpolarizations} and \cite[Theorem 3.14]{Li2022Invent} to the coupled setting and use these generalizations to prove the Theorem \ref{TranscendentalUniformStability}.

\paragraph{Disclosure on the use of AI}The authors used ChatGPT (GPT-6 Astra) to help identify suitable lemmas from the literature for the proofs of Propositions \ref{HessofCoupledMabuchi} and \ref{BB174.3}, and take full responsibility for the correctness of their application. The authors also used ChatGPT (GPT-6 Astra, DeepL) for language editing and grammar checking. 

\section{Background}
\label{sec:2}
In this section, we recall some basic setups of the ccscK equation and coupled K-energy from \cite{datar2020coupled} and \cite{futaki2026kenergycoupledconstantscalar} respectively. To set the stage, we begin by briefly reviewing some fundamental concepts in the classical setting.

\subsection{Weak geodesics, finite-energy classes, classical pluripotential energy functionals, strong topology}
	\label{subsec:1}
	Let $X$ be compact complex manifold and $\alpha$ be a K\"ahler class on it. Fixing a reference metric $\omega\in\alpha$, the space of all K\"ahler forms in $\alpha$ can be identified with $\mathcal{H}(\omega)/\mathbb{R}$, where $\mathcal{H}(\omega)$
	is the space of smooth strictly $\omega$-plurisubharmonic potentials.
	
	$\mathcal{H}(\omega)$ naturally carries a Riemannian metric $d_2$ defined for $\psi^1,\psi^2 \in T_\varphi\mathcal{H}(\omega)\cong C^\infty(X)$ by
	\begin{align*}
		\braket{\psi^1,\psi^2}_{\varphi}:=\frac{1}{[\omega]^n}\int_X\psi^1\psi^2(\omega+dd^c\varphi)^n,
	\end{align*}with geodesic equation for a curve $\varphi(t,x)$, $t\in [0,s]$, in $(\mathcal{H}(\omega),\braket{\cdot,\cdot})$ (c.f. \cite{Sem92})\begin{align*}
		(\pi_1^*\omega+dd^c_{(x,\tau)}\Phi)^{n+1}=0
	\end{align*}where $\Phi:X\times \{\tau: e^{-s}\leq |\tau|\leq 1\}\to \mathbb{R}$, $\Phi(x,\tau):=\varphi(-\ln|\tau|,x)$ and $\pi_1:X\times \{\tau: e^{-s}\leq |\tau|\leq 1\}\to X$ is the projection. Unfortunately, this smooth PSH space is not geodesically convex (see \cite{lempert2013geodesics}), which presents a major obstacle to employing the variational approach. However, by extending the domain to the space\begin{align*}
		\mathcal{H}^{1,\bar{1}}(\omega):=\{\varphi\in \operatorname{PSH}(\omega):dd^c\varphi\in L^\infty_{\operatorname{loc}}\},
	\end{align*}any two smooth $\omega$-psh potentials can be connected by a unique weak geodesic segment $\varphi(t)$, in the sense of the following well known theorem:
	\begin{theorem}[\hspace*{-0.6ex}\text{\cite{Chen2000JDG}, \cite{Błocki2012}}]
		We say $\varphi(t),t\in [0,s]$ (or $t\in [0,\infty)$) in $\operatorname{PSH}(X,\omega)\cap L^\infty_{\operatorname{loc}}$ is a subgeodesic segment (ray) if $\pi^*_1\omega+dd^c_{(x,\tau)}\Phi\geq 0$ as current. If further $(\pi^*_1\omega+dd^c_{(x,\tau)}\Phi)^{n+1}=0$ in sense of Bedford–Taylor \cite{BedfordTaylor76,BedfordTaylor82}, then we say $\varphi(t),t\in [0,s]$ (or $t\in [0,\infty)$) is a weak geodesic segment (ray). For any two smooth $\omega$-psh potentials $\varphi$ and $\varphi'$, there exists a continuous weak geodesic segment $\varphi(t):t\in [0,1]$ such that $\varphi(0)=\varphi,\varphi(1)=\varphi'$ and $dd^c_{(x,\tau)}\Phi\in L^\infty_{\operatorname{loc}}$.
	\end{theorem}
	As a generalization of the usual wedge product, for bounded (may not smooth) psh potentials $u_i\in \operatorname{PSH}(X,\omega_i)\cap L^\infty(X), i=1,\cdots n$, Bedford--Taylor introduced the mixed Monge-Amp\`{e}re measures $(\omega_1+dd^cu_1)\wedge\cdots\wedge (\omega_n+dd^cu_n)$ (see \cite{BedfordTaylor76,BedfordTaylor82}). This measure is symmetric in the pairs $(\omega_i,u_i)$ and has total mass $\int_X\omega_1\wedge\cdots\wedge\omega_n$. Later in \cite{GZ07,BBEGZ10}, for possibly unbounded case, the non-pluripolar product for $u_i\in \operatorname{PSH}(X,\omega_i), i=1,\cdots n$ is defined by\begin{align*}
		&(\omega_1+dd^cu_1)\wedge\cdots\wedge(\omega_n+dd^cu_n)\\&:=\lim_{k\to\infty}\mathsf{1}_{\cap_{i=1}^n\{u_j>-k\}}(\omega_1+dd^c\max\{u_1,-k\})\wedge\cdots\wedge(\omega_n+dd^c\max\{u_n,-k\}).
	\end{align*}Both these generalizations of the wedge product admit corresponding theories for solving complex Monge-Amp\`ere equations, under suitable full-mass or finite-energy assumptions, extending Yau's theorem. For the Bedford--Taylor product, see \cite{Kolodziej98} for existence, \cite{BedfordTaylor82,Kolodziej98} for uniqueness, and \cite{Kolodziej08} for regularity. For the non-pluripolar product, see \cite{GZ07,BBEGZ10} for existence, \cite{Dinew2009,BBEGZ10} for uniqueness and \cite{BBGZ} for the variational approach. 
	
	In contrast with the bounded case, the non-pluripolar product may have strictly smaller total mass than $\int_X\omega_1\wedge\cdots\wedge\omega_n.$ Following \cite{GZ07}, the class $\mathcal{E}(X,\omega)$ of potentials with full volume is defined by\begin{align*}
	\mathcal{E}(X,\omega):=\left\{u\in \operatorname{PSH}(X,\omega):\int_X(\omega+dd^cu)^n=\int_X\omega\right\},
	\end{align*}and the corresponding finite-energy classes\begin{align*}
	\mathcal{E}^p(X,\omega):=\left\{u\in \mathcal{E}(X,\omega):u\in L^p((\omega+dd^cu)^n)\right\}.
	\end{align*}When $p=2$, the finite energy class $\mathcal{E}^2(X,\omega)$ can be
	realized as the metric completion of $\mathcal{H}_\omega$ with respect to
	the $d_2$. In fact, as shown in \cite{Darvas2}, one has the following theorem:
	\begin{theorem}[\hspace*{-0.6ex}\text{\cite[Theorem 2]{Darvas2}}]
		For $u\in\mathcal{H}_\omega$ and $\xi\in T_u\mathcal{H}_\omega\simeq C^\infty(X)$, define the $L^p$-Finsler norm by \begin{align*} \|\xi\|_{p,u} := \left( \frac{1}{V}\int_X|\xi|^p\omega_u^n \right)^{1/p}. \end{align*} The associated path-length metric on $\mathcal{H}_\omega$ is \begin{align*} d_p(u_0,u_1) := \inf_{\gamma} \int_0^1\|\dot{\gamma}_t\|_{p,\gamma_t}\,dt \end{align*} where the infimum is taken over all smooth curves $\gamma\colon[0,1]\to\mathcal{H}_\omega$ joining $u_0$ to $u_1$.
		
		Then the metric completion of $(\mathcal{H}_\omega,d_p)$ equals $(\mathcal{E}^p(X,\omega),d_p)$ where \begin{align*} d_p(u_0,u_1) := \lim_{k\to\infty}d_p(u_0^k,u_1^k) \end{align*} for any smooth decreasing sequences $ \{u_i^k\}_{k\in\mathbb{N}}\subset\mathcal{H}_\omega$ converging pointwise to $u_i\in\mathcal{E}^p(X,\omega)$, $i=0,1$. Moreover, for each $t\in(0,1)$, define \begin{align*} u_t:=\lim_{k\to\infty}u_t^k \end{align*} where $u_t^k$ is the weak geodesic connecting $u_0^k$ and $u_1^k$. Then $u_t\in\mathcal{E}^p(X,\omega)$, the curve $ [0,1]\ni t\mapsto u_t\in\mathcal{E}^p(X,\omega)$ is well-defined independently of the choices of approximating sequences, and this curve is a $d_p$-geodesic. More precisely, the assertion that this curve is a $d_p$-geodesic means that it has constant speed: 
		\begin{align*} 
			d_p(u_s,u_t) = |t-s|d_p(u_0,u_1), \qquad s,t\in[0,1]. 
		\end{align*}
	\end{theorem}
	\noindent The growth of the $d_p$-distance can be controlled by an explicit
	functional.
	\begin{theorem}[\hspace*{-0.6ex}\text{\cite[Theorem 3]{Darvas2}}]\label{Theorem3ofDarvas2}
		For a K\"ahler form $\omega$ and $p\geq 1$, set \begin{align*} \mathbf{I}_{p,\omega}(u,v) :=\left(\int_X |u-v|^p\omega_u^n\right)^{1/p}+\left(\int_X |u-v|^p\omega_v^n\right)^{1/p}, \end{align*}
		where $\omega_u:=\omega+dd^cu$. Then there exists $C > 1$ such that \begin{align*} \frac{1}{C}\mathbf{I}_{p,\omega}(u,v) \leq d_{p,\omega}(u,v)\leq C\mathbf{I}_{p,\omega}(u,v),
		\end{align*}where $d_{p,\omega}$ is the $d_p$-metric on $\mathcal{E}^p(X,\omega)$.
	\end{theorem}
	We next recall several classical functionals in K\"ahler geometry. They all extend naturally to $\mathcal{E}^1(X,\omega)$.
	\begin{example}\label{MAfunctional}
		The Monge-Amp\`ere energy functional is defined by\begin{equation}\label{MAfunctionalformula}
			\begin{aligned}
			&\operatorname{E}_\omega:\mathcal{E}^1(X,\omega)\to \mathbb{R},\\
			&\operatorname{E}_\omega(\varphi):=\frac{1}{n+1}\sum_{j=0}^n\int_X\varphi(\omega+dd^c\varphi)^{n-j}\wedge\omega^j,
		\end{aligned}
		\end{equation}
		and the contracted Monge-Amp\`ere energy functional\begin{align*}
		&\operatorname{E}_\omega^\chi:\mathcal{E}^1(X,\omega)\to \mathbb{R},\\
		&\operatorname{E}_\omega^\chi(\varphi):=\frac{1}{n}\sum_{j=0}^{n-1}\int_X\varphi\chi\wedge(\omega+dd^c\varphi)^{n-j-1}\wedge\omega^j,\end{align*}where $\chi$ is a closed smooth $(1,1)$-form. By \cite[Proposition 4.1]{BDL2017GT} and \cite{BBEGZ10}, $\operatorname{E}_\omega$ is $d_1$-continuous. The same holds for its contracted version.
		
		We have the following inequalities {for positive $\chi$} (c.f. \cite[Section 2.3]{BDL2020ENS})\begin{align}
			\int_X(u-v)\omega_u^k\wedge\omega_v^{n-k}
			&\leq
			\int_X(u-v)\omega_u^l\wedge\omega_v^{n-l},
			\ \  0\leq l \leq k\leq n,			\label{8ofBDL2020ENS}
			\\
			\int_X(u-v)\omega_u^n
			&\leq
			\operatorname{E}_\omega(u)-\operatorname{E}_\omega(v)
			\leq
			\int_X(u-v)\omega_v^n,			\label{9ofBDL2020ENS}\\
			\int_X(u-v)\omega_u^{n-1}\wedge\chi
			&\leq
			\operatorname{E}_\omega^{\chi}(u)-\operatorname{E}_\omega^{\chi}(v)
			\leq
			\int_X(u-v)\omega_v^{n-1}\wedge\chi.\notag
		\end{align}
	\end{example}
	The $d_1$-topology on $\mathcal{E}^1(X,\omega)$ coincides with the strong topology introduced in \cite[Definition~2.1]{BBEGZ19}, namely, the coarsest refinement of the $L^1$-topology for which $\operatorname{E}_\omega$ is continuous.\begin{theorem}[\hspace*{-0.6ex}\text{\cite[Proposition 5.10]{Darvas2}}]\label{StrongTopo1}
		For $u_k,u\in\mathcal{E}^1(X,\omega)$,
		\begin{align*}
			d_{1,\omega}(u_k,u)\to 0\Leftrightarrow
			u_k\to u\ \text{in }L^1(X)
			\ \text{and}\ 
			\operatorname{E}_\omega(u_k)\to
			\operatorname{E}_\omega(u).
		\end{align*}
	\end{theorem}
	\begin{example}
		The Aubin $I$-functional is defined by\begin{align*}
			I_{\omega}&:\mathcal{E}^1(X,\omega)\times\mathcal{E}^1(X,\omega)\to \mathbb{R},\\
			I_{\omega}(u_0,u_1)&:=\int_X(u_0-u_1)(\omega_{u_1}^n-\omega_{u_0}^n), \ \text{where}\  \omega_{u_i}=\omega+dd^cu_i.
		\end{align*}One can prove that $I_\omega$ is non-negative. It follows from Theorem \ref{Theorem3ofDarvas2} that $d_1$-convergence implies convergence with respect to $I_\omega$. In fact, the functional $I_\omega$ was used in \cite[Definition 5.5]{BBGZ} to define convergence in energy, thus playing a distance-like role, before the introduction of $d_1$ in \cite{Darvas2}.
	\end{example}
	\begin{example}
		The Aubin $J$-functional\begin{align}\label{Jfunctionalformula}
			J_{\omega}:\mathcal{E}^1(X,\omega)\to \mathbb{R},\  J_{\omega}(u)&:=\int_Xu\omega^n-\operatorname{E}_{\omega}(u).
		\end{align}By (\ref{8ofBDL2020ENS}), $J$ is non-negative, and we have\begin{equation}\label{AubinJinequality}
		\begin{aligned}
			J_{\omega}(u)&=\int_Xu\omega^n-\operatorname{E}_{\omega}(u)=\int_Xu\omega^n-\frac{1}{n+1}\sum_{j=0}^n\int_Xu(\omega+dd^cu)^{n-j}\wedge\omega^j\\&\geq	\int_Xu\omega^n-\frac{1}{n+1}\int_Xu(\omega+dd^cu)^{n}-\frac{n}{n+1}\int_Xu\omega^n=\frac{1}{n+1}I_{\omega}(u,0) \\
			J_{\omega}(u)&=\int_Xu\omega^n-\operatorname{E}_{\omega}(u)=\int_Xu\omega^n-\frac{1}{n+1}\sum_{j=0}^n\int_Xu(\omega+dd^cu)^{n-j}\wedge\omega^j\\&\leq \int_Xu\omega^n-\frac{n}{n+1}\int_Xu(\omega+dd^cu)^{n}-\frac{1}{n+1}\int_Xu\omega^n=\frac{n}{n+1}I_{\omega}(u,0).
		\end{aligned}
		\end{equation}
	\end{example}
	\noindent Note that $I_\omega$ is invariant under the addition of constants. After imposing a fixed normalization, convergence with respect to $I_\omega$ is equivalent to $d_1$-convergence, more precisely,
	\begin{theorem}[\hspace*{-0.6ex}\text{\cite[Proposition 2.3]{BBEGZ19}}]\label{StrongTopo2}
		Let $\mathcal{E}_{\operatorname{norm}}^1(X,\omega)=\mathcal{E}^1(X,\omega)\cap \{u:\sup_Xu=0\}$, then for any $u_j,u\in \mathcal{E}_{\operatorname{norm}}^1(X,\omega)$, $u_j\to u$ in the strong topology if and only if $I(u_j,u)\to 0$.
	\end{theorem}
	\begin{lemma}\label{StrongTopo6}
		Let $\mathcal{E}_{\operatorname{Enorm}}^1(X,\omega)=\mathcal{E}^1(X,\omega)\cap \operatorname{E}_{\omega}^{-1}(0)$, then for any $u_j,u\in \mathcal{E}_{\operatorname{Enorm}}^1(X,\omega)$, $u_j\to u$ in the strong topology if and only if $I(u_j,u)\to 0$.
	\end{lemma}
	\begin{proof} The `only if' part follows from Theorem \ref{Theorem3ofDarvas2} since $\mathbf{I}_{1,\omega}$ controls $I_\omega$. To show the `if part', 
		let $\tilde{u}_j=u_j-\sup_Xu_j$ and $\tilde{u}=u-\sup_Xu$. Then $I(\tilde{u}_j,\tilde{u})=I(u_j,u)\to 0$, and by Theorem \ref{StrongTopo2}, $d_1(\tilde{u}_j,\tilde{u})\to 0$. Thus, by Theorem \ref{StrongTopo1}, $\sup_Xu_j=-\frac{1}{V_\omega}\operatorname{E}_\omega(\tilde{u}_j)\to -\frac{1}{V_\omega}\operatorname{E}_\omega(\tilde{u})=\sup_Xu$, and $\int_X|u_j-u|\omega^n\leq \int_X|\tilde{u}_j-\tilde{u}|\omega^n+\int_X\left|\sup_Xu_j-\sup_Xu\right|\omega^n\to 0$. By Theorem \ref{StrongTopo1} again $d_1(u_j,u)\to 0$. This completes the proof.
	\end{proof}
		
	\color{black}
	$\operatorname{E}_\omega$ also leads to a variational framework for the complex Monge--Amp\`ere equation. Following \cite{BBGZ}, let $\mathcal{M}(X)$ be the space of Borel probability measures on $X$, and define the energy of $\mu$ by
	\begin{align}\label{energyofmeasure}
		\operatorname{E}_\omega^*(\mu):=\inf_{u\in\mathcal{E}^1(X,\omega)}\left\{\int_Xud\mu-\frac{1}{V_\omega}\operatorname{E}_\omega(u)\right\}.
	\end{align}Set $\mathcal{M}^1(X,\omega):=\{\mu\in\mathcal{M}(X):\operatorname{E}_\omega^*(\mu)>-\infty\}$. By \cite[Lemma 4.4 and Theorem 4.7]{BBGZ}, $\mu\in\mathcal{M}^1(X,\omega)$ if and only if $\mathcal{E}^1(X,\omega)\subset L^1(\mu)$, or equivalently, if and only if the functional $u\mapsto\int_Xud\mu-\frac{1}{V_\omega}\operatorname{E}_\omega(u)$ attains its minimum on $\mathcal{E}^1(X,\omega)$. At this time, this minimizer is unique up to an additive constant and satisfies
	\begin{align*}
		\frac{(\omega+dd^cu)^n}{V_\omega}=\mu.
	\end{align*}
	Thus the complex Monge--Amp\`ere equation is the Euler--Lagrange equation of this variational problem.
	
	The strong topology on $\mathcal{M}^1(X,\omega)$ is defined as the coarsest refinement of the weak topology for which $\operatorname{E}_\omega^*$ is continuous. A fundamental fact is that, this topology agrees with the $d_1$-topology on $\mathcal{E}_{\operatorname{norm}}^1(X,\omega)$, under the bijection induced by solving complex Monge--Amp\`ere equation.
	
	\begin{theorem}[\hspace*{-0.6ex}{\cite[Proposition~2.6]{BBEGZ19}}]\label{StrongTopo3}The Monge--Amp\`ere operator
		\begin{align*}
			\operatorname{MA}_{\omega}:
			\mathcal{E}_{\operatorname{norm}}^1(X,\omega) {\to \mathcal M^1(X,\omega)}, \ u\mapsto \frac{(\omega+dd^cu)^n}{V_\omega}
		\end{align*}is a homeomorphism with respect to the $I_\omega$-topology (and thus $d_{1,\omega}$-topology) on
		$\mathcal{E}_{\operatorname{norm}}^1(X,\omega)$ and the strong topology on
		$\mathcal{M}^1(X,\omega)$.
	\end{theorem}
	
	In fact, the set $\mathcal{M}^1(X,\omega)$, equipped with its strong topology, is independent of the choice of K\"ahler form $\omega$. The underlying arguments rely on the comparability of K\"ahler forms, the stability of psh functions under taking maxima, and the submean value inequality. For full treatment, see \cite{BoucksomJonsson2025}.
	\begin{theorem}[\hspace*{-0.6ex}{\cite[Proposition 2.28, Theorem 3.1, Corollary 3.5]{BoucksomJonsson2025}}]\label{BJsynthetic}Let $X$ be a compact K\"{a}hler manifold.\\
		(i) For any K\"ahler form $\omega$, there exists a complete metric $\operatorname{d}_{\omega}$ that defines the strong topology of $\mathcal{M}^1(X,\omega)$;\\
		(ii) The Lipschitz equivalence class of the metric space $(\mathcal{M}^1(X,\omega),\operatorname{d}_{\omega})$ is independent of $\omega$;\\
		(iii) For any K\"ahler forms $\omega,\omega'$, there exists $C>0$ only depends on $\omega,\omega'$ such that\begin{align*}
			\operatorname{E}_{\omega'}^*(\mu)\leq C(\operatorname{E}_{\omega}^*(\mu)+1)
		\end{align*}for any $\mu\in \mathcal{M}^1(X,\omega)=\mathcal{M}^1(X,\omega')$.
	\end{theorem}
	
	We conclude this section with an estimate that will be useful for comparing energy functionals associated with different K\"ahler forms. Following \cite[Definition 2.5]{BBGZ}, for $C>0$, set
	\begin{align}\label{E_C}
		\mathcal{E}_C^1(X,\omega)
		:=\left\{u\in\mathcal{E}^1(X,\omega):\sup_Xu\leq 0,\ \frac{1}{V_\omega}\operatorname{E}_\omega(u)\geq-C\right\}.
	\end{align}Then one has the following estimate:
	\begin{proposition}[\hspace*{-0.6ex}{\cite[Lemma 3.13]{BBGZ}}]\label{BBGZLemma3.13}
		For every $C>0$, there exists a constant $A_C>0$ such that
		\begin{align*}
			\sup_{u\in\mathcal{E}_C^1(X,\omega)}
			\left|\frac{1}{V_\omega}\int_Xu\omega_{\psi_1}^n-\frac{1}{V_\omega}\int_Xu\omega_{\psi_2}^n\right|
			\leq
			A_C\left(\frac{I_\omega(\psi_1,\psi_2)}{V_\omega}\right)^{1/2}
		\end{align*}for all $\psi_1,\psi_2\in\mathcal{E}_C^1(X,\omega)$.
	\end{proposition}

	\subsection{Test configurations}\label{testconfigurations}
	We now introduce the notion of a test configuration, which is a key tool in classical KE and cscK theory introduced by Donaldson \cite{donaldson2002scalar}, and discuss related notions such as $\mathbf{J}$-norm. The following material is drawn from\color{orange}\cite{sjostrom2018k,boucksom2019,hisamoto2020stabilitycoercivitytoricpolarizations,XuKstabilitybook}.\color{black}
		\begin{definition}Let $(X,L)$ be a smooth projective complex variety paired with a line bundle. An algebraic test configuration $(\mathcal{X},\mathcal{L})$ for $(X,L)$ consists of the following data:\\
			(i) a flat, projective morphism of normal schemes $\pi: \mathcal{X} \to \mathbb{C}$ which is $\mathbb{C}^*$-equivariant; we denote by $\mathcal{X}$ the complement of the fiber over infinity in $\overline{\mathcal{X}}$.\\
			(ii) a $\mathbb{C}^*$-equivariant $\mathbb{Q}$-line bundle $\mathcal{L}$;\\
			(iii) $(\mathcal{X}_t,\mathcal{L}_t) \simeq (X,L)$ for $t\neq 0$ where $\mathcal{X}_t = \pi^{-1}(t)$ and $\mathcal{L}_t = \mathcal{L}|_{\mathcal{X}_t}$ for $t \in \mathbb{C}$.
			
		We say that an algebraic test configuration $(\mathcal{X}, \mathcal{L})$ is smooth if the total space $\mathcal{X}$ is smooth, and ample (resp. semiample) if $\mathcal{L}$ is relatively ample (resp. relatively semiample).
		\end{definition}Fixing an identification $(\mathcal{X}_1,\mathcal{L}_1)\simeq(X,L)$, the $\mathbb{C}^*$-action induces an equivariant isomorphism $(\mathcal{X},\mathcal{L})|_{\mathbb{C}^*}\simeq(X,L)\times\mathbb{C}^*$ where $\mathbb{C}^*$ acts trivially on $(X,L)$. Gluing $(\mathcal{X},\mathcal{L})$ to $(X,L)\times(\mathbb{P}^1\setminus\{0\})$ along this identification yields its natural compactification $(\overline{\mathcal{X}},\overline{\mathcal{L}})$ over $\mathbb{P}^1$, for which $\overline{\mathcal{L}}$ relatively ample when $\mathcal L$ is relatively ample.
		
		A test configuration $(\mathcal{X},\mathcal{L})$ is said to dominate $X\times\mathbb{C}$ (or simply called dominating) if the canonical birational map $\mathcal{X}\dashrightarrow X\times\mathbb{C}$ extends to a $\mathbb{C}^*$-equivariant birational morphism $\mu:\mathcal{X}\to X\times\mathbb{C}$. This morphism naturally induces a $\mathbb{C}^*$-equivariant birational morphism $\overline{\mu}:\overline{\mathcal{X}}\to X\times\mathbb{P}^1$ between the corresponding compactifications. By resolving the graph of this birational map equivariantly, one obtains a smooth projective variety $\overline{\mathcal{Y}}$ with $\mathbb{C}^*$-equivariant birational morphisms $\rho:\overline{\mathcal{Y}}\to\overline{\mathcal{X}}$ and $\tau:\overline{\mathcal{Y}}\to X\times\mathbb{P}^1$, both of which are isomorphisms over $\mathbb{P}^1\setminus\{0\}$. Note that for an ample test configuration $(\mathcal{X},\mathcal{L})$, the pullback $\rho^*\overline{\mathcal{L}}$ is relatively semiample, but need not be relatively ample.
		
		\begin{definition}[\hspace*{-0.6ex}\text{\cite[Definition 3.2, 3.3 \& 3.4]{sjostrom2018k}}]\label{cohomologicaltestconfiguration}
			Let $X$ be a compact K\"{a}hler manifold and $\alpha\in H^{1,1}(X,\mathbb{R})$ be a cohomology class on $X$. A compactified cohomological test configuration $(\overline{\mathcal{X}},\mathcal{A})$ of $(X,\alpha)$ consists of:\\
			(i) a normal compact K\"{a}hler complex space $\overline{\mathcal{X}}$ with a flat morphism $\pi:\overline{\mathcal{X}}\to\mathbb{P}^1$ which is $\mathbb{C}^*$-equivariant;\\
			(ii) a $\mathbb{C}^*$-equivariant isomorphism $\overline{\mathcal{X}}\backslash\mathcal{X}_0\simeq X\times(\mathbb{P}^1\backslash\{0\})$;\\
			(iii) a $\mathbb{C}^*$-invariant Bott-Chern cohomology class $\mathcal{A}\in H^{1,1}_{\operatorname{Bott-Chern}}(\mathcal X,\mathbb R)$ such that the pushforward of $\mathcal{A}$ under the isomorphism $\overline{\mathcal{X}}\backslash\mathcal{X}_0\simeq X\times(\mathbb{P}^1\backslash\{0\})$ is $\operatorname{pr}_1^*\alpha$.
			
			We say that a cohomological test configuration $(\overline{\mathcal{X}}, \mathcal{A})$ for $(X, \alpha)$ is smooth
			if the total space $\overline{\mathcal{X}}$ is smooth. In case $\alpha \in H^{1,1}(X,\mathbb{R})$ is Kähler,
			we say that $(\overline{\mathcal{X}}, \mathcal{A})$ is relatively Kähler if the cohomology class 
			$\mathcal{A}$ is relatively Kähler, i.e.\ there is a Kähler form $\beta$ on $\mathbb{P}^1$ such that $\mathcal{A} + \pi^{*}\beta$  is Kähler on $\overline{\mathcal{X}}$. We denote by $\mathcal{X}$ the complement of the fiber over infinity in $\overline{\mathcal{X}}$. Note that the family $\mathcal{X}$, together with its $\mathbb{C}^*$-action, uniquely determines its canonical compactification $\overline{\mathcal{X}}$.
		\end{definition}
		
		\begin{definition}[\hspace*{-0.6ex}\text{\cite[Definition 2.8]{XuKstabilitybook}, \cite[Section 2.7]{boucksom2019}, \cite[Corollary 4.14]{sjostrom2018k}}]\label{def_Jnorm}
			Let $(\mathcal{X},\mathcal{L})$ (resp. $(\overline{\mathcal{X}},\mathcal{A})$) be an algebraic (resp. cohomological) test configuration for $(X,L)$ (resp. $(X,\alpha)$), and use the same notation for its compactification. Let $\overline{\mathcal{Y}}$ be a birational (resp. bimeromorphic) smooth model dominating $\overline{\mathcal{X}}$ and $X\times\mathbb{P}^1$. The $\mathbf{J}$-norm (non-Archimedean $J$-functional) of $(\mathcal{X},\mathcal{L})$ (resp. $(\overline{\mathcal{X}},\mathcal{A})$) is defined by
			\begin{align}
				\mathbf{J}(\mathcal{X},\mathcal{L})
				&:=\frac{1}{(L^n)_X}\left(\rho^*\overline{\mathcal{L}}\cdot(\tau^*\operatorname{pr}_1^*L)^n-\frac{1}{n+1}(\rho^*\overline{\mathcal{L}})^{n+1}\right)_{\overline{\mathcal{Y}}} \label{eq:J-norm}
			\end{align}(resp. in the cohomological case, with $L$ replaced by $\alpha$ in the above formula). By the projection formula, the definition is independent of the choice of $\overline{\mathcal{Y}}$.
		\end{definition}
		\noindent The $\mathbf{J}$-norm is can be expressed as the asymptotic slope of the $J$-functional.
		\begin{theorem}[\hspace*{-0.6ex}\text{\cite[Theorem 3.6, Lemma 3.9]{boucksom2019}, \cite[Proposition 2.23]{Li2022Invent}}]\label{slopeofJ}
			Let $(\mathcal{X},\mathcal{L})$ be an algebraic test configuration for $(X,L)$, and fix a K\"ahler form $\omega\in c_1(L)$. Let $\Phi$ be a smooth $\mathbb{S}^1$-invariant metric on $\mathcal{L}$ near the central fiber (see \cite[Section 1.1]{boucksom2019} and \cite[Definition 2.3]{Li2022Invent} for metrics on $\mathbb{Q}$-line bundles over complex varieties). Denote by $\iota_\tau:X\to\mathcal{X}_\tau$ the natural identification, and choose $\varphi_t\in\mathcal{C}^\infty(X,\mathbb{R})$ such that $	\omega+dd^c\varphi_t=\iota_\tau^*\bigl((dd^c\Phi)|_{\mathcal{X}_\tau}\bigr),t=-\log|\tau|$.
			Then
			\begin{align*}
				\lim_{t\to\infty}\frac{J_\omega(\varphi_t)}{(L^n)_Xt}
				=\mathbf{J}(\mathcal{X},\mathcal{L}).
			\end{align*}
		\end{theorem}
		\begin{theorem}[\hspace*{-0.6ex}\text{\cite[Theorem 3.6]{sjostrom2020IMRN}}]\label{TranscendentalJslope}
		Let $(\overline{\mathcal{X}},\mathcal{A})$ be a (not necessarily smooth) relatively K\"ahler cohomological test configuration for $(X,\alpha)$, and fix a K\"ahler form $\omega\in\alpha$. For any smooth ray $(\varphi_t)_{t\geq 0}$ in $\mathcal{C}^\infty(X,\mathbb{R})$ that is $\mathcal{C}^\infty$-compatible with $(\overline{\mathcal{X}},\mathcal{A})$ (see \cite[Definition 3.4]{sjostrom2020IMRN}), we have
		\begin{align*}
			\lim_{t\to\infty}\frac{J_\omega(\varphi_t)}{(\alpha^n)_X t}
			=\mathbf{J}(\overline{\mathcal{X}},\mathcal{A}).
		\end{align*}
	\end{theorem}
		
		In the algebraic case, the $\mathbf{J}$-norm can be computed in terms of weights, as shown by the first theorem below, which also establishes its nonnegativity.
		\begin{proposition}[\hspace*{-0.6ex}\text{\cite[Section 1.2]{hisamoto2020stabilitycoercivitytoricpolarizations}, \cite[Example 2.36]{Li2022Invent}}] 
		Let $(\mathcal{X},\mathcal{L})$ be an ample test configuration for $(X,L)$, and choose a positive integer $r$ such that $r\mathcal{L}$ is a line bundle. For each sufficiently large integer $k$, let $\lambda_{k,1},\ldots,\lambda_{k,N_k}$ be the weights, counted with multiplicity, of the induced $\mathbb{C}^*$-action on $H^0(\mathcal{X}_0,kr\mathcal{L}_0)$, where $N_k:=\dim H^0(\mathcal{X}_0,kr\mathcal{L}_0)$. Then
			\begin{align*}
				\mathbf{J}(\mathcal{X},\mathcal{L})=\lim_{k\to\infty}\left(\max_{1\leq i\leq N_k}\frac{\lambda_{k,i}}{kr}-\frac{1}{N_k}\sum_{i=1}^{N_k}\frac{\lambda_{k,i}}{kr}\right).
			\end{align*}
		\end{proposition}

		Suppose now that $G$ is a reductive subgroup of $\operatorname{Aut}_0(X,L):=\{(g,g_L),g\in \operatorname{Aut}_0(X),g_L:L\simeq L,\pi_L \circ g_L=g\circ\pi_L\}_0$ and $T=C(G)_0$ is the identity component of the center of $G$. Then $T$ is an algebraic torus. Set $N:=\operatorname{Hom}(\mathbb{C}^*,T)$ be the lattice of one-parameter subgroups, and $N_{\mathbb{Q}}:=N\otimes_{\mathbb{Z}}\mathbb{Q}$.
		\begin{definition}[\hspace*{-0.6ex}\text{\cite[Section 2.1]{hisamoto2020stabilitycoercivitytoricpolarizations}, \cite[Definitions 3.1 and 3.2]{Li2022Invent}, \cite[Example 6.9]{XuKstabilitybook}}]\label{alg_tc}
			An algebraic test configuration $(\mathcal{X},\mathcal{L})$ for $(X,L)$ is called $G$-equivariant if it admits an algebraic $G$-action on $\mathcal{X}$, together with a lift to $\mathcal{L}$, such that:\\
			(i) $\pi_{\mathcal L} : \mathcal L \to \mathcal X$ is $G$-equivariant;\\
			(ii) The $G$-action commutes with the $\mathbb{C}^*$-action defining the test configuration;\\
			(iii) The identification $(\mathcal{X}_1,\mathcal{L}_1)\simeq(X,L)$ is $G$-equivariant.
			
			For a $G$-equivariant test configuration $(\mathcal{X},\mathcal{L})$ for $(X,L)$, let $\lambda$ and $\sigma$ denote its $\mathbb{C}^*$-action and $G$-action, respectively. For any $\xi\in N$, the $\xi$-twisted test configuration $(\mathcal{X}_\xi,\mathcal{L}_\xi)$ is obtained by retaining the underlying family and line bundle over $\mathbb{C}$ and replacing $\lambda$ by
			\begin{align*}
				\lambda_\xi(\tau):=\sigma(\xi(\tau))\circ\lambda(\tau), \ \tau\in\mathbb{C}^*.
			\end{align*}Since the two actions commute, this again defines a $G$-equivariant test configuration for $(X,L)$.
			
			The notion of a $T$-equivariant test configuration is defined similarly, with $G$ replaced by $T$.
		\end{definition}
		
		\begin{definition}[\hspace*{-0.6ex}\text{\cite[(120)]{Li2022Invent}, \cite[Definition 6.28]{XuKstabilitybook}}]\label{J-norm}
			Let $(\mathcal{X},\mathcal{L})$ be an algebraic $T$-equivariant test configuration for $(X,L)$, and let $\xi\in N_{\mathbb{Q}}$. Choose a positive integer $d$ such that $d\xi\in N$, and set $\pi_d:\mathbb{C}\to\mathbb{C}$, $z\mapsto z^d$. Define
			\begin{align*}
				\mathbf{J}(\mathcal{X}_\xi,\mathcal{L}_\xi)
				:=\frac{1}{d}\mathbf{J}\left(
				\left(\mathcal{X}\times_{\mathbb{C},\pi_d}\mathbb{C}\right)_{d\xi},
				\left(\pi_d^*\mathcal{L}\right)_{d\xi}
				\right),
			\end{align*}
			where $\mathcal{X}\times_{\mathbb{C},\pi_d}\mathbb{C}$ denotes the base change along $\pi_d$, and the projection $(x,z)\mapsto x$ is also denoted by $\pi_d$. Note that the right-hand side needs to be computed on the normalization of the twisted base change.
		\end{definition}
		\begin{proposition}[\hspace*{-0.6ex}\text{\cite[(2.3)]{hisamoto2020stabilitycoercivitytoricpolarizations}, \cite[Example 2.36]{Li2022Invent}}] Let $(\mathcal{X},\mathcal{L})$ be an ample algebraic $T$-equivariant test configuration for $(X,L)$, and choose a positive integer $r$ such that $r\mathcal{L}$ is a line bundle. Since the $\mathbb{C}^*$-action and $T$-action commute, their representation on $H^0(\mathcal{X}_0,kr\mathcal{L}_0)$ decomposes into joint characters $(\tau,g)\mapsto\tau^{\lambda_{k,i}}\chi_{k,i}(g)$, counted with multiplicity, for each sufficiently large integer $k$, where $1\leq i\leq N_k:=\dim H^0(\mathcal{X}_0,kr\mathcal{L}_0)$. For any $\xi\in N_{\mathbb{Q}}$, set $\xi_{k,i}:=\langle\chi_{k,i},\xi\rangle$. Then
			\begin{align*}
				\mathbf{J}(\mathcal{X}_\xi,\mathcal{L}_\xi)
				=\lim_{k\to\infty}\left(
				\max_{1\leq i\leq N_k}\frac{\lambda_{k,i}+\xi_{k,i}}{kr}
				-\frac{1}{N_k}\sum_{i=1}^{N_k}\frac{\lambda_{k,i}+\xi_{k,i}}{kr}
				\right).
			\end{align*}
		\end{proposition}
		For an algebraic test configuration $(\mathcal{X},\mathcal{L})$ of $(X,L)$, $\xi\in N$ and $\Phi$ a smooth $\xi(\mathbb{S}^1)\times\mathbb{S}^1$-invariant metric on $\mathcal{L}$ near the central fiber. Then $\Phi$ is also a smooth $\mathbb{S}^1$-invariant metric on the twisted test configuration $(\mathcal{X}_\xi,\mathcal{L}_\xi)$. If $(\varphi_t)$ denotes the ray induced by the original action, the twisted action induces a ray $(\varphi_t^\xi)$ satisfying $\omega+dd^c\varphi_t^\xi
		=\xi(e^{-t})^*(\omega+dd^c\varphi_t).$ Then Theorem \ref{slopeofJ} gives $
		\lim_{t\to\infty}\frac{J_\omega(\varphi_t^\xi)}{t}
		=\mathbf{J}(\mathcal{X}_\xi,\mathcal{L}_\xi).$ The same holds for $\xi\in N_{\mathbb{Q}}$, namely:
		\begin{theorem}[\hspace*{-0.6ex}\text{\cite[Proof of Theorem B, page 11]{hisamoto2020stabilitycoercivitytoricpolarizations}, \cite[Proof of 3.14]{Li2022Invent}}]\label{slopeoftwistJ}
			Suppose that $(\mathcal{X},\mathcal{L})$ is an algebraic $T$-equivariant test configuration for $(X,L)$, $\xi\in N_{\mathbb{Q}}\subset \operatorname{Lie}(\operatorname{Aut}_0(X,L))$ and $(\varphi_t)$ is a ray induced by a smooth $\xi(\mathbb{S}^1)\times\mathbb{S}^1$-invariant metric on $\mathcal{L}$ near the central fiber. Let $(\varphi_t^\xi)$ satisfy $\omega+dd^c\varphi_t^\xi
			=\exp(-t\xi)^*(\omega+dd^c\varphi_t)$. Then
			\begin{align*}
				\lim_{t\to\infty}\frac{J_\omega(\varphi_t^\xi)}{t}
				=\mathbf{J}(\mathcal{X}_\xi,\mathcal{L}_\xi).
			\end{align*}
		\end{theorem}
	\subsection{Coupled cscK equation and coupled K-energy}
	\label{subsec:2}
	{Let $X$ be an $n$-dimensional compact complex manifold with K\"{a}hler classes $\alpha_i$, $i=0,...,m$, on it. Given K\"ahler forms $\omega_i$ in the classes $\alpha_i$ for $i=0,\dots,m$, we say that $(\omega_i)_{i=0}^m$ satisfy the ccscK system if (\ref{ccscK}) holds.
	
	In \cite{datar2020coupled}, an infinite-dimensional moment map interpretation for the ccscK equation was introduced, in the spirit of \cite{fujiki1992moduli,Donaldson1997Fields}. We refer the reader to \cite[Section 2]{datar2020coupled} for details. As suggested in \cite[Remark 12]{datar2020coupled}, the coupled K-energy is obtained by integrating the closed one-form associated with this moment map along paths in the space of tuples of K\"ahler potentials.
	\begin{definition}\label{coupledMabuchi}The coupled K-energy (or coupled Mabuchi energy) $\mathcal{M}_{\operatorname{ccscK}}:\prod_{i=0}^{m}\mathcal{K}([\omega_i])\to \mathbb{R}$ is defined by\begin{equation}\label{coupledMabuchiDef}
			\begin{aligned}
			&\mathcal{M}_{\operatorname{ccscK}}((\omega_i(s)),(\omega_i(0))) :=-\sum_{i=1}^m\int_0^s\int_X\dot{\varphi_i}(t)\left(\frac{1}{V_i} \frac{\omega_i(t)^n}{n!}- \frac{1}{V_0}\frac{\omega_0(t)^n}{n!} \right)\wedge dt \\& - \frac{1}{V_0}\int_0^s\int_M \dot{\varphi_0}(t) \left((S_{\omega_0(t),J}-\hat{S})\frac{\omega_0(t)^n}{n!} - \sum_{i=0}^m\omega_i(t) \wedge \frac{\omega_0(t)^{n-1}}{(n-1)!} \right)\wedge dt.
		\end{aligned}
		\end{equation}where $(\omega_i(t)):=(\omega_0(t),\cdots,\omega_m(t)), t\in [0,s],$ is a smooth path from $(\omega_i(s))$ to $(\omega_i(0))$ such that $\varphi_i(t)$ is a ray of smooth function with $\omega_i(t)=\omega_i(0)+dd^c\varphi_i(t)$, and the topological constant $\hat{S}$ is given by
		\begin{align*}
			\hat{S}:=-n\frac{\left(K_X+\sum_{i=0}^m[\omega_i]\right)[\omega_0]^{n-1}}{[\omega_0]^n}.
		\end{align*}
	\end{definition}
	$\mathcal{M}_{\operatorname{ccscK}}$ is well defined, i.e. the integration on the right hand side of (\ref{coupledMabuchiDef}) is independent of the choice of smooth path. By choosing a specific ray and following the method in \cite{chen2000lower}, we can obtain a Chen-Tian formula for the coupled K-energy. This supports the extension of $\mathcal{M}_{\operatorname{ccscK}}$ to $\mathcal{H}^{1,\bar{1}}$ and then to $\mathcal{E}^1$. Using the method in \cite{BB17,BDL2017GT}, in \cite{futaki2026kenergycoupledconstantscalar} we derive the following theorem:
		\begin{theorem}[\hspace*{-0.6ex}\text{\cite{futaki2026kenergycoupledconstantscalar}}]\label{finiteenergyextension}
			Suppose $X$ is a compact connected K\"ahler manifold with K\"{a}hler forms $\omega_0,\ \cdots,\ \omega_m$. The coupled K-energy can be extended to a functional $\mathcal{M}_{\operatorname{ccscK}}:\prod_{i=0}^m\mathcal{E}^1(X,\omega_i)\to \mathbb{R}\cup\{\infty\}$ 
			using the formula for $\vec{u} := (u_0, u_1, \cdots , u_m) \in \prod_{i=0}^m\mathcal{E}^1(X,\omega_i)$
			\begin{small}
				\begin{equation}\label{finiteenergyextensionformula}
					\begin{aligned}
						&\mathcal{M}_{\operatorname{ccscK}}(\vec{u})= \mathcal{M}_{\operatorname{cscK}}(u_0)+\operatorname{E}(\vec{u}),\\
						&\operatorname{E}(\vec{u}):=\frac{\overline{S}+n}{V_0n!}\operatorname{E}_{\omega_0}(u_0)+\sum_{i=1}^m\left(\frac{1}{V_0n!}\int_Xu_i(\omega_0+dd^cu_0)^n-\frac{1}{V_in!}\operatorname{E}_{\omega_i}(u_i)+\frac{1}{V_0(n-1)!}\operatorname{E}^{\omega_i}_{\omega_0}(u_0)\right)
					\end{aligned}
				\end{equation}
			\end{small}where $V_i=\int_X\omega_i^n$, $\operatorname{E}_{\omega_i}$ is the Monge-Amp\'ere energy of $\omega_i$ and $\operatorname{E}_{\omega_0}^{\omega_i}$ is the $\omega_i$-twisted Monge-Amp\'ere energy of $\omega_0$. Thus extended, we have\\
			(i) $\mathcal{M}_{\operatorname{ccscK}}|_{\prod_{i=0}^m\mathcal{E}^1(X,\omega_i)}$ is the greatest $\prod_{i=0}^m d_{1,\omega_i}$-lsc extension of $\mathcal{M}_{\operatorname{ccscK}}|_{\prod_{i=0}^m\mathcal{H}_{\omega_i}}$.\\ 
			(ii) $\mathcal{M}_{\operatorname{ccscK}}|_{\prod_{i=0}^m\mathcal{E}^1(X,\omega_i)}$ is convex along any tuple of finite-energy geodesics in $\prod_{i=0}^m\mathcal{E}^1(X,\omega_i)$.\\
			(iii) $\operatorname{E}(\vec{u})$ is continuous with respect to $\prod_{i=0}^m d_{1,\omega_i}$ and bounded on any $\prod_{i=0}^m d_{1,\omega_i}$-bounded set.\\
			(iv) Let $\varphi_i,\varphi_i'\in \mathcal{H}(\omega_i)$ and $\varphi_i(t)$ be the weak geodesic in $\mathcal{H}^{1,\bar{1}}(\omega_i)$ connecting them, then $\mathcal{M}_{\operatorname{ccscK}}((\omega_i+dd^c\varphi_i(t)),(\omega_i))$ is continuous and convex in $t$. In particular\begin{equation}\label{minimize1}
				\begin{aligned}
					&\lim_{t\to 0}\frac{\mathcal{M}_{\operatorname{ccscK}}((\omega_i+dd^c\varphi_i(t)),(\omega_i))-\mathcal{M}_{\operatorname{ccscK}}((\omega_i+dd^c\varphi_i(0)),(\omega_i))}{t}\\ &\geq \frac{1}{n!}\left[\frac{1}{V_0}\int_X\dot{\varphi_0}(0)\left((\hat{S}-S_{\omega_0(0)})\omega_0(0)^n+\sum_{i=0}^mn\omega_i(0)\wedge{\omega_0}(0)^{n-1}\right)\right. \\&\ \left. +\sum_{i=1}^m\dot{\varphi_i}(0)\left(\frac{\omega_0(0)^n}{V_0}-\frac{\omega_i(0)^n}{V_i}\right)\right]
				\end{aligned}
			\end{equation}where $\omega_i(t)=\omega_i+dd^c\varphi_i(t).$\\
			(v) Let $(\mathcal{X}_i,\mathcal{L}_i)$ be ample algebraic test configurations for $(X,L_i)$ for each $i$. Then for any smooth strictly positive metrics $\Phi_i$ on $\mathcal{L}_i$ near the central fiber (see \cite[Section 1.1]{boucksom2019} and \cite[Definition 2.3]{Li2022Invent} for metrics on $\mathbb{Q}$-line bundles over complex varieties), we have
			\begin{equation}\label{ourslopealg}
				\begin{aligned}
					\lim_{t\to\infty}\frac{\mathcal{M}_{\operatorname{ccscK}}\left((\omega_i(t)),(\omega_i)\right)}{t}&=\operatorname{M}^{\operatorname{NA}}(\mathcal{X}_0, \mathcal{L}_0)+\frac{S}{V_0(n+1)!}(\overline{\mathcal{L}}_0^{n+1})\\ &\quad -\sum_{i=1}^m\frac{1}{V_i(n+1)!}(\overline{\mathcal{L}}_{i}^{n+1})+\frac{1}{V_0n!}\sum_{i=1}^m(\overline{\mathcal{L}}_i\cdot\overline{\mathcal{L}}_0^n),
				\end{aligned}
			\end{equation}where $\operatorname{M}^{\operatorname{NA}}(\mathcal{X}_0,\mathcal{L}_0)$ denotes the non-Archimedean Mabuchi functional of $(\mathcal{X}_0,\mathcal{L}_0)$ (c.f. \cite{boucksom2017uniform,boucksom2019} and \cite[Definition 3.15]{sjostrom2018k}), $\omega_i$ is a reference metric in $c_1(L_i)$, $\omega_i(t) = dd^c\phi_i(t)$ and $\phi_i(t)$ is the ray of smooth positive metrics on $L_i$ corresponding to $\Phi_i$. The intersection numbers on the right hand side of (\ref{ourslopealg}) are given by pulling back the cohomology classes $c_1(\overline{\mathcal{L}}_i)$ to a smooth test configuration $\mathcal{X}$ that dominates all $\mathcal{X}_i$ (c.f. \cite[Section 6.6]{boucksom2017uniform} and \cite[Section 3.1]{sjostrom2018k}).\\
			(vi) Identity (\ref{ourslopealg}) holds for any tuple of smooth, dominating, relatively K\"ahler, cohomological test configurations, along any tuple of $\mathcal{C}^\infty$-compatible subgeodesic rays.
		\end{theorem}
		
\section{Regularity of the weak minimizers of the coupled K-energy}\label{sec:3} 
	In this section, we will fully reproduce the proof of \cite[Theorem 1.4]{BDL2020ENS} in the coupled case. We call a tuple of finite-energy geodesics a tuple-geodesic for simplicity, and set\begin{align*}
		&\mathcal{E}^1:=\prod_{i=0}^{m}\mathcal{E}^1(X,\omega_i),\ \mathcal{E}^1_0:=\prod_{i=0}^{m}(\mathcal{E}^1(X,\omega_i)\cap\operatorname{E}_{\omega_i}^{-1}(0)),\\
		&\mathscr{M}:=\left\{(u_i)_{i=0}^m\in \mathcal{E}_0^1:\mathcal{M}_{\operatorname{ccscK}}(u_0,\cdots,u_m)=\inf_{\mathcal{E}^1}\mathcal{M}_{\operatorname{ccscK}}\right\},\\
		&\operatorname{E}_i:=\operatorname{E}_{\omega_i},\  \operatorname{E}_i^{\chi}=\operatorname{E}_{\omega_i}^\chi.
	\end{align*}We define\begin{align*}
		\mathcal{M}^{\chi}(u_0,\cdots,u_m):=\mathcal{M}_{\operatorname{ccscK}}(u_0,\cdots,u_m)+\frac{1}{V_0n!}\operatorname{E}_{0}^\chi(u_0)-\frac{1}{V_0^2n!}\left( \int_X\chi\wedge\omega_0^{n-1} \right) \operatorname{E}_{0}(u_0),
	\end{align*}called the twisted coupled K-energy.
	\subsection{The continuity method}\label{subsec:3}
	\begin{lemma}\label{3.3}
		Given a smooth $(1,1)$-form $\chi,\ \vec{u}(0)=(u_i(0))_{i=0}^m\in \prod_{i=0}^m\mathcal{E}^1(X,\omega_i),\ \vec{u}(1)=(u_i(1))_{i=0}^m\in \prod_{i=0}^m\mathcal{H}_{\omega_i}$, and $\vec{u}(t)$ the tuple-geodesic connecting them, then\begin{small}
			\begin{align*}
				&\lim_{t\to 0^+}\frac{\mathcal{M}^\chi(\vec{u}(t))-\mathcal{M}^\chi(\vec{u}(0))}{t}\geq \frac{1}{n!}\int_X\ \sum_{i=1}^m\dot{u}_i(0)\left(\frac{\omega_0(0)^n}{V_0}-\frac{\omega_i(0)^n}{V_i}\right)\\&+\frac{1}{n!V_0}\int_X\dot{u}_0(0)\left(\left(\hat{S}-S_{\omega_0(0)}-\frac{\int_X\chi\wedge\omega_0(0)^{n-1}}{V_0}\right)\omega_0(0)^n+\sum_{i=0}^mn\omega_i(0)\wedge{\omega_0}(0)^{n-1}+\chi\wedge{\omega_0}(0)^{n-1}\right).
			\end{align*}
		\end{small}In particular, when $\chi=0$, this shows that $(\omega_i)_{i=0}^m\in \mathscr{M}$ for any tuple of coupled cscK metrics $\omega_i,i=0,\cdots,m$.
	\end{lemma}
	\begin{proof}
		The proof is the same as \cite[Lemma 3.3]{BDL2020ENS}, by using (\ref{minimize1}), \cite[Lemma 3.4 (i)]{BDL2020ENS} and dominated convergence theorem.
		
		Fix $t\in [0,1]$. By Theorem \ref{finiteenergyextension}, $\mathcal{M}_{\operatorname{ccscK}}|_{\prod_{i=0}^m\mathcal{E}^1(X,\omega_i)}$ is the greatest $\prod_{i=0}^m\,d_{1,\omega_i}$-lsc extension of (\ref{coupledMabuchiDef}).
So there exists $\vec{u}^k(t)\in \prod_{i=0}^m\mathcal{H}_{\omega_i}$ such that $d_{1,\omega_i}(u_i^k(t),u_i(t))\to 0$ and $\mathcal{M}_{\operatorname{ccscK}}(\vec{u}^k(t))\to \mathcal{M}_{\operatorname{ccscK}}(\vec{u}(t))$. Since $\operatorname{E}_0$ and $\operatorname{E}_0^\chi$ are $d_{1,\omega_0}$-continuous by \cite[Proposition 4.1, Proposition 4.4]{BDL2017GT}, we know that $\mathcal{M}^\chi(\vec{u}^k(t))\to \mathcal{M}^\chi(\vec{u}(t))$.
		
		Let $[0,t]\ni l\mapsto \vec{v}^k(l)$ be the tuple of weak $\mathcal{C}^{1,\bar{1}}$ geodesics connecting $\vec{u}(0)=\vec{v}^k(0)$ and $\vec{u}^k(t)=\vec{v}^k(t)$. Then by (\ref{minimize1}), we have\begin{small}
			\begin{align*}
				&\lim_{t\to 0^+}\frac{\mathcal{M}^\chi(\vec{u}^k(t))-\mathcal{M}^\chi(\vec{u}^k(0))}{t}\geq \frac{1}{n!}\int_X\ \sum_{i=1}^m\dot{u}_i^k(0)\left(\frac{\omega_0(0)^n}{V_0}-\frac{\omega_i(0)^n}{V_i}\right)\\&+\frac{1}{n!V_0}\int_X\dot{u}_0^k(0)\left(\left(\hat{S}-S_{\omega_0(0)}-\frac{\int_X\chi\wedge\omega_0(0)^{n-1}}{V_0}\right)\omega_0(0)^n+\sum_{i=0}^mn\omega_i(0)\wedge{\omega_0}(0)^{n-1}+\chi\wedge{\omega_0}(0)^{n-1}\right).
			\end{align*}\end{small}By \cite[Lemma 3.4 (i)]{BDL2020ENS}, there exists subsequence $k_j\to\infty$ and $f_i\in L^1(\omega_i^n)$ such that $\dot{u}_i^{k_j}(0)\to \dot{u}_i(0)$ a.e. and $|\dot{u}_i^{k_j}(0)|\leq f_i$. Using dominated convergence theorem, we obtain the conclusion.
	\end{proof}
	\begin{lemma}\label{2.2}\mbox{}\\
		(i) $\mathscr{M}$ is geodesically convex.\\
		(ii) Given a K\"{a}hler form $\chi$, if there exists a minimizer of $\mathcal{M}^{\chi}$, then it is unique up to constant.
	\end{lemma}
	\begin{proof}
		(i) By Theorem \ref{finiteenergyextension}, $\mathcal{M}_{\operatorname{ccscK}}(u_0,\cdots,u_m)$ is convex along tuple-geodesic. If there are two minimizers, then $\mathcal{M}_{\operatorname{ccscK}}$ is constant along the tuple-geodesic connecting them.
		
		(ii) Suppose that there are two minimizers $(u_i^1)$ and $(u_i^2)$ of $\mathcal{M}^{\chi}$. Note that $\mathcal{M}_{\operatorname{ccscK}}$ and $\operatorname{E}_{0}^\chi(u_0)-\frac{1}{V_0}\left(\int_X\chi\wedge\omega_0^{n-1}\right)\operatorname{E}_{0}(u_0)$ 
are convex and then linear along the tuple-geodesic connecting them. In particular $\operatorname{E}_{0}^\chi(u_0)$ is linear along this tuple-geodesic. By \cite[Theorem 4.12]{BDL2017GT}, $u_0^1=u_0^2+C_0$. 
		
		Note that by (\ref{finiteenergyextensionformula})\begin{align*}
			&\mathcal{M}_{\operatorname{ccscK}}(u_0,\cdots,u_m)=\frac{1}{V_0n!}\int_Xu_i(\omega_0+dd^cu_0)^n-\frac{1}{V_in!}\operatorname{E}_{i}(u_i)+\text{function of }u_{j\neq i}
		\end{align*}for $i>0$. So $u_i^1$ and $u_i^2$ are minimizers of\begin{align*}
			\frac{1}{V_0}\int_Xu(\omega_0+dd^cu_0)^n-\frac{1}{V_i}\operatorname{E}_{i}(u)
		\end{align*}in $\mathcal{E}^1(X,\omega_i)$. By \cite[Theorem A]{BBGZ}, we have\begin{align*}
			\frac{(\omega_0+dd^cu_0)^n}{V_0}=\frac{(\omega_i+dd^cu_i^1)^n}{V_i}=\frac{(\omega_i+dd^cu_i^2)^n}{V_i},
		\end{align*}and $u_i^1=u_i^2+C_i$ by \cite{Dinew2009}.
	\end{proof}
	\begin{lemma}\label{GPT0}
		Suppose we have K\"{a}hler forms $\omega,\omega'$. Then there exists constant $C$ depending on $\omega,\omega'$ such that for any pairs $(u,v)$ in $\mathcal{E}^1(X,\omega)\times \mathcal{E}^1(X,\omega')$ with\begin{align*}
			\frac{(\omega+dd^cu)^n}{[\omega]^n}=\frac{(\omega'+dd^cv)^n}{[\omega']^n},\ \sup_Xu=\sup_Xv=0\ \text{or}\ \operatorname{E}_{\omega'}(u)=\operatorname{E}_{\omega}(v)=0,
		\end{align*}we have\begin{align*}
			d_{1,\omega'}(0,u)\leq C(1+d_{1,\omega}(0,v)).
		\end{align*}
	\end{lemma}
	\begin{proof}
		Take $\mu=\frac{(\omega+dd^cu)^n}{[\omega]^n}=\frac{(\omega'+dd^cv)^n}{[\omega']^n}$, then by Theorem \ref{BJsynthetic} (iii), there exists $C$ depending only on $\omega,\omega'$ such that\begin{align*}
			\operatorname{E}_{\omega}^*(\mu)\leq C(\operatorname{E}_{\omega'}^*(\mu)+1).
		\end{align*}By \cite[Theorem 4.7]{BBGZ}, \begin{align*}
			\operatorname{E}_{\omega}^*(\mu)&=\inf_{w\in\mathcal{E}^1(X,\omega)}\left\{\int_Xwd\mu-\frac{1}{V_\omega}\operatorname{E}_\omega(w)\right\}\\&=\int_Xu\frac{(\omega+dd^cu)^n}{V_\omega}-\frac{1}{V_\omega}\operatorname{E}_\omega(u)=\frac{1}{V_{\omega}}\left(J_{\omega}(u)-I_{\omega}(u,0)\right),
		\end{align*}
			and the same holds for $v$. Note that by (\ref{AubinJinequality})\begin{align*}
			-\frac{1}{n}J_{\omega}(u)\geq J_{\omega}(u)-I_{\omega}(u,0)\geq -nJ_{\omega}(u).
		\end{align*}Thus there exists $C$ depending only on $\omega,\omega'$ such that\begin{align}\label{Jcontrol}
			J_{\omega'}(v)\leq C(J_{\omega}(u)+1).
		\end{align}

		Suppose first that $\operatorname{E}_{\omega}(u)=\operatorname{E}_{\omega'}(v)=0$. Then by \cite[Proposition 5.5]{DarvasRubinstein} we obtain the
		conclusion of the Lemma in this case.
		
		Next, suppose that $\sup_Xu=\sup_Xv=0$. Then (\ref{Jcontrol}) still holds. Note that by submean value inequality (see for example \cite[Proposition 2.7]{GZ05}, \cite[Proposition 8.5]{GZ17}), there exists $C'$ depending only on $\omega,\omega'$ that\begin{align*}
			0\leq -\int_Xu\omega^n\leq C',\ 0\leq -\int_Xv(\omega')^{n}\leq C'.
		\end{align*}Thus\begin{align*}
			J_{\omega}(u)+C'=\int_Xu\omega^n-\operatorname{E}_{\omega}(u)+C'\geq -\operatorname{E}_{\omega}(u)\geq \int_Xu\omega^n-\operatorname{E}_{\omega}(u)=J_{\omega}(u).
		\end{align*}Same estimate holds for $v$. On the other hand, by \cite[Corollary 4.14]{Darvas2}, we have $d_{1,\omega}(0,u)=-\frac{1}{V_{\omega}}\operatorname{E}_{\omega}(u)$ and $d_{1,\omega'}(0,v)=-\frac{1}{V_{\omega'}}\operatorname{E}_{\omega'}(v)$. So we have $J_{\omega}(u)+C'\geq V_\omega d_{1,\omega}(0,u)\geq J_{\omega}(u)$, $J_{\omega'}(v)+C'\geq V_{\omega'}d_{1,\omega'}(0,v)\geq J_{\omega'}(v)$ and then the Lemma follows by (\ref{Jcontrol}).
	\end{proof}
	\begin{proposition}\label{3.1}
		Assume that $\mathscr{M}$ is nonempty and $u\in \mathcal{H}_{\omega_0}\cap\operatorname{E}^{-1}_{0}(0)$. Then for any $\lambda>0$, there exists a unique minimizer $\vec{v}(\lambda)=(v_i(\lambda))$ in $\mathcal{E}_0^1$ of $\mathcal{M}^{\lambda\omega_{0,u}}$. The curve $\lambda\mapsto (v_i(\lambda))$ is $d_1$-continuous, $d_1$-bounded. Further, $\vec{v}(0):=\lim_{\lambda\to 0}\vec{v}(\lambda)$ exists, and $v_0(0)$ is the unique minimizer of $\operatorname{E}_{0}^{\omega_{0,u}}$ on $\mathscr{M}$. Additionally, for any $\vec{w}\in \mathscr{M}$, we have\begin{align}\label{23}
			I_{\omega_0}(v_0(\lambda),u)\leq n(n+1)I_{\omega_0}(w_0,u),
		\end{align}where $I_{\omega_0}(u,v):=\int_X(u-v)(\omega_{0,v}^n-\omega_{0,u}^n)$ is the Aubin $I$-functional for $\omega_0$.
	\end{proposition}
	\begin{proof}
		Fix $\lambda>0$. Let
			$\vec{v}^k:=(v^k_i)\in\mathcal{E}^1_0$ be a minimizing sequence of $\mathcal{M}^{\lambda\omega_{0,u}}$. By \cite[Theorem A]{BBGZ}, we can assume that for each $k$,
			\begin{align*}
				\frac{1}{V_0n!}\int_Xv_i^k(\omega_0+dd^cv_0^k)^n-\frac{1}{V_in!}\operatorname{E}_{i}(v_i^k)=\inf_{v\in\mathcal{E}^1(X,\omega_i)}\left\{\frac{1}{V_0n!}\int_Xv(\omega_0+dd^cv_0^k)^n-\frac{1}{V_in!}\operatorname{E}_{i}(v)\right\}
			\end{align*}and thus
			\begin{align}\label{MAequal}
				\frac{(\omega_i+dd^cv^k_i)^n}{V_i}=\frac{(\omega_0+dd^cv^k_0)^n}{V_0}.
		\end{align}
		By \cite[(11)]{BDL2020ENS}, we have $\operatorname{E}_{0}^{\omega_{0,u}}(v^k_0)\geq \operatorname{E}_{0}^{\omega_{0,u}}(u)$, i.e. $\operatorname{E}_{0}^{\omega_{0,u}}(v^k_0)$ is bounded from below. Since $\mathscr{M}\neq \varnothing$, $\mathcal{M}_{\operatorname{ccscK}}$ is bounded form below and so is $\mathcal{M}^{\lambda\omega_{0,u}}(\vec{v}^k)=\mathcal{M}_{\operatorname{ccscK}}(\vec{v}^k)+\frac{\lambda}{V_0n!}\operatorname{E}_{0}^{\omega_{0,u}}(v_0^k)$ (recall that $\operatorname{E}_{0}=0$ on $\mathcal{E}^1_0$). Although $\mathcal{M}_{\operatorname{ccscK}}$ and $\mathcal{M}^{\lambda\omega_{0,u}}$ may take the value $\infty$, our sequence
			satisfies $\mathcal{M}^{\lambda\omega_{0,u}}(\vec{v}^k)\to\inf_{\mathcal{E}_0^1}\mathcal{M}^{\lambda\omega_{0,u}}<\infty$.
			Thus, after discarding finitely many terms, we may assume that
			$\mathcal{M}^{\lambda\omega_{0,u}}(\vec{v}^k)$ is bounded above for every $k$. These lower bounds together give that both $\mathcal{M}_{\operatorname{ccscK}}(\vec{v}^k)$ and $\operatorname{E}_{0}^{\omega_{0,u}}(v_0^k)$ are in fact uniformly bounded.
		
		By \cite[Proposition 5.5]{DarvasRubinstein}, $d_{1,\omega_0}(0,v_0^k)\leq C(J_{\omega_0}(v_0^k)+1)$ for some $C>0$. By (\ref{AubinJinequality}), $J_{\omega_0}(v_0^k)\leq I_{\omega_0}(0,v_0^k)$. Note that by \cite[Theorem 1.8]{BBEGZ19}, Aubin $I$-functional satisfies a quasi-triangle inequality that\begin{align*}
			I_{\omega_0}(0,v_0^k)\leq c(I_{\omega_0}(0,u)+I_{\omega_0}(u,v_0^k)),
		\end{align*}thus by \cite[(11)]{BDL2020ENS}, we have\begin{equation}\label{EcontrolD}
			\begin{aligned}
				d_{1,\omega_0}(0,v_0^k)&\leq \max\{C,cC\}(1+I_{\omega_0}(0,u)+I_{\omega_0}(u,v_0^k))\\&\leq \max\{C,cC\}(1+I_{\omega_0}(0,u)+\operatorname{E}_{0}^{\omega_{0,u}}(v^k_0)- \operatorname{E}_{0}^{\omega_{0,u}}(u))
			\end{aligned}
		\end{equation} i.e. $d_{1,\omega_0}(0,v_0^k)$ is uniformly bounded. By Lemma \ref{GPT0}, $d_{1,\omega_i}(0,v_i^k)$ is uniformly bounded.
		
		Since $\mathcal{M}_{\operatorname{ccscK}}(\vec{v})=\operatorname{Ent}\left((\omega_0+dd^cv_0)^n,\omega_0^n\right)+\text{Energy part}$ with Energy part bounded on $d_1$-bounded subsets by Theorem \ref{finiteenergyextension} and \cite[Proposition 4.1, Proposition 4.4]{BDL2017GT}, we have\begin{align*}
			0\leq\operatorname{Ent}\left((\omega_0+dd^cv_0^k)^n,\omega_0^n\right)
		\end{align*}is uniformly bounded. By (\ref{MAequal}), \begin{align*}
				0\leq\operatorname{Ent}\left((\omega_i+dd^cv_i^k)^n,\frac{V_i}{V_0}\omega_0^n\right)
			\end{align*}is also uniformly bounded. Therefore by \cite[Theorem 2.17]{BBEGZ19} (see also \cite[Theorem 5.6]{DarvasRubinstein}), there exists a subsequence of $(\vec{v}^k)_{k=1}^\infty$ that converges to some $\vec{v}(\lambda)$. By $d_1$-lsc of $\mathcal{M}_{\operatorname{ccscK}}$ and $d_1$-continuity of $\operatorname{E}_0,\operatorname{E}_0^{\lambda\omega_{0,u}}$ we know that $\vec{v}(\lambda)$ is a minimizer of $\mathcal{M}^{\lambda\omega_{0,u}}$ and it is unique by Lemma \ref{2.2}.
		
		Now we prove (\ref{23}). Choose any $\vec{w} \in \mathscr{M}$. Since $\vec{v}(\lambda)$ and $\vec{w}$ minimize $\mathcal{M}^{\lambda\omega_{0,u}}$ and $\mathcal{M}_{\operatorname{ccscK}}$ respectively, we have the following:\begin{equation}\label{trick}
			\begin{aligned}
				&\mathcal{M}_{\operatorname{ccscK}}(\vec{w})+\frac{\lambda}{V_0n!}\operatorname{E}_{0}^{\omega_{0,u}}(v_0(\lambda))\leq\mathcal{M}_{\operatorname{ccscK}}(\vec{v}(\lambda))+\frac{\lambda}{V_0n!}\operatorname{E}_{0}^{\omega_{0,u}}(v_0(\lambda))\\=&\  \mathcal{M}^{\lambda\omega_{0,u}}(\vec{v}(\lambda))\leq\mathcal{M}^{\lambda\omega_{0,u}}(\vec{w}) =\mathcal{M}_{\operatorname{ccscK}}(\vec{w})+\frac{\lambda}{V_0n!}\operatorname{E}_{0}^{\omega_{0,u}}(w_0).
			\end{aligned}
		\end{equation} Thus $\operatorname{E}_{0}^{\omega_{0,u}}(v_0(\lambda))\leq \operatorname{E}_{0}^{\omega_{0,u}}(w_0)$. By \cite[(11)]{BDL2020ENS}, we have\begin{align*}
			\frac{1}{n(n+1)}I_{\omega_0}(v_0(\lambda),u)\leq \operatorname{E}_{0}^{\omega_{0,u}}(v_0(\lambda))-\operatorname{E}_{0}^{\omega_{0,u}}(u)\leq \operatorname{E}_{0}^{\omega_{0,u}}(w_0)-\operatorname{E}_{0}^{\omega_{0,u}}(u)\leq I_{\omega_0}(w_0,u),
		\end{align*}so we get (\ref{23}).
		
		Next we prove that $(v_i(\lambda))$ is $d_{1,\omega_i}$-bounded and relatively $d_{1,\omega_i}$-compact. By (\ref{23}) and the quasi-triangle inequality \cite[Theorem 1.8]{BBEGZ19} of Aubin $I$-functional, we have   \begin{align*}
			I_{\omega_0}(v_0(\lambda),0)\leq c\left(I_{\omega_0}(v_0(\lambda),u)+I_{\omega_0}(u,0)\right)\leq c\left(n(n+1)I_{\omega_0}(w,u)+I_{\omega_0}(u,0)\right)
		\end{align*}for any $w\in\mathscr{M}$. Thus $I_{\omega_0}(v_0(\lambda),0)$ is uniformly bounded for $\lambda\in (0,1]$. Since $\operatorname{E}_{0}(v_0(\lambda))=0$, by (\ref{9ofBDL2020ENS}) we have $\int_X v_0(\lambda)\,\omega_{0,v_0(\lambda)}^{n}\leq 0\leq \int_X v_0(\lambda)\,\omega_0^{n}$. From this and the definition of the Aubin $I$-functional we see that $\int_X v_0(\lambda)\,\omega_0^{n}$ is uniformly bounded. Thus \cite[Proposition 2.7]{GZ05} reveals that $\sup_Xv_0(\lambda)$ is uniformly
		bounded. Hence \cite[Proposition 5.5]{DarvasRubinstein} implies that $d_{1,\omega_0}(0,v_0({\lambda}))$
		is uniformly bounded for $\lambda>0$. Note that as minimizer of $\mathcal{M}^{\lambda\omega_{0,u}}$, by the proof of Lemma \ref{2.2} (ii), we have\begin{align}\label{MAequal1}
				\frac{(\omega_0+dd^cv_0(\lambda))^n}{V_0}=\frac{(\omega_i+dd^cv_i(\lambda))^n}{V_i},
			\end{align} and thus by Lemma \ref{GPT0}, $d_{1,\omega_i}(0,v_i(\lambda))$ is uniformly bounded for $\lambda>0$. Observe now that we have a trivial upper
		bound
		\[
		\mathcal{M}^{\lambda\omega_{0,u}}(\vec{v}(\lambda))\leq \mathcal{M}^{\lambda\omega_{0,u}}(0)=\mathcal{M}_{\operatorname{ccscK}}(0).
		\]
		Since all terms except the entropy in the expression of $\mathcal{M}^{\lambda\omega_{0,u}}(\vec{v}(\lambda))$ are bounded on any  $\prod_{i=0}^md_{1,\omega_i}$-bounded subsets by Theorem \ref{finiteenergyextension} and \cite[Proposition 4.1, Proposition 4.4]{BDL2017GT}, it follows that
			\[
			0\leq \operatorname{Ent}\left((\omega_0+dd^cv_0(\lambda))^n,\omega_0^n\right)=\operatorname{Ent}\left(\frac{V_0}{V_i}(\omega_i+dd^cv_i(\lambda))^n,\omega_0^n\right)
			\]
			is also uniformly bounded from above, ultimately giving that
			$(v_i(\lambda))_{\lambda>0}$ is relatively $d_1$-compact, again by \cite[Theorem 2.17]{BBEGZ19}.
		
		We now prove the $d_{1,\omega_i}$-continuity of $v_i(\lambda)$ for $\lambda>0$. It suffices to prove that any limit of $\vec{v}(\lambda_k)$ coincides with $\vec{v}(\lambda)$ when $\lambda_k\to\lambda>0$. Note that for any $\vec{h}\in \mathcal{E}^1$, we have\begin{align*}
			\mathcal{M}^{\lambda_{k_j}\omega_{0,u}}(\vec{v}(\lambda_{k_j}))\leq \mathcal{M}^{\lambda_{k_j}\omega_{0,u}}(\vec{h}).
		\end{align*}Letting $j\to\infty$, by the $\prod_{i=0}^m\,d_{1,\omega_i}$-lower semicontinuity of $\mathcal{M}_{\operatorname{ccscK}}$ and the joint continuity of $(v,\lambda)\mapsto \operatorname{E}_0^{\lambda\omega_{0,u}}(v)$, we have\begin{align*}
			\mathcal{M}^{\lambda\omega_{0,u}}\left(\lim_{j\to\infty}\vec{v}(\lambda_{k_j})\right)\leq \mathcal{M}^{\lambda\omega_{0,u}}(\vec{h}).
		\end{align*}Then $\lim_{j\to\infty}\vec{v}(\lambda_{k_j})=\vec{v}(\lambda)$ by Lemma \ref{2.2} (ii).
		
		Consider the case $\lambda_k\to 0$. It suffices to prove that any limit of $\vec{v}(\lambda_k)$ coincides. Suppose that $\vec{p}$ is a limit of $\vec{v}(\lambda_k)$. By the joint lower semi-continuity of $(\vec{v},\lambda)\mapsto \mathcal{M}^{\lambda\omega_{0,u}}(\vec{v})$ and the continuity of $\lambda\mapsto \mathcal{M}^{\lambda\omega_{0,u}}(\vec{h})$, we know that $\vec{p} \in\mathscr{M}$. Recall that by (\ref{trick})\begin{align*}
			\operatorname{E}_{0}^{\omega_{0,u}}(v_0(\lambda_k))\leq \operatorname{E}_{0}^{\omega_{0,u}}(w_0)
		\end{align*} for any $\vec{w}\in\mathscr{M}$. Let $\lambda_k\to 0$, we have\begin{align*}
			\operatorname{E}_{0}^{\omega_{0,u}}(p_0)\leq \operatorname{E}_{0}^{\omega_{0,u}}(w_0)
		\end{align*}and thus $\vec{p}$ is a minimizer of $\operatorname{E}_{0}^{\omega_{0,u}}$ in $\mathscr{M}$. Since $\mathscr{M}$ is geodesically 
		convex by Lemma \ref{2.2} (i), for any minimizer $\vec{q}$ of $\operatorname{E}_{0}^{\omega_{0,u}}$ in $\mathscr{M}$, there is a finite energy geodesic connecting $p_0$ and $q_0$, along which the energy $\operatorname{E}_{0}^{\omega_{0,u}}$ is constant and thus linear. So by \cite[Theorem 4.12]{BDL2017GT}, we have $p_0=q_0$. Since $\vec{p}$ and $\vec{q}$ minimize $\mathcal{M}_{\operatorname{ccscK}}$, they satisfy (\ref{MAequal}) and thus $\vec{p}=\vec{q}$ by \cite{Dinew2009}.
	\end{proof}
	\subsection{Coupled Matsushima--Lichnerowicz decomposition}\label{subsec:4}
	\begin{proposition}\label{HessofCoupledMabuchi}
		Let $(\omega_i)_{i=0}^m$ be a tuple of coupled cscK metrics, then for any $\vec{f}:=(f_0,\cdots,f_m)$ and $\vec{g}:=(g_0,\cdots,g_m)$ in $(\mathcal{C}^\infty(X))^m$, the affine Hessian $\operatorname{Hess}\mathcal{M}_{\operatorname{ccscK}}|_{(\omega_i)}(\vec{f},\vec{g})$ can be computed by
		\begin{equation}\label{Hess1}
			\begin{aligned}
				&\operatorname{Hess}\mathcal{M}_{\operatorname{ccscK}}|_{(\omega_i)}(\vec{f},\vec{g}):=\frac{d}{dt}\bigg|_{t=0}d\mathcal{M}_{\operatorname{ccscK}}|_{(\omega_i+tdd^cf_i)}(\vec{g})\\=&\  \frac{1}{V_02\pi n!}\int_X\left(\sum_{i=0}^mg_i\left(\Delta_{\omega_0}f_0 -\Delta_{\omega_i}f_i \right)+ g_0\left(\frac{1}{2\pi}\Delta_{\omega_0}^2f_0 +  2\pi\braket{\theta,dd^cf_0}_{\omega_0}+\sum_{i=0}^{m}\Delta_{\omega_0}f_i\right)\right)\omega_0^n,
			\end{aligned}
		\end{equation}where $\theta=\operatorname{Ric}(\omega_0)-\sum_{i=0}^m\omega_i$. Furthermore we have
		\begin{align}\label{Hess4}
			\operatorname{Hess}\mathcal{M}_{\operatorname{ccscK}}|_{(\omega_i)}(\vec{f},\vec{f})=\frac{1}{32\pi^2V_0n!}
			\int_X
			|\mathcal{L}_{X_0}J|_{\omega_0}^2\omega_0^n+
			\sum_{i=1}^m\frac{1}{4\pi V_in!}
			\int_X
			|X_i-X_0|_{\omega_i}^2\omega_i^n,
		\end{align}where $X_i$ is the Hamilitonian vector field of $f_i$, i.e. $df_i=-\iota_{X_i}\omega_i$, $J$ is the complex structure on the K\"{a}hler manifold $X$ and $|*|_{\omega_i}^2$ is the norm corresponding to $\omega_i$.
	\end{proposition}
	\begin{proof}
		Recall by (\ref{coupledMabuchiDef})\begin{align*}
			&d\mathcal{M}_{\operatorname{ccscK}}|_{(\omega_i+tdd^cf_i)}(\vec{g})=-\sum_{i=1}^m\int_Xg_i\left(\frac{1}{V_i} \frac{(\omega_i+tdd^cf_i)^n}{n!}- \frac{1}{V_0}\frac{(\omega_0+tdd^cf_0)^n}{n!} \right) \\& - \frac{1}{V_0}\int_M g_0 \left((S_{\omega_0+tdd^cf_0,J}-\hat{S})\frac{(\omega_0+tdd^cf_0)^n}{n!} - \sum_{i=0}^m(\omega_i+tdd^cf_i) \wedge \frac{(\omega_0+tdd^cf_0)^{n-1}}{(n-1)!} \right),
		\end{align*}and thus\begin{small}
			\begin{align}
				&\operatorname{Hess}\mathcal{M}_{\operatorname{ccscK}}|_{(\omega_i)}(\vec{f},\vec{g})=\frac{d}{dt}\bigg|_{t=0}\left(-\sum_{i=1}^m\int_Xg_i\left(\frac{1}{V_i} \frac{(\omega_i+tdd^cf_i)^n}{n!}- \frac{1}{V_0}\frac{(\omega_0+tdd^cf_0)^n}{n!} \right) \right.\notag\\&\ \left.- \frac{1}{V_0}\int_X g_0 \left((S_{\omega_0+tdd^cf_0,J}-\hat{S})\frac{(\omega_0+tdd^cf_0)^n}{n!} - \sum_{i=0}^m(\omega_i+tdd^cf_i) \wedge \frac{(\omega_0+tdd^cf_0)^{n-1}}{(n-1)!} \right)\right) 
				\notag\\& = -\sum_{i=1}^m\int_Xg_i\left(\frac{1}{V_i}dd^cf_i\wedge \frac{\omega_i^{n-1}}{(n-1)!}- \frac{1}{V_0}dd^cf_0\wedge\frac{\omega_0^{n-1}}{(n-1)!} \right)\notag\\&\ + \frac{1}{V_0}\int_X g_0\left(\left( \frac{d}{dt}\bigg|_{t=0}dd^c\log\left(\omega_0+tdd^cf_0\right)^n\right)\wedge\frac{\omega_0^{n-1}}{(n-1)!} - \operatorname{Ric}(\omega_0)\wedge dd^cf_0\wedge\frac{\omega_0^{n-2}}{(n-2)!} \right)\notag\\&\ - \frac{1}{V_0}\int_X g_0 \left(-\hat{S}dd^cf_0\wedge\frac{\omega_0^{n-1}}{(n-1)!} - \sum_{i=0}^m\omega_i \wedge dd^cf_0\wedge\frac{\omega_0^{n-2}}{(n-2)!} \right)+ \frac{1}{V_0}\int_X g_0 \sum_{i=0}^mdd^cf_i\wedge\frac{\omega_0^{n-1}}{(n-1)!}
				\label{Hessofhused}\\& = -\sum_{i=1}^m\int_Xg_i\left(\frac{1}{V_i}dd^cf_i\wedge \frac{\omega_i^{n-1}}{(n-1)!}- \frac{1}{V_0}dd^cf_0\wedge\frac{\omega_0^{n-1}}{(n-1)!} \right)\notag\\&\ - \frac{1}{V_0}\int_X g_0 \left(-\hat{S}dd^cf_0\wedge\frac{\omega_0^{n-1}}{(n-1)!} - \sum_{i=0}^m\omega_i \wedge dd^cf_0\wedge\frac{\omega_0^{n-2}}{(n-2)!} \right)+ \frac{1}{V_0}\int_X g_0 \sum_{i=0}^mdd^cf_i\wedge\frac{\omega_0^{n-1}}{(n-1)!}\notag\\&\ + \frac{1}{V_0}\int_X g_0\left(\left( \frac{d}{dt}\bigg|_{t=0}dd^c\log\left(\omega_0+tdd^cf_0\right)^n\right)\wedge\frac{\omega_0^{n-1}}{(n-1)!}\right)
				\notag\\&\ -\frac{1}{V_0}\int_X g_0\left(\frac{1}{2\pi}S_{\omega_0,J}\Delta_{\omega_0}f_0-\braket{\operatorname{Ric}(\omega_0),dd^cf_0}_{\omega_0}\right)\frac{\omega_0^{n}}{n!} 
				\notag\\&\overset{*}{=} -\frac{1}{2\pi n!}\sum_{i=1}^m\int_Xg_i\left(\Delta_{\omega_i}f_i -\Delta_{\omega_0}f_0 \right)\frac{\omega_0^n}{V_0}- \frac{1}{V_0}\int_X g_0 \left(-\hat{S}dd^cf_0\wedge\frac{\omega_0^{n-1}}{(n-1)!} - \sum_{i=0}^m\omega_i \wedge dd^cf_0\wedge\frac{\omega_0^{n-2}}{(n-2)!} \right)\notag\\&\ + \frac{1}{V_0}\int_X g_0 \sum_{i=0}^mdd^cf_i\wedge\frac{\omega_0^{n-1}}{(n-1)!}+ \frac{1}{V_0}\int_X g_0\frac{1}{4\pi^2}\Delta_{\omega_0}^2f_0\frac{\omega_0^{n}}{n!}\notag\\&\  -\frac{1}{V_0}\int_X g_0\left(\frac{1}{2\pi}S_{\omega_0,J}\Delta_{\omega_0}f_0-\braket{\operatorname{Ric}(\omega_0),dd^cf_0}_{\omega_0}\right)\frac{\omega_0^{n}}{n!} 
				\notag\\&=-\frac{1}{2\pi n!}\sum_{i=1}^m\int_Xg_i\left(\Delta_{\omega_i}f_i -\Delta_{\omega_0}f_0 \right)\frac{\omega_0^n}{V_0}+ \frac{1}{V_0}\int_X g_0\left(\frac{1}{4\pi^2}\Delta_{\omega_0}^2f_0\frac{\omega_0^{n}}{n!} + \sum_{i=0}^mdd^cf_i\wedge\frac{\omega_0^{n-1}}{(n-1)!}\right)
				\notag\\& \ - \frac{1}{V_0}\int_X g_0 \left(\frac{1}{2\pi}(S_{\omega_0,J}-\hat{S})\Delta_{\omega_0}f_0\frac{\omega_0^{n}}{n!} - \sum_{i=0}^m\omega_i \wedge dd^cf_0\wedge\frac{\omega_0^{n-2}}{(n-2)!} \right) +\frac{1}{V_0}\int_X g_0\braket{\operatorname{Ric}(\omega_0),dd^cf_0}_{\omega_0}\frac{\omega_0^{n}}{n!}
				\notag\\&= -\frac{1}{2\pi n!}\sum_{i=1}^m\int_Xg_i\left(\Delta_{\omega_i}f_i -\Delta_{\omega_0}f_0 \right)\frac{\omega_0^n}{V_0}+ \frac{1}{V_0}\int_X g_0\left(\frac{1}{4\pi^2}\Delta_{\omega_0}^2f_0\frac{\omega_0^{n}}{n!} + \frac{1}{2\pi}\sum_{i=0}^m\Delta_{\omega_0}f_i\frac{\omega_0^{n}}{n!}\right)\notag\\&\ - \frac{1}{V_0}\int_X g_0 \left(\frac{1}{2\pi}(S_{\omega_0,J}-\hat{S})\Delta_{\omega_0}f_0\frac{\omega_0^{n}}{n!} - \sum_{i=0}^m\left(\frac{1}{2\pi}\Delta_{\omega_0}f_0(\operatorname{tr}_{\omega_0}\omega_i)-\braket{\omega_i,dd^cf_0}_{\omega_0}\right)\frac{\omega_0^n}{n!} \right)\notag\\&\ +\frac{1}{V_0}\int_X g_0\braket{\operatorname{Ric}(\omega_0),dd^cf_0}_{\omega_0}\frac{\omega_0^{n}}{n!}
				\notag\\&\overset{*}{=} \frac{1}{V_02\pi n!}\int_X\left(\sum_{i=1}^mg_i\left(\Delta_{\omega_0}f_0 -\Delta_{\omega_i}f_i \right)+ g_0\left(\frac{1}{2\pi}\Delta_{\omega_0}^2f_0 +  2\pi\braket{\theta,dd^cf_0}_{\omega_0}+\sum_{i=0}^{m}\Delta_{\omega_0}f_i\right)\right)\omega_0^n.\notag
			\end{align}
		\end{small}We used \eqref{ccscK} at the steps marked by $*$.
		
		For the second formula, it is more convenient to use \cite[(5.1.2)]{Mabuchi1987}. Let $h((\omega_i'))=\mathcal{M}_{\operatorname{ccscK}}((\omega_i'),(\omega_i))-\mathcal{M}_{\operatorname{cscK}}(\omega_0',\omega_0)$ and $U_i:\sqrt{-1}\bar\partial f_i=\iota_{U_i}\omega_i$, then by applying the intermediate result (\ref{Hessofhused}) in the above calculation and subtracting the classical K-energy part, we get
		\begin{align*}
			\operatorname{Hess}h|_{(\omega_i)}(\vec{f},\vec{f})=&\ \frac{1}{V_0}\sum_{i=0}^m\int_Xf_0\omega_i\wedge dd^cf_0\wedge\frac{\omega_0^{n-2}}{(n-2)!}-\frac{1}{V_i}\int_X\sum_{i=1}^mf_idd^cf_i\wedge\frac{\omega_i^{n-1}}{(n-1)!}\\&\ + \frac{1}{V_0 }\int_X\left(\sum_{i=1}^mf_idd^cf_0 +f_0\overline{S}dd^cf_0+ \sum_{i=0}^{m}f_0dd^cf_i\right)\frac{\omega_0^{n-1}}{(n-1)!}.
		\end{align*}For the first term, take $\zeta_i$ span $T_{z}^{*(1,0)}X$ such that $\omega_0=\sqrt{-1}\sum_{j=1}^n\zeta_j\wedge \overline{\zeta_j}$ and $\sum_{j=0}^m\omega_j=\sqrt{-1}\sum_{j=1}^n\lambda_j\zeta_j\wedge \overline{\zeta_j}$ at $z$. Suppose that $\partial f_0=\sum_{j=1}^np_j\zeta_j$, then we have\begin{align*}
			\sum_{i=0}^m\int_Xf_0\omega_i\wedge \partial\bar\partial f_0\wedge\frac{\omega_0^{n-2}}{(n-2)!}&=-\sum_{i=0}^m\int_X\omega_i\wedge\partial f_0\wedge \bar\partial f_0\wedge\frac{\omega_0^{n-2}}{(n-2)!}
		\end{align*}and\begin{align*}
			&\sqrt{-1}\sum_{i=0}^m\omega_i\wedge\partial f_0\wedge \bar\partial f_0\wedge\frac{\omega_0^{n-2}}{(n-2)!}=\left(\sum_{j=1}^n|p_j|^2\sum_{k\neq j}\lambda_k\right)\frac{\omega_0^n}{n!}\\=&\ \left[\left(\sum_{k=1}^n\lambda_k\right)\left(\sum_{j=1}^n|p_j|^2\right)-\sum_{j=1}^n\lambda_j|p_j|^2\right]\frac{\omega_0^n}{n!},
		\end{align*}which means\begin{align}\label{Hess2}
			\frac{1}{V_0}\sum_{i=0}^m\int_Xf_0\omega_i\wedge dd^cf_0\wedge\frac{\omega_0^{n-2}}{(n-2)!}=\frac{1}{2\pi}\int_X\left[\sum_{i=0}^n|U_0|_{\omega_i}^2-\operatorname{tr}_{\omega_0}\left(\sum_{i=0}^n\omega_i\right)|U_0|^2_{\omega_0}\right]\frac{\omega_0^n}{V_0n!}.
		\end{align}On the other hand, we have\begin{align*}
			U_0(f_i)=\partial f_i(U_0)=\sqrt{-1}\overline{\iota_{U_i}\omega_i}(U_0)=\sqrt{-1}\iota_{\overline{U_i}}\omega_i(U_0)=-\sqrt{-1}\omega_i(U_0,\overline{U_i})=\braket{U_0,U_i}_{\omega_i}.
		\end{align*}Thus\begin{align*}
			\sqrt{-1}\int_X\partial f_i\wedge\bar\partial f_0\wedge\omega^{n-2}&=\int_X\partial f_i\wedge(\iota_{U_0}\omega_0)\wedge\omega_0^{n-1}\\&=\frac{1}{n}\int_X(\iota_{U_0}\partial f_i)\omega_0^{n}=\frac{1}{n}\int_X\braket{U_0,U_i}_{\omega_i}\omega_0^{n}
		\end{align*}and\begin{small}
			\begin{equation}\label{Hess3}
				\begin{aligned}
					&-\frac{1}{V_i}\int_X\sum_{i=1}^mf_idd^cf_i\wedge\frac{\omega_i^{n-1}}{(n-1)!}+ \frac{1}{V_0 }\int_X\left(\sum_{i=1}^mf_idd^cf_0 +f_0\overline{S}dd^cf_0+ \sum_{i=0}^{m}f_0dd^cf_i\right)\frac{\omega_0^{n-1}}{(n-1)!}\\=&\ \frac{\sqrt{-1}}{2\pi}\left(-\frac{1}{V_i}\int_X\sum_{i=1}^mf_i\partial \bar\partial f_i\wedge\frac{\omega_i^{n-1}}{(n-1)!}+ \frac{1}{V_0 }\int_X\left(\sum_{i=1}^mf_i\partial \bar\partial f_0 +f_0\overline{S}\partial \bar\partial f_0+ \sum_{i=0}^{m}f_0\partial \bar\partial f_i\right)\frac{\omega_0^{n-1}}{(n-1)!}\right)\\=&\ \frac{1}{2\pi}\left(\frac{1}{V_i}\int_X\sum_{i=1}^m|U_i|_{\omega_i}^2\frac{\omega_i^{n}}{n!}- \frac{1}{V_0}\int_X\left(\sum_{i=1}^m\braket{U_i,U_0}_{\omega_i} +\overline{S}|U_0|^2_{\omega_0}+ \sum_{i=0}^{m}\braket{U_0,U_i}_{\omega_i}\right)\frac{\omega_0^n}{n!}\right)\\=&\ \frac{1}{2\pi}\int_X\left(\sum_{i=1}^m|U_i|_{\omega_i}^2- \sum_{i=1}^m\braket{U_i,U_0}_{\omega_i} -\overline{S}|U_0|^2_{\omega_0}- \sum_{i=0}^{m}\braket{U_0,U_i}_{\omega_i}\right)\frac{\omega_0^n}{V_0n!}.
				\end{aligned}
		\end{equation}\end{small}Sum (\ref{Hess2},\ref{Hess3}) and \cite[(5.1.2)]{Mabuchi1987} up, we have\begin{small}
			\begin{align*}
				&\operatorname{Hess}\mathcal{M}_{\operatorname{ccscK}}|_{(\omega_i)}(\vec{f},\vec{f})\\=&\ \frac{1}{4\pi^2}\int_X|\bar\partial U_0|_{\omega_0}^2\frac{\omega_0^2}{V_0n!}+\frac{1}{2\pi}\int_X(S_{\omega_0,J}-\overline{S_0})|U_0|^2_{\omega_0}\frac{\omega_0^2}{V_0n!}
				\\&+ \frac{1}{2\pi}\int_X\left[\sum_{i=0}^n|U_0|_{\omega_i}^2-\operatorname{tr}_{\omega_0}\left(\sum_{i=0}^n\omega_i\right)|U_0|^2_{\omega_0}\right]\frac{\omega_0^n}{V_0n!}
				\\&+ \frac{1}{2\pi}\int_X\left(\sum_{i=1}^m|U_i|_{\omega_i}^2- \sum_{i=1}^m\braket{U_i,U_0}_{\omega_i} -\overline{S}|U_0|^2_{\omega_0}- \sum_{i=0}^{m}\braket{U_0,U_i}_{\omega_i}\right)\frac{\omega_0^n}{V_0n!}\\=&\ \frac{1}{4\pi^2}\int_X|\bar\partial U_0|_{\omega_0}^2\frac{\omega_0^2}{V_0n!}+ \frac{1}{2\pi}\int_X\left(\sum_{i=0}^n|U_0|_{\omega_i}^2+\sum_{i=1}^m|U_i|_{\omega_i}^2- \sum_{i=1}^m\braket{U_i,U_0}_{\omega_i} - \sum_{i=0}^{m}\braket{U_0,U_i}_{\omega_i}\right)\frac{\omega_0^n}{V_0n!}\\=&\ \frac{1}{4\pi^2}\int_X|\bar\partial U_0|_{\omega_0}^2\frac{\omega_0^2}{V_0n!}+ \frac{1}{2\pi}\int_X\sum_{i=1}^m|U_0-U_i|^2_{\omega_i}\frac{\omega_0^n}{V_0n!},
			\end{align*}
		\end{small}where $\overline{S_0}=\frac{\int_XS_{\omega_0}\omega^n}{V_0}$. Note that here we used (\ref{ccscK}). The proof is completed by passing to the corresponding real vector fields and using the identity $\iota_{U_0}J=2\sqrt{-1}\bar{\partial}U_0$.\end{proof}
	
	We now can prove Proposition \ref{Matsushima-Lichnerowicz}, extending the classical result of Matsushima \cite{Matsushima1957} and Lichnerowicz \cite{Lichnerowicz1958}.
	\begin{proof}[Proof of Proposition \ref{Matsushima-Lichnerowicz}]
		Let $Y\in \mathfrak{h}$, and $Y^{1,0},Y^{0,1}$ be its $(1,0)$-part and $(0,1)$-part. By Hodge decomposition, we know that\begin{align}\label{Hodge}
			\frac{1}{\sqrt{-1}}\iota_{Y^{1,0}}\omega_i=\beta_i+\bar{\partial}F_i
		\end{align}for some $\omega_i$-harmonic $(0,1)$ form $\beta_i$ and complex valued function $F_i=p_i+\sqrt{-1}q_i$, then
		\begin{align*}
			Y^{1,0}=W_i+\partial_i^\sharp F_i,
		\end{align*}for some $\omega_i$-harmonic $(1,0)$ vectior field $W_i$, where $\partial_i^\sharp$ is the dual of $\bar{\partial}$ under $\omega_i$, i.e. $\sqrt{-1}\bar{\partial}F_i=\omega_i(\partial_i^\sharp F_i,\cdot)$.
		
		Instead of using a coupled analogue of Lichnerowicz operator to show that  $\bar{\partial}_i^\sharp F_i$ is holomorphic, we note that\begin{align*}
			\mathcal{L}_Y\omega_i&=d(\iota_Y\omega_i)=d[\iota_{Y^{1,0}}\omega_i+\iota_{Y^{0,1}}\omega_i]=\sqrt{-1}(d\beta_i+d\bar{\partial}F_i)-\sqrt{-1}(d\bar{\beta}_i+d\partial \bar{F}_i)\\&=\sqrt{-1}d(\bar\partial p_i+\sqrt{-1}\bar\partial q_i-\partial p_i+\sqrt{-1}\partial q_i) = 2\sqrt{-1}\partial\bar{\partial}p_i.
		\end{align*}And thus $\vec{p}=(p_i)_{i=0}^m$ satisfy\begin{align*}
			\operatorname{Hess}\mathcal{M}_{\operatorname{ccscK}}|_{(\omega_i)}(\vec{p},\vec{p})&=\frac{d}{dt}\bigg|_{t=0}d\mathcal{M}_{\operatorname{ccscK}}|_{(\omega_i+tdd^cp_i)}(\vec{p})\\&=\frac{d}{dt}\bigg|_{t=0}d\mathcal{M}_{\operatorname{ccscK}}|_{(\exp(tY)_*\omega_i)}(\vec{p})=0.
		\end{align*}By Proposition \ref{HessofCoupledMabuchi}, we know that there exists some real holomorphic vector field $X\in \tilde{\mathfrak{k}}$ such that\begin{align*}
			dp_i=-\iota_X\omega_i,\ \bar{\partial}p_i = -\iota_{X^{1,0}}\omega_i
		\end{align*}for all $i=0,\cdots,m$. Same argument can be applied to $JY$, by which we have\begin{align*}
			\mathcal{L}_{JY}\omega_i&=d(\iota_{JY}\omega_i)=\sqrt{-1}d[\iota_{Y^{1,0}}\omega_i-\iota_{Y^{0,1}}\omega_i]=-(d\beta_i+d\bar{\partial}F_i)+(d\bar{\beta}_i-d\partial \bar{F}_i)\\&=-d(\bar\partial p_i+\sqrt{-1}\bar\partial q_i+\partial p_i-\sqrt{-1}\partial q_i) = -2\sqrt{-1}\partial\bar{\partial}q_i,
		\end{align*}and \begin{align*}
			\operatorname{Hess}\mathcal{M}_{\operatorname{ccscK}}|_{(\omega_i)}(\vec{q},\vec{q})=0,\ dq_i=-\iota_Z\omega_i
		\end{align*}for some real holomorphic vector field $Z\in \tilde{\mathfrak{k}}$. This means\begin{align*}
			\iota_{Y}\omega_i&=\sqrt{-1}(\beta_i-\bar{\beta}_i)+\sqrt{-1}\bar\partial p_i-\sqrt{-1}\partial p_i-\bar\partial q_i-\partial q_i\\&=\sqrt{-1}(\beta_i-\bar{\beta}_i)+\frac{1}{\sqrt{-1}}(\partial-\bar\partial)p_i-dq_i\\&=\sqrt{-1}(\beta_i-\bar{\beta}_i)+d^cp_i-dq_i=\sqrt{-1}(\beta_i-\bar{\beta}_i)- \iota_{JX}\omega_i+\iota_{Z}\omega_i.
		\end{align*}\indent Let $A=Y+JX-Z$, then $A$ is holomorphic and\begin{align*}
			\mathcal{L}_{A}\omega_i&=d(\iota_{A}\omega_i)=\sqrt{-1}d(\beta_i-\bar{\beta}_i)=0,\\
			\mathcal{L}_{JA}\omega_i&=-d^c(\iota_{A}\omega_i)=-\sqrt{-1}d^c(\beta_i-\bar{\beta}_i)=0.
		\end{align*}So $A\in \mathfrak{a}=\mathfrak{k}\cap J\mathfrak{k}$ and $\mathfrak{h}=\mathfrak{a}+\tilde{\mathfrak{k}}+J\tilde{\mathfrak{k}}$. At this time, if $Y\in \mathfrak{k}$, then we have\begin{align*}
			0=\mathcal{L}_Y\omega_i=d(\iota_Y\omega_i)=d(\sqrt{-1}(\beta_i-\bar{\beta}_i)+d^cp_i-dq_i)
		\end{align*}which means $dd^cp_i=0$ and thus $X=0$. This shows $\mathfrak{k}=\mathfrak{a}+\tilde{\mathfrak{k}}$ and $\mathfrak{h}=\mathfrak{k}\oplus J\tilde{\mathfrak{k}}$. Note that for $Y\in \mathfrak{a}\cap\tilde{\mathfrak{k}}$ with $\iota_Y\omega_i=-dp_i$, we have\begin{align*}
			0=\iota_{JY}\omega_i=-d^c(-dp_i),
		\end{align*}so $Y=0$ and $\mathfrak{k}=\mathfrak{a}\oplus\tilde{\mathfrak{k}}$, proving (v). 
		
		For (i), it remains to show $\tilde{\mathfrak{k}},\mathfrak{k}$ are real Lie algebra. Actually we have $[\mathfrak{k},\mathfrak{k}]\subset \tilde{\mathfrak{k}}$ since for any $X_1,X_2\in \mathfrak{k}$\begin{align}\label{krealLiealgebra}
			\iota_{[X_1,X_2]}\omega_i=[\mathcal{L}_{X_1},\iota_{X_2}]\omega_i=\mathcal{L}_{X_1}(\iota_{X_2}\omega_i)=d(\iota_{X_1}\iota_{X_2}\omega_i)+\iota_{X_1}d(\iota_{X_2}\omega_i)=d(\omega_i(X_2,X_1)).
		\end{align}
		
		Now we show (iv), let $Y\in \mathfrak{h}_r$ be holomorphic vector field with zero, then by \cite[Theorem 1]{LeBrunSimanca1994} and its proof,\begin{align*}
			Y^{1,0}=\partial_i^\sharp F_i
		\end{align*}for every $\omega_i$. Repeating the previous argument, we can conclude that $A=0$ at this time and $\mathfrak{h}_0\subset \tilde{\mathfrak{k}}\oplus J\tilde{\mathfrak{k}}$. Conversely, let $Y=Y_1+JY_2$ with $Y_i\in\tilde{\mathfrak{k}},i=1,2$. Suppose that $\iota_{Y_1}\omega_i=dF_i$ and $\iota_{Y_2}\omega_i=dG_i$, then one has $\iota_{Y}\omega_i=dF_i-d^cG_i$ and $\iota_{Y^{1,0}}\omega_i=\bar{\partial}(F_i+\sqrt{-1}G_i)$. Thus again by \cite[Theorem 1]{LeBrunSimanca1994}, $Y^{1,0}$ has zero at some point and so is $Y$.
		
		For (ii). Note that for if $Y\in\mathfrak{h}$ and $\mathcal{L}_Y\omega_j=0$ for some $ 0\leq j\leq m$, then $\mathcal{L}_Y\omega_j^n=0$ and thus $\mathcal{L}_Y\omega_i^n=0$ for any $0\leq i\leq m$. Since $\mathcal{L}_Y\omega_i$ is $d$-exact $(1,1)$-form, by $dd^c$-Lemma, $\mathcal{L}_Y\omega_i=dd^cf_i$ for some function $f_i$. At this time, $\mathcal{L}_Y\omega_i^n=0$ implies\begin{align*}
			dd^cf_i\wedge\omega_i^{n-1}=0,
		\end{align*}so $f_i$ is constant. This proves\begin{align}\label{Killingindependentofi}
			\mathfrak{k}=\{Y\in\mathfrak{h}:\mathcal{L}_Y\omega_i=0,\ 0\leq i\leq m\}=\{Y\in\mathfrak{h}:\mathcal{L}_Y\omega_j=0\text{ for some } 0\leq j\leq m\}.
		\end{align}As for the criterion of $\tilde{\mathfrak{k}}$, note that by (iv) and (v), we have\begin{align*}
			\tilde{\mathfrak{k}}=\mathfrak{h}_r\cap \mathfrak{k}=&\ \{Y\in\mathfrak{h}:\mbox{}^\exists p\in X,Y(p)=0 \text{ and }\mathcal{L}_Y\omega_i=0\text{ for all } 0\leq i\leq m\}\\
			\overset{\text{(\ref{Killingindependentofi})}}{=}&\ \{Y\in\mathfrak{h}:\mbox{}^\exists p\in X,Y(p)=0 \text{ and }\mathcal{L}_Y\omega_j=0\text{ for some } 0\leq j\leq m\}.
		\end{align*}Let $Y\in \mathfrak{h}$ with $\iota_Y\omega_j=df_j$ exact for some $0\leq j\leq m$, then by (\ref{Killingindependentofi}), $Y\in \mathfrak{k}$. While at a maximum point $p$ of $f_j$, $df_j(p)=0$, which means $Y(p)=0$, so $Y\in \mathfrak{h}_r$. So we complete the proof of (ii).
		
		Finially we prove (iii), the first identity follows from the fact in classical case that $Y$ is parallel for $\omega_i$ if and only if $F_i=0$ in (\ref{Hodge}) (see \cite[page 432]{Lichnerowicz1958}). This also implies the second identity since if some $F_j=0$, then $p_j=q_j=0$ and so are $X,Z$ in the arguments proving (i). Take now $X_1,X_2\in \mathfrak{a}$, then by (\ref{krealLiealgebra}), $[X_1,X_2]\in \tilde{\mathfrak{k}}$. But $JX_1\in\mathfrak{k}$ implies that $J[X_1,X_2]=[JX_1,X_2]\in \tilde{\mathfrak{k}}$. This means $[X_1,X_2]\in \tilde{\mathfrak{k}}\cap J\tilde{\mathfrak{k}}=\{0\}$ and thus $\mathfrak{a}$ is contained in the center of $\mathfrak{h}$.
	\end{proof}
	\begin{corollary}\label{coupledMatsushimaDecomposition}
		Let $(\omega_i)_{i=0}^m$ be a tuple of coupled cscK metrics, with $(g_i)_{i=0}^m$ be corresponding Riemannian metrics, then\begin{align*}
			K:=\operatorname{Iso}_0(X,g_0) =\cdots =\operatorname{Iso}_0(X,g_m)
		\end{align*}and the map\begin{align*}
			K\times \tilde{\mathfrak{k}}\to \operatorname{Aut}_0(X), (k,X)\mapsto k\exp(JX),
		\end{align*}is surjective.
	\end{corollary}
	\begin{proof}
		If $g\in \operatorname{Iso}_0(X,g_0)$, then $g^*\omega_0=\omega_0$ and $g^*\omega_i=\omega_i+dd^c\varphi_i$ for some $\varphi_i\in \mathcal{H}_{\omega_i},i=1,\cdots,m$. At this time we have\begin{align*}
			(\omega_i+dd^c\varphi_i)^n=g^*\omega_i^n=\frac{V_i}{V_0}g^*\omega_0^n=\frac{V_i}{V_0}\omega_0^n=\omega_i^n.
		\end{align*}By \cite{Dinew2009}, $\varphi_i$ is constant and thus $g^*\omega_i=\omega_i$. This proves $\operatorname{Iso}_0(X,g_0)=\operatorname{Iso}_0(X,g_i),i=1,\cdots,m$. The conclusion is then followed by \cite[Proposition 6.2]{BDL2020ENS}.
	\end{proof}
	\begin{corollary}\label{3.2begin}
		Let $\vec{v}$ be a tuple of coupled cscK potential, and $u\in \mathcal{H}_{\omega_0}\cap \operatorname{E}_{0}^{-1}(0)$, then there exists $g\in \operatorname{Aut}_0(X)$ such that\begin{align*}
			\inf_{h\in \operatorname{Aut}_0(X)}\{\operatorname{E}_{0}^{\omega_{0,u}}(h.v_0)\}=\operatorname{E}_{0}^{\omega_{0,u}}(g.v_0),
		\end{align*}where $g.v_0$ denotes the potential of $g^*\omega_{0,v_0} := (g^{-1})^*\omega_{0,v_0} $ normalized by $\operatorname{E}_{0}(g.v_0)=0$.
	\end{corollary}
	\begin{proof}
		By Corollary \ref{coupledMatsushimaDecomposition}, the map\begin{align*}
			K\times \operatorname{Lie}K\to \operatorname{Aut}_0(X), (k,X)\mapsto k\exp(JX)
		\end{align*}is surjective, where $K=\operatorname{Iso}_0(X,\omega_0+dd^cv_0)=\cdots=\operatorname{Iso}_0(X,\omega_m+dd^cv_m)$. Note that the arguement (\ref{EcontrolD}) applies to any $v\in \operatorname{E}_{0}^{-1}(0)$, thus\begin{align*}
			\operatorname{E}_{0}^{\omega_{0,u}}(g.v_0)\geq Cd_1(0,g.v_0)-C'\geq Cd_1(v_0,g.v_0)-C''.
		\end{align*}Suppose that $(g_i.v_0)_{i=1}^\infty$ is a minimizing sequence of $\operatorname{E}_{0}^{\omega_{0,u}}$ in $\operatorname{Aut}_0(X).v_0$ and $g_i=k_i\exp(JX_i)$ for $k_i\in K,X_i\in \operatorname{Lie}K$, then by above estimate,\begin{align*}
			\operatorname{E}_{0}^{\omega_{0,u}}(g_i.v_0)&\geq Cd_1(v_0,g_i.v_0)-C''=Cd_1(v_0,k_i\exp(JX_i).v_0)-C''\\&=Cd_1(k_i^{-1}.v_0,\exp(JX_i).v_0)-C''=Cd_1(v_0,\exp(JX_i).v_0)-C''.
		\end{align*}Note that $\exp(tJX_i).v_0$ is a smooth geodesic in $\mathcal{E}^1(X,\omega_0)$. Thus we have\begin{align*}
			\operatorname{E}_{0}^{\omega_{0,u}}(g_i.v_0)\geq C||X_i||-C''.
		\end{align*}This means $||X_i||$ is bounded. The Corollary follows by the compactness of $K$.
	\end{proof}
	\begin{corollary}\label{3.7}
		Suppose that $(\omega_i)_{i=0}^m$ is a tuple of coupled cscK metrics. If $u\in \mathcal{H}_{\omega_0}\cap \operatorname{E}_{0}^{-1}(0)$ and $g_j\in \operatorname{Aut}_0(X)$ are such that $d_1(g_j.u,h)\to 0$ for some $h\in\mathcal{E}^1(X,\omega_0)$, then there exists $g\in G$ such that $g.u=h$.
	\end{corollary}
	\begin{proof}
		By \ref{coupledMatsushimaDecomposition}, there exists $k_j\in\operatorname{Iso}_0(X,\omega_0)$ and a Hamiltonian vector field $X_j\in \operatorname{iso}(X,\omega_0)$ such that $g_j=k_j\exp(JX_j)$. So the proof is completely the same as \cite[Lemma 3.7]{BDL2020ENS}.
	\end{proof}
	We end this section with a proposition that is a generalisation of \cite[Proposition 4.3]{BB17}.
	\begin{proposition}\label{BB174.3}
		Let $\vec{v}=(v_i)_{i=0}^m$ be a tuple of coupled cscK potential, and $\nu$ a smooth $2n$-form that defines a $1$-form $G_\nu$ on the tangent space of $\prod_{i=0}^m\mathcal{H}_{\omega_i}$ at $\vec{u}$ by\begin{align*}
			G_\nu:\vec{w}\in (\mathcal{C}^\infty(X,\mathbb{R}))^{m+1}\mapsto \int_Xw_0d\nu.
		\end{align*}Then there is a vector $\vec{h}=(h_i)_{i=0}^m$ at $\vec{v}$ such that\begin{align}\label{BB6Proposition4.3}
			\frac{d}{dt}\bigg|_{t=0}d\mathcal{M}_{\operatorname{ccscK}}|_{(\omega_i+dd^cv_i+tdd^ch_i)}(\vec{w})=G_\nu(\vec{w})
		\end{align}
		for all $\vec{w}\in (\mathcal{C}^\infty(X,\mathbb{R}))^{m+1}$
		if and only if $\nu$ annihilates the space of real valued functions whose gradients are holomorphic.
	\end{proposition}
	\begin{proof}
		Replacing $\omega_i$ by $\omega_i+dd^cv_i$, we can assume that $v_i=0$. Suppose that $d\nu=\frac{f\omega_0^n}{V_02\pi n!}$, then by (\ref{Hess1}), condition (\ref{BB6Proposition4.3}) is equivalent to the following equation\begin{align*}
			\begin{cases}
				\frac{1}{2\pi}\Delta_{\omega_0}^2h_0 +  2\pi\braket{\theta,dd^ch_0}_{\omega_0}+\sum_{i=0}^{m}\Delta_{\omega_0}h_i=f\\
				\Delta_{\omega_0}h_0 -\Delta_{\omega_1}h_1=0\\
				\cdots\\
				\Delta_{\omega_0}h_0 -\Delta_{\omega_m}h_m=0.
			\end{cases}
		\end{align*}Written as an operator equation\begin{align}\label{ourDouglisNirenbergEquation}
			\mathcal{L}(\vec{h})=\vec{f},
		\end{align}where\begin{align*}
			\mathcal{L}=\begin{pmatrix}
				\frac{1}{2\pi}\Delta_{\omega_0}^2+2\pi \braket{\theta,dd^c(\cdot)}_{\omega_0}& \Delta_{\omega_0} & \cdots & \Delta_{\omega_0} \\
				\Delta_{\omega_0}	& -\Delta_{\omega_1} & \cdots & 0 \\
				\vdots   &  & \ddots &  \\
				\Delta_{\omega_0} & 0 & \cdots & -\Delta_{\omega_m}
			\end{pmatrix}
		\end{align*}$\vec{h}=(h_0,\cdots,h_m)^t$ and $\vec{f}=(f,0,\cdots,0)^t$. This equation is not elliptic in the ordinary sense, but in the sense of Douglis and Nirenberg (see \cite{DouglisNirenberg1955} and \cite[Section 3.2]{Agranovich1994}). To see this, let $l_0=4,l_1=2,\cdots,l_m=2$ and $k_0=\cdots=k_m=0$. Regarding the $(i,j)$-entry of $\mathcal{L}$ as a differential operator of order $l_{i-1}+k_{j-1}$, we see that $\mathcal{L}$ is elliptic in the sense of Douglis--Nirenberg with weights $\{l_i,k_j\}$, following the convention of \cite{Agranovich1994}. Because the principal symbol matrix is\begin{align*}
			\begin{pmatrix}
				\frac{1}{2\pi}\operatorname{prin}(\Delta_{\omega_0}^2)& \operatorname{prin}(\Delta_{\omega_0}) & \cdots & \operatorname{prin}(\Delta_{\omega_0}) \\
				0	& -\operatorname{prin}(\Delta_{\omega_1}) & \cdots & 0 \\
				\vdots   &  & \ddots &  \\
				0 & 0 & \cdots & -\operatorname{prin}(\Delta_{\omega_m})
			\end{pmatrix},
		\end{align*}is non-degenerated, where $\operatorname{prin}(*)$ means the principal symbol of $*$.
		
		Using (\ref{HessofCoupledMabuchi}), integration by parts and\begin{align*}
			\int_Xg\braket{\theta,dd^cf}_{\omega_0}\omega_0^n&=\int_Xg(\operatorname{tr}_{\omega_0}\theta)(\operatorname{tr}_{\omega_0}dd^cf)\omega_0^n-\int_Xgdd^cf\wedge\theta\omega_0^n\\&=\int_Xg\hat{S}(\operatorname{tr}_{\omega_0}dd^cf)\omega_0^n-\int_Xgdd^cf\wedge\theta\omega_0^n = \int_Xf\braket{\theta,dd^cg}_{\omega_0}\omega_0^n,
		\end{align*}we know that $\mathcal{L}$ is self-adjoint under the inner product $\braket{\vec{f},\vec{g}}=\sum_{i=0}^m\int_Xfg\, \omega^n$. By (\ref{Hess1},\ref{Hess4}), this means that $\operatorname{Hess}\mathcal{M}_{\operatorname{ccscK}}|_{(\omega_i)}$ is non-negative symmetric real bilinear form, and then\begin{align*}
			\operatorname{Ker}\mathcal{L}&=\bigcap_{\vec{f}}\operatorname{Ker}(\operatorname{Hess}\mathcal{M}_{\operatorname{ccscK}}|_{(\omega_i)}(\cdot,\vec{f}))\\&=\{\vec{g}:\operatorname{Hess}\mathcal{M}_{\operatorname{ccscK}}|_{(\omega_i)}(\vec{g},\vec{g})=0\}=\{\vec{g}:X_i=X_j \text{ holomorphic where }\iota_{X_i}\omega_i=-dg_i\}.
		\end{align*}The `only if' part thus follows.
		
		Conversely, if $\nu$ annihilates the space of real valued functions whose gradients are holomorphic, then\begin{align*}
			\vec{f}\perp \operatorname{Ker}\mathcal{L}
		\end{align*}under the inner product $\braket{\cdot,\cdot}$ as above. By \cite[Theorem 4.1]{Murach2008} (see also \cite[Theorem 3.2.1]{Agranovich1994}), for any $s$, there exists $\vec{h}_s\in \prod_{i=0}^mH^{s-l_i}(X)$ such that $\mathcal{L}(\vec{h}_s)=\vec{f}$. Here $H^{k}(X)$ is the Sobolev space of order $k$. Again by \cite[Theorem 4.1]{Murach2008}, \begin{align*}
			\operatorname{Ker}\left(\mathcal{L}:\prod_{j=0}^mH^{s+k_j}(X)\to \prod_{i=0}^mH^{s-l_i}(X)\right)=\operatorname{Ker}\mathcal{L},
		\end{align*}so $\vec{h}_s-\vec{h}_t$ are all smooth. This means $\vec{h}_0\in \prod_{j=0}^mH^{s+k_j}(X)$ for any $s$. Thus $\vec{h}_0$ is smooth and solves (\ref{ourDouglisNirenbergEquation}).
	\end{proof}
	
	\subsection{Completion of the proof of Theorem \ref{Regularity}}\label{subsec:5}
	\begin{proposition}\label{3.2}
		Assume that $\vec{v}$ is a tuple of coupled csck potential and $u\in \mathcal{H}_{\omega_0}\cap \operatorname{E}_{0}^{-1}(0)$. Then there exists $g\in \operatorname{Aut}_0(X)$ such that\begin{align*}
			\inf_{\vec{w}\in \mathscr{M}}\operatorname{E}_{0}^{\omega_{0,u}}(w_0)=\operatorname{E}_{0}^{\omega_{0,u}}(g.v_0),
		\end{align*}where $g.v_0$ denotes the potential of $g^*\omega_{0,v_0}$ normalized by $\operatorname{E}_{0}(g.v_0)=0$.
	\end{proposition}
	\begin{proof}
		By Corollary \ref{3.2begin}, there exists $g\in \operatorname{Aut}_0(X)$ such that\begin{align*}
			\inf_{h\in \operatorname{Aut}_0(X)}\{\operatorname{E}_{0}^{\omega_{0,u}}(h.v_0)\}=\operatorname{E}_{0}^{\omega_{0,u}}(g.v_0).
		\end{align*}\indent Set $p_i=g.v_i,\vec{p}=(g.v_i)_{i=0}^m$ and $\tilde{\omega}_i=\omega_i+dd^c(g.v_i)$. By Proposition \ref{3.1}, let $\vec{v}(\lambda)$ be the unique minimizer of $\mathcal{M}^{\lambda\omega_{0,u}}$ in $\mathcal{E}_0^1$, and let $\vec{v}(0)$ be the unique minimizer of $\operatorname{E}_{0}^{\omega_{0,u}}$ in $\mathscr{M}$. Since $\vec{p}$ is a minimizer of\begin{align*}
			W(\vec{w}):=\frac{1}{V_0n!}\left(\operatorname{E}_{0}^{\omega_{0,u}}(w_0)-\operatorname{E}_{0}(w_0)\right)
		\end{align*}in the orbit $\{(g^*\tilde{\omega}_i):g\in \operatorname{Aut}_0(X)\}$. We know that $dW|_{\vec{p}}$ annihilates the space of real valued functions whose gradients are holomorphic. By Proposition \ref{BB174.3}, there exists smooth $\vec{h}$ such that\begin{align*}
			\frac{d}{d\lambda}\bigg|_{\lambda=0}d\mathcal{M}_{\operatorname{ccscK}}|_{(\tilde{\omega}_i+\lambda dd^ch_i)}(\vec{w})=-dW|_{\vec{p}}(\vec{w}).
		\end{align*}for any smooth $\vec{w}$. Thus\begin{align*}
			\frac{d}{d\lambda}\bigg|_{\lambda=0}d\mathcal{M}^{\lambda\omega_{0,u}}|_{(\tilde{\omega}_i+\lambda dd^ch_i)}(\vec{w})&=\frac{d}{d\lambda}\bigg|_{\lambda=0}d\mathcal{M}_{\operatorname{ccscK}}|_{(\tilde{\omega}_i+\lambda dd^ch_i)}(\vec{w})+\frac{d}{d\lambda}\bigg|_{\lambda=0}\lambda dW|_{(\tilde{\omega}_i+\lambda dd^ch_i)}(\vec{w})\\&=\frac{d}{d\lambda}\bigg|_{\lambda=0}d\mathcal{M}_{\operatorname{ccscK}}|_{(\tilde{\omega}_i+\lambda dd^ch_i)}(\vec{w})+dW|_{\vec{p}}(\vec{w})=0.
		\end{align*}Denote $f_i(\lambda)$ by\begin{align*}
			f_0(\lambda)&=\hat S-\lambda-S_{\tilde{\omega}_0+\lambda dd^ch_0}+\frac{1}{n}\operatorname{tr}_{\tilde{\omega}_0+\lambda dd^ch_0}\left(\sum_{j=0}^m(\tilde{\omega}_j+\lambda dd^ch_j)+\lambda\omega_0+\lambda dd^cu\right),\\
			f_i(\lambda)
			&=
			\frac{V_i}{V_0}
			\frac{(\tilde{\omega}_0+\lambda dd^ch_0)^n}{(\tilde{\omega}_i+\lambda dd^ch_i)^n}
			-1,\quad i=1,\ldots,m.
		\end{align*}Then by (\ref{coupledMabuchiDef})\begin{align*}
			d\mathcal{M}^{\lambda\omega_{0,u}}|_{(\tilde{\omega}_i+\lambda dd^ch_i)}(\vec{w})=\sum_{i=0}^m\frac{1}{V_in!}\int_Xw_if_i(\lambda)(\tilde{\omega}_i+\lambda dd^ch_i)^n,
		\end{align*}and thus\begin{align*}
			f_i(0)=0,\ \frac{d}{d\lambda}\bigg|_{\lambda=0}f_i=0.
		\end{align*}Recall here that $(\tilde{\omega}_i)_{i=0}^m$ is a tuple of coupled cscK metrics. From this we have $f_i(\lambda)=O(\lambda^2)$.
		
		\indent Let $\vec{u}^\lambda(t)=(u_i^\lambda(t))_{i=0}^m$ be the tuple-geodesic connecting $\vec{u}^\lambda(0)=(p_i+\lambda h_i)$ and $\vec{u}^\lambda(1)=\vec{v}(\lambda)$, the unique minimizer of $\mathcal{M}^{\lambda\omega_{0,u}}$ in $\mathcal{E}_0^1$. Then by Lemma \ref{3.3}, we have\begin{align}\label{3.3used}
			\frac{d}{dt}\bigg|_{t=0^+}\mathcal{M}^{\lambda\omega_{0,u}}(\vec{u}^\lambda(t))\geq \sum_{i=0}^m\frac{1}{V_in!}\int_X\dot{u}_i^\lambda(0)f_i(\lambda)(\tilde{\omega}_i+\lambda dd^ch_i)^n.
		\end{align}Proposition \ref{3.1} and the fact that $\vec{u}^\lambda(0)=(p_i+\lambda h_i)$ is smooth give that the quantities $d_{1,\omega_i}(0,u_i^\lambda(0))$ and $d_{1,\omega_i}(0,u_i^\lambda(1))$ are uniformly bounded. Consequently, by \cite[Lemma 3.4 (ii)]{BDL2020ENS} we obtain the following estimate:\begin{align*}
			\int_X|\dot{u}_i^\lambda(0)|(\tilde{\omega}_i+\lambda dd^ch_i)^n=\int_X|\dot{u}_i^\lambda(0)|(\omega_i+u_i^\lambda(0))^n&=d_{1,\omega_i}(u_i^\lambda(0),u_i^\lambda(1))\\&\leq d_{1,\omega_i}(0,u_i^\lambda(0))+d_{1,\omega_i}(0,u_i^\lambda(1)),
		\end{align*}are uniformly bounded. Thus by (\ref{3.3used}), we have\begin{align*}
			\frac{d}{dt}\bigg|_{t=0^+}\mathcal{M}^{\lambda\omega_{0,u}}(\vec{u}^\lambda(t))\geq O(\lambda^2).
		\end{align*}\indent On the other hand, $\vec{u}^\lambda(1)$ is the unique minimizer of the convex functional $\mathcal{M}^{\lambda\omega_{0,u}}$. Thus we have\begin{align*}
			\frac{d}{dt}\bigg|_{t=0^+}\mathcal{M}^{\lambda\omega_{0,u}}(\vec{u}^\lambda(t))\leq \frac{d}{dt}\bigg|_{t=1^-}\mathcal{M}^{\lambda\omega_{0,u}}(\vec{u}^\lambda(t))\leq 0.
		\end{align*}Consequently, as both $t\mapsto\operatorname{E}_{0}^{\omega_{0,u}}(u_0^\lambda(t))$ and $t\mapsto\mathcal{M}_{\operatorname{ccscK}}(\vec{u}^\lambda(t))$ are convex, we obtain the following sequence of estimates\begin{align*}
			0&\geq C\lambda\left(\frac{d}{dt}\bigg|_{t=0^+}-\frac{d}{dt}\bigg|_{t=1^-}\right)\operatorname{E}_{0}^{\omega_{0,u}}(u_0^\lambda(t))\geq \left(\frac{d}{dt}\bigg|_{t=0^+}-\frac{d}{dt}\bigg|_{t=1^-}\right)\mathcal{M}^{\lambda\omega_{0,u}}(\vec{u}^\lambda(t))\geq O(\lambda^2).
		\end{align*}Using convexity of $t\mapsto\operatorname{E}_{0}^{\omega_{0,u}}(u_0^\lambda(t))$ again, this last estimate gives\begin{align*}
			0\leq t\operatorname{E}_{0}^{\omega_{0,u}}(u_0^\lambda(1))+(1-t)\operatorname{E}_{0}^{\omega_{0,u}}(u_0^\lambda(0))-\operatorname{E}_{0}^{\omega_{0,u}}(u_0^\lambda(t))\leq t(1-t)O(\lambda).
		\end{align*}Letting $\lambda\to 0$, using the endpoint stability of finite energy geodesic segments \cite[Proposition 4.3]{BDL2017GT} and the $d_1$-continuity of $\operatorname{E}_{0}^{\omega_{0,u}}$, we obtain that $t\to \operatorname{E}_{0}^{\omega_{0,u}}(u(t))$ is linear along the finite energy geodesic $u(t)$ connecting $g.v_0$ and $v_0(0)$. By \cite[Theorem 4.12]{BDL2017GT} this implies that $g.v_0=v_0(0)$. Since $(g.v_i)$ and $\vec{v}(0)$ both minimizes $\mathcal{M}_{\operatorname{ccscK}}$, they satisfies (\ref{MAequal}), by \cite{Dinew2009} $g.v_i=v_i(0)$ i.e. what we desired to prove.
	\end{proof}
	
	\begin{corollary}\label{smooth}
	If we assume there is a tuple $\vec{v}$ of coupled constant scalar curvature K\"ahler potentials then $v_0(0)$ in Proposition \ref{3.1} is smooth.
	\end{corollary}
	\begin{proof} It follows from the uniquess of $v_0(0)$ in Proposition 56 that $v_0(0)$ must be of the form $g.v_0$ in Proposition \ref{3.2}.
	\end{proof}

	\begin{proof}[Proof of Theorem \ref{Regularity}]
		Let $\vec{v}\in \mathscr{M}$. By \cite{Darvas2}, there exists $v_i^j\in\mathcal{H}_{\omega_i}\cap \operatorname{E}_{i}^{-1}(0)$ that $d_{1,\omega_i}(v_i^j,v_i)\to 0$. Set $\chi_j=\omega_0+dd^cv_0^j$.
		
		Fix $\lambda>0$ momentarily and consider the twisting forms $\lambda\chi_j$. By Proposition \ref{3.1}, the functional $\mathcal{M}^{\lambda\chi_j}$ admits a unique minimum $\vec{v}^{j}(\lambda)\in \mathcal{E}_0^1$ such that\begin{align*}
			I_{\omega_0}(v_0^{j}(\lambda),v_0^j)\leq n(n+1)I_{\omega_0}(v_0^j,v_0),
		\end{align*}and thus by the quasi-triangle inequality \cite[Theorem 1.8]{BBEGZ19} \begin{align*}
			I_{\omega_0}(v_0^{j}(\lambda),v_0)\leq C(I_{\omega_0}(v_0^{j}(\lambda),v_0^j)+I_{\omega_0}(v_0^j,v_0))\leq C'I_{\omega_0}(v_0^j,v_0).
		\end{align*}Proposition \ref{3.1} also implies that there exists $\vec{\varphi}^j\in \mathscr{M}$ such that\begin{align*}
			\lim_{\lambda\to 0^+}d_{1,\omega_i}(v_i^{j}(\lambda),\varphi_i^j)=0,\  \inf_{\vec{u}\in \mathscr{M}}\operatorname{E}_{0}^{\chi_j}(u_0)=\operatorname{E}_{0}^{\chi_j}(\varphi_0^j).
		\end{align*}
		By Corollary \ref{smooth}, $\varphi_0^j$ is smooth and there exists $g_j\in \operatorname{Aut}_0(X)$ such that $\varphi_0^j=g_j.0$. 
		
		Now letting $\lambda\to 0$, we have\begin{align*}
			I_{\omega_0}(\varphi_0^j,v_0)\leq C'I_{\omega_0}(v_0^j,v_0).
		\end{align*}Recall that Lemma \ref{StrongTopo6} claims, on $\mathcal{E}_{\operatorname{Enorm}}^1(X,\omega)$, the strong convergence is equivalent to weak convergence. Thus $d_{1,\omega_0}(\varphi_0^j,v_0)\to 0$ i.e. $d_{1,\omega_0}(g_j.0,v_0)\to 0$. Using Lemma \ref{3.7}, we know that $v_0=g.0$ for some $g$. In particular $v_0$ is smooth.
		
		Finally, since $\vec{v}$ minimizes $\mathcal{M}_{\operatorname{ccscK}}$, it satisfies (\ref{MAequal}). 
		From this it follows that $v_i$ are also smooth for $i \ge 1$. Further, since both $(\omega_i)$ and $(\omega_i + dd^c v_i)$ are coupled cscK
		metrics, we have
		\begin{eqnarray*}
		(\omega_i+dd^cv_i)^n/V_i = (\omega_0+dd^cv_0)^n/V_0 = g^*\omega_0^n/V_0 = g^*\omega_i^n/V_i .
		\end{eqnarray*}
		By \cite{Dinew2009}, $\omega_i+dd^cv_i=g^*\omega_i$, finishing the proof.
	\end{proof}
	
	\subsection{Properness of the coupled K-energy}\label{subsec:6}
	In \cite{DarvasRubinstein}, a general properness principle was established, relating the existence of minimizers to properness modulo a group action, under suitable assumptions. In this section, we will apply this principle to the coupled K-energy. First, let's review the principle from \cite[Section 3]{DarvasRubinstein}.
	\paragraph{\textbf{Notation.}}The data $(\mathcal{R},d,F,G)$ are defined as follows:
	\begin{enumerate}[label=(A\arabic*),ref=(A\arabic*),leftmargin=*]
		\item\label{A1}
		$(\mathcal{R},d)$ is a metric space with a distinguished element
		$0\in\mathcal{R}$, whose metric completion is denoted by
		$(\overline{\mathcal{R}},d)$.
		
		\item\label{A2}
		$F:\mathcal{R}\to\mathbb{R}$ is lower semicontinuous (lsc).
		Let $F:\overline{\mathcal{R}}\to\mathbb{R}\cup\{\infty\}$
		be the largest lsc extension of $F:\mathcal{R}\to\mathbb{R}$,
		\begin{align*}
			F(u)
			=
			\sup_{\varepsilon>0}
			\left(
			\inf_{\substack{
					v\in\mathcal{R}\\
					d(u,v)\leq\varepsilon
			}}
			F(v)
			\right),
			\qquad u\in\overline{\mathcal{R}}.
		\end{align*}
		For each $u,v\in\mathcal{R}$, define also
		\begin{align*}
			F(u,v):=F(v)-F(u).
		\end{align*}
		
		\item\label{A3}
		The set of minimizers of $F$ on $\overline{\mathcal{R}}$
		is denoted by
		\begin{align*}
			\mathcal{M}
			:=
			\left\{
			u\in\overline{\mathcal{R}}:
			F(u)=\inf_{v\in\overline{\mathcal{R}}}F(v)
			\right\}.
		\end{align*}
		
		\item\label{A4}
		Let $G$ be a group acting on $\mathcal{R}$ by
		$G\times\mathcal{R}\ni(g,u)\mapsto g.u\in\mathcal{R}$.
		Denote by $\mathcal{R}/G$ the orbit space, by
		$Gu\in\mathcal{R}/G$ the orbit of $u\in\mathcal{R}$,
		and define
		$d_G:\mathcal{R}/G\times\mathcal{R}/G\to\mathbb{R}_+$
		by
		\begin{align*}
			d_G(Gu,Gv):=\inf_{f,g\in G}d(f.u,g.v).
		\end{align*}
	\end{enumerate}
	
	\noindent\textbf{Hypothesis.}
	The data $(\mathcal{R},d,F,G)$ satisfy the following properties:
	\begin{enumerate}[label=(P\arabic*),ref=(P\arabic*),leftmargin=*]
		\item\label{P1}
		For any $u_0,u_1\in\mathcal{R}$, there exists a
		$d$-geodesic segment
		$[0,1]\ni t\mapsto u_t\in\overline{\mathcal{R}}$
		for which $t\mapsto F(u_t)$ is continuous and convex
		on $[0,1]$.
		
		\item\label{P2}
		If $\{u_j\}_j\subset\overline{\mathcal{R}}$ satisfies
		\begin{align*}
			\lim_{j\to\infty}F(u_j)
			=
			\inf_{\overline{\mathcal{R}}}F,
		\end{align*}
		and $d(0,u_j)\leq C$ for all $j$ and some $C>0$,
		then there exist $u\in\mathcal{M}$ and a subsequence
		$\{u_{j_k}\}_k$ $d$-converging to $u$.
		
		\item\label{P3}
		$\mathcal{M}\subset\mathcal{R}$.
		
		\item\label{P4}
		$G$ acts on $\mathcal{R}$ by $d$-isometries.
		
		\item\label{P5}
		$G$ acts on $\mathcal{M}$ transitively.
		
		\item\label{P6}
		If $\mathcal{M}\neq\varnothing$, then for any
		$u,v\in\mathcal{R}$ there exists $g\in G$ such that
		\begin{align*}
			d_G(Gu,Gv)=d(u,g.v).
		\end{align*}
		
		\item\label{P7}
		For all $u,v\in\mathcal{R}$ and $g\in G$,
		\begin{align*}
			F(u,v)=F(g.u,g.v).
		\end{align*}
	\end{enumerate}
	
	\begin{theorem}[\hspace*{-0.6ex}{\cite[Theorem 3.4]{DarvasRubinstein}}]\label{coercivityprinciple}
		Let $(\mathcal{R},d,F,G)$ be as in Notation and satisfy
		Hypothesis above. The following are equivalent:
		\begin{enumerate}
			\item[(i)] $\mathcal{M}$ is nonempty.
			\item[(ii)] $F:\mathcal{R}\to\mathbb{R}$ is $G$-invariant,
			and for some $C,D>0$,
			\begin{equation*}
				F(u)\geq C d_G(G0,Gu)-D,
				\qquad \text{for all }u\in\mathcal{R}.
			\end{equation*}
		\end{enumerate}
	\end{theorem}
		
	Suppose that we have a tuple of K\"{a}hler metrics $(\omega_i)_{i=0}^m$.  Take $\mathcal{R}=\prod_{i=0}^{m}(\mathcal{H}_{\omega_i}\cap \operatorname{E}_i^{-1}(0))$, equipped with metric $d=\prod_{i=0}^m\,d_{1,\omega_i}$ i.e.  $d(\vec{u},\vec{v}):=\sum_{i=0}^{m}d_{1,\omega_i}(u_i,v_i)$. By \cite[Lemma 5.2]{DarvasRubinstein}, the metric completion $\overline{\mathcal{R}}$ of $\mathcal{R}$ coincides with $(\mathcal{E}_0^1,d)$, where $\mathcal{E}_0^1:=\prod_{i=0}^{m}(\mathcal{E}^1(X,\omega_i)\cap \operatorname{E}_i^{-1}(0))$. Set $G=\operatorname{Aut}_0(X)$, with diagonal action on $\mathcal{R}$ that\begin{align*}
		g.\vec{u}=(g.u_i)_{i=0}^m: \omega_i+g.u_i=g^*\omega_i, \ \operatorname{E}_i(u_i)=0.
	\end{align*}Let $F(\vec{u})=\mathcal{M}_{\operatorname{ccscK}}((\omega_i+dd^cu_i),(\omega_i))$, then $\mathcal{M}$ in \ref{P3} equals to $\mathscr{M}$. Note also that by Theorem \ref{finiteenergyextension}, \ref{A2} holds.
	
	Let us verify all these hypotheses \ref{P1}$\sim$\ref{P7} for $\mathcal{M}_{\operatorname{ccscK}}$. \ref{P1} follows from Theorem \ref{finiteenergyextension}, and \ref{P3},\ref{P5} from Theorem \ref{Regularity}. Since $\mathcal{R},\overline{\mathcal{R}}$ are product spaces, we can get \ref{P4} by \cite[Lemma 5.9, Lemma 5.10]{DarvasRubinstein}. \ref{P7} follows from the Definition \ref{coupledMabuchiDef} of $\mathcal{M}_{\operatorname{ccscK}}$.

	\begin{lemma}\label{P2holds}
		\ref{P2} holds for $F=\mathcal{M}_{\operatorname{ccscK}}$.
	\end{lemma}
	\begin{proof}
		Let $\vec{u}^k$ be a sequence in $\mathcal{E}_0^1$ that $\mathcal{M}_{\operatorname{ccscK}}(\vec{u}^k)\to \operatorname{inf}_{\mathcal{E}_0^1}\mathcal{M}_{\operatorname{ccscK}}$ and $\sum_{i=0}^{m}d_{1,\omega_i}(0,u_i^k)<C$. Since entropy is non-negative, by Theorem \ref{finiteenergyextension} and \cite[Propositions 4.1 and 4.4]{BDL2017GT}, $\mathcal{M}_{\operatorname{ccscK}}(\vec{u}^k)$ are uniformly bounded. 		
		Since all terms except the entropy in the expression of $\mathcal{M}_{\operatorname{ccscK}}$ are bounded on any  $\prod_{i=0}^m\,d_{1,\omega_i}$-bounded subsets by Theorem \ref{finiteenergyextension} and \cite[Proposition 4.1, Proposition 4.4]{BDL2017GT}. We know that\begin{align}\label{P2eq1}
			0\leq \operatorname{Ent}\left((\omega_0+dd^cu_0^k)^n,\omega_0^n\right)
		\end{align}is uniformly bounded. By \cite[Corollary 4]{Darvas2} and \cite[Theorem 2.17]{BBEGZ19} (see also \cite[Theorem 5.6]{DarvasRubinstein}), there exists a subsequence (still denoted by) $u_0^k\to u_0$ in $d_{1,\omega_0}.$
		
		Let $\vec{w}^k$ be a sequence in $\mathcal{E}_0^1$ such that $w_0^k=u_0^k$ and that \begin{align*}
			w_i^k\in \mathcal{E}^1(X,\omega_i)\cap \operatorname{E}_i^{-1}(0), \ \frac{(\omega_i+dd^cw_i^k)^n}{V_i}=\frac{(\omega_0+dd^cw_0^k)^n}{V_0}.
		\end{align*}
		Then by \cite[Theorem A]{BBGZ} $\mathcal{M}_{\operatorname{ccscK}}(\vec{w}^k)\leq \mathcal{M}_{\operatorname{ccscK}}(\vec{u}^k)$, which means $\mathcal{M}_{\operatorname{ccscK}}(\vec{w}^k)\to \inf_{\mathcal{E}_0^1}\mathcal{M}_{\operatorname{ccscK}}$. By Lemma \ref{GPT0}, $d_{1,\omega_i}(w_i^k)$ are uniformly bounded. (\ref{P2eq1}) gives that\begin{align*}
			0\leq \operatorname{Ent}\left(\frac{(\omega_i+dd^cu_i^k)^n}{V_i},\frac{\omega_0^n}{V_0}\right)
		\end{align*}are uniformly bounded. Hence, again by \cite[Corollary 4]{Darvas2} and \cite[Theorem 2.17]{BBEGZ19}, there exists a subsequence (still denoted by) $w_i^k\to w_i$ in $d_{1,\omega_i}.$
		
		Now $\lim_{k\to\infty}\mathcal{M}_{\operatorname{ccscK}}(\vec{u}^k)=\lim_{k\to\infty}\mathcal{M}_{\operatorname{ccscK}}(\vec{w}^k)= \operatorname{inf}_{\mathcal{E}_0^1}\mathcal{M}_{\operatorname{ccscK}}$ implies that\begin{align*}
			0=\lim_{k\to\infty}&\mathcal{M}_{\operatorname{ccscK}}(\vec{u}^k)-\lim_{k\to\infty}\mathcal{M}_{\operatorname{ccscK}}(\vec{w}^k)\\
			=\lim_{k\to\infty}&\left[\mathcal{M}_{\operatorname{cscK}}(u_0^k)+\frac{\overline{S}+n}{V_0n!}\operatorname{E}_0(u_0^k)-\mathcal{M}_{\operatorname{cscK}}(w_0^k)-\frac{\overline{S}+n}{V_0n!}\operatorname{E}_0(w_0^k)\right.\\
			&+ \sum_{i=1}^m\left(\frac{1}{V_0n!}\int_Xu_i^k(\omega_0+dd^cu_0^k)^n-\frac{1}{V_in!}\operatorname{E}_{i}(u_i^k)+\frac{1}{V_0(n-1)!}\operatorname{E}^{\omega_i}_{0}(u_0^k)\right)\\
			&\left.-\sum_{i=1}^m\left(\frac{1}{V_0n!}\int_Xw_i(\omega_0+dd^cw_0^k)^n-\frac{1}{V_in!}\operatorname{E}_{i}(w_i^k)+\frac{1}{V_0(n-1)!}\operatorname{E}_0^{\omega_i}(w_0^k)\right)\right]\\
			=\lim_{k\to\infty}&\sum_{i=1}^m\left(\frac{1}{V_0n!}\int_Xu_i^k(\omega_0+dd^cu_0^k)^n-\frac{1}{V_0n!}\int_Xw_i^k(\omega_0+dd^cw_0^k)^n\right)\\=\lim_{k\to\infty}&\frac{1}{V_in!}\sum_{i=1}^m\left(\int_Xu_i^k(\omega_i+dd^cw_i^k)^n-\int_Xw_i^k(\omega_i+dd^cw_i^k)^n\right)
		\end{align*}where we use $\operatorname{E}_i(u_i^k)=\operatorname{E}_i(w_i^k)=0$ and $\frac{(\omega_i+dd^cw_i^k)^n}{V_i}=\frac{(\omega_0+dd^cw_0^k)^n}{V_0}$. By (\ref{9ofBDL2020ENS}) (one can also use \cite[Theorem A]{BBGZ}),\begin{align*}
			\int_Xu_i^k(\omega_0+dd^cw_i^k)^n-\int_Xw_i^k(\omega_0+dd^cw_i^k)^n\geq \operatorname{E}_i(u_i^k)-\operatorname{E}_i(w_i^k)=0.
		\end{align*}Thus we know that\begin{align*}
		\lim_{k\to\infty}\int_X(u_i^k-w_i^k)(\omega_i+dd^cw_i^k)^n=0
		\end{align*}for each $i$.
		
		On the other hand, by (\ref{8ofBDL2020ENS}), we know that\begin{align*}
			\int_X(w_i^k-u_i^k)(\omega_i+dd^cw_i^k)^n\leq \int_X(w_i^k-u_i^k)(\omega_i+dd^cw_i^k)^j\wedge (\omega_i+dd^cu_i^k)^{n-j}
		\end{align*}for any $j$, and thus using the equality (6) in \cite[Section 2.3]{BDL2020ENS}		
		\begin{align*}
			&0\leq I_{\omega_i}(u_i^k,w_i^k):=\int_X(w_i^k-u_i^k)((\omega_i+dd^cu_i^k)^n-(\omega_i+dd^cw_i^k)^n)\\=&\ \int_X(w_i^k-u_i^k)((\omega_i+dd^cu_i^k)^n+n(\omega_i+dd^cw_i^k)^n)-(n+1)\int_X(w_i^k-u_i^k)(\omega_i+dd^cw_i^k)^n\\ \leq &\ \int_X(w_i^k-u_i^k)(\omega_i+dd^cu_i^k)^n + \sum_{j=1}^{n}\int_X(w_i^k-u_i^k)(\omega_i+dd^cw_i^k)^j\wedge (\omega_i+dd^cu_i^k)^{n-j}\\ & \ +(n+1)\int_X(u_i^k-w_i^k)(\omega_i+dd^cw_i^k)^n\\ = &\  (n+1)\left(\operatorname{E}_i(w_i^k)-\operatorname{E}_i(u_i^k)\right)+(n+1)\int_X(u_i^k-w_i^k)(\omega_i+dd^cw_i^k)^n\\ = &\  (n+1)\int_X(u_i^k-w_i^k)(\omega_i+dd^cw_i^k)^n,
			\end{align*}thus $I_{\omega_i}(u_i^k,w_i^k)\to 0$. By the  quasi-triangle inequality  \cite[Theorem 1.8]{BBEGZ19} of $I_{\omega_i}$, we have\begin{align*}
				I_{\omega_i}(u_i^k,w_i) \leq C(I_{\omega_i}(u_i^k,w_i^k)+I_{\omega_i}(w_i^k,w_i))\to 0.
			\end{align*}So by Lemma \ref{StrongTopo6}, $d_{1,\omega_i}(u_i^k,w_i)\to 0$. Finially, by $d_1$-lsc of $\mathcal{M}_{\operatorname{ccscK}}$, we know that $\vec{w}\in\mathscr{M}$, so the proof finishes.
	\end{proof}

	\begin{lemma}\label{P6holds}
		If there exists a tuple of coupled cscK metrics in $([\omega_i])_{i=0}^m$, then \ref{P6} holds.
	\end{lemma}
	\begin{proof}
		The proof is similar to the proof of \cite[Proposition 6.8]{DarvasRubinstein} and Corollary \ref{3.7}. Assume that $\vec{w}$ is a tuple of coupled cscK potentials. By \ref{P4}, $d_G(G\vec{u},G\vec{v}):=\inf_{f,g\in G}d(f.\vec{u},g.\vec{v})=\inf_{f\in G}d(\vec{u},f.\vec{v}).$ Let $f_l$ be a minimizing sequence. By Proposition \ref{coupledMatsushimaDecomposition}, there exists\begin{align*}
			&k_l\in \operatorname{Iso}_0(X,\omega_0+dd^cw_0) =\cdots =\operatorname{Iso}_0(X,\omega_m+dd^cw_m)\\ & X_l\in \operatorname{iso}_0(X,\omega_0+dd^cw_0) =\cdots =\operatorname{iso}_0(X,\omega_m+dd^cw_m)
		\end{align*}such that $f_l=k_l\exp(JX_l)$. At this time we have\begin{align*}
			&d(\vec{u},f_l.\vec{v})=\sum_{i=0}^{m}d_{1,\omega_i}(u_i,f_l.v_i)\geq \sum_{i=0}^{m}d_{1,\omega_i}(w_i,f_l.v_i)-\sum_{i=0}^{m}d_{1,\omega_i}(w_i,u_i)\\ \geq &\ \sum_{i=0}^{m}d_{1,\omega_i}(w_i,f_l.w_i)-\sum_{i=0}^{m}d_{1,\omega_i}(w_i,u_i)-\sum_{i=0}^{m}d_{1,\omega_i}(f_l.w_i,f_l.v_i)\\ = &\ \sum_{i=0}^{m}d_{1,\omega_i}(k_l^{-1}.w_i,\exp(JX_l).w_i)-\sum_{i=0}^{m}d_{1,\omega_i}(w_i,u_i)-\sum_{i=0}^{m}d_{1,\omega_i}(w_i,v_i)\\ \geq & \sum_{i=0}^{m}||X_l||_{\omega_i+dd^cw_i}-C,
		\end{align*}
		where the last inequality is obtained by the arguments as in the proof of Lemma 3.7 in \cite{BDL2020ENS}.
		Since $f_l$ is a minimizing sequence, $d(\vec{u},f_l.\vec{v})$ is bounded above, so is $||X_l||_{\omega_i+dd^cw_i}$. This means there exists a subsequence (still denoted by) $X_l\to X$. Note that $K=\operatorname{Iso}_0(X,\omega_0+dd^cw_0) =\cdots =\operatorname{Iso}_0(X,\omega_m+dd^cw_m)$ is compact, so we get a  subsequence (still denoted by) $f_l\to f$ in $G=\operatorname{Aut}_0(X)$.
	\end{proof}
	The above arguments yield the following Theorem, which is an instance of \cite[Theorem 3.4]{DarvasRubinstein} and an extension of \cite[Theorem 1.5]{BDL2020ENS}. Furthermore, using \cite[Proposition 5.5]{DarvasRubinstein} yields the proof of Theorem \ref{main}.
	\begin{theorem}\label{dmain}
		Suppose that $(X,(\omega_i)_{i=0}^m)$ is a K\"ahler manifold with a tuple of coupled cscK metrics. Then there exists some $C,D>0$ that\begin{align*}
			\mathcal{M}_{\operatorname{ccscK}}(\vec{u})\geq C\inf_{g\in\operatorname{Aut}_0(X)}\left\{\sum_{i=0}^{m}d_{1,\omega_i}(0,g.u_i)\right\}-D,
		\end{align*}for any $\vec{u}\in\prod_{i=0}^m\mathcal{H}_{\omega_i}$.
	\end{theorem}
	
	\subsection{Another approach by reduced functional}\label{subsec:7}
	\begin{lemma}\label{StrongTopo4}For any two K\"ahler forms $\omega,\omega'$, we have\begin{align*}
				\mathcal{M}^1(X,\omega)=\mathcal{M}^1(X,\omega')
			\end{align*}and the map\begin{align*}
				\operatorname{MA}_{\omega'}^{-1}\circ \operatorname{MA}_{\omega}:\mathcal{E}_{\operatorname{norm}}^1(X,\omega)\to \mathcal{M}^1(X,\omega)=\mathcal{M}^1(X,\omega') \to \mathcal{E}_{\operatorname{norm}}^1(X,\omega')
			\end{align*}is $d_1$-homeomorphism, where $\operatorname{MA}_{\omega},\operatorname{MA}_{\omega'}$ are Monge-Amp\`ere operator for $\omega$ and $\omega'$ respectively (see Theorem \ref{StrongTopo3}). 
		\end{lemma}
		\begin{proof}
			This is the corollary of Theorem \ref{StrongTopo3} and Theorem \ref{BJsynthetic}.
	\end{proof}
	\begin{lemma}\label{StrongTopo5}
		For any two K\"ahler forms $\omega,\omega'$, we have\begin{align*}
			\mathcal{F}_{\omega,\omega'}:\mathcal{E}^1(X,\omega)\mapsto \mathbb{R}\cup \{-\infty\},\ u\mapsto \operatorname{E}_{\omega'}^*\left(\frac{(\omega+dd^cu)^n}{V_{\omega}}\right)
		\end{align*}is finite-valued, $d_{1,\omega}$-continuous and bounded on any $d_{1,\omega}$-bounded subset, where $\operatorname{E}_{\omega'}^*$ is defined by (\ref{energyofmeasure}).
	\end{lemma}
	\begin{proof}
		By \cite[Proposition 4.1]{Nezza2016} and \cite[Lemma 4.4, Theorem 4.7]{BBGZ}, we know that $\mathcal{E}^1(X,\omega')\subset L^1\left(\frac{(\omega+dd^cu)^n}{V_{\omega}}\right)$ for any $u\in \mathcal{E}^1(X,\omega)$ and that $\operatorname{E}_{\omega'}^*\left(\frac{(\omega+dd^cu)^n}{V_{\omega}}\right)$ is finite.
		
		Now let $\varphi_i\to \varphi$ in $(\mathcal{E}^1(X,\omega),d_{1,\omega})$. If we put $\tilde{\varphi}_i=\varphi_i-\sup_X\varphi_i$ and $\tilde{\varphi}=\varphi-\sup_X\varphi$, then by Hartogs Lemma (see for example \cite[Proposition 8.4 (2)]{GZ17}), we have $\sup_X\varphi_i\to\sup_X\varphi$. Thus
		\begin{equation}\label{minussup}
			\begin{aligned}
			d_{1,\omega}(\tilde{\varphi}_i,\tilde{\varphi})&\leq d_{1,\omega}(\tilde{\varphi}_i+\sup_X\varphi_i-\sup_X\varphi,\tilde{\varphi})+d_{1,\omega}(\tilde{\varphi}_i+\sup_X\varphi_i-\sup_X\varphi,\tilde{\varphi}_i)\\&=d_{1,\omega}(\varphi_i,\varphi)+\left|\sup_X\varphi-\sup_X\varphi_i\right|\to 0,
		\end{aligned}
		\end{equation}i.e.
		$\tilde{\varphi}_i\to\tilde{\varphi}$ in $(\mathcal{E}_{\operatorname{norm}}^1(X,\omega),d_{1,\omega})$. By Lemma \ref{StrongTopo4}, we have\begin{align*}
			\operatorname{MA}_{\omega'}^{-1}\circ \operatorname{MA}_{\omega}(\tilde{\varphi}_i)\to \operatorname{MA}_{\omega'}^{-1}\circ \operatorname{MA}_{\omega}(\tilde{\varphi})\ \text{in}\ (\mathcal{E}_{\operatorname{norm}}^1(X,\omega'),d_{1,\omega'}).
		\end{align*}By Theorem \ref{StrongTopo3},\begin{align*}
			\frac{\left(\omega'+dd^c(	\operatorname{MA}_{\omega'}^{-1}\circ \operatorname{MA}_{\omega}(\tilde{\varphi}_i))\right)^n}{V_{\omega'}}\to \frac{\left(\omega'+dd^c(	\operatorname{MA}_{\omega'}^{-1}\circ \operatorname{MA}_{\omega}(\tilde{\varphi}))\right)^n}{V_{\omega'}}
		\end{align*}under the strong topology of $\mathcal{M}^1(X,\omega')$, and thus\begin{align*}
			\operatorname{E}_{\omega'}^*\left(\frac{(\omega+dd^c\tilde{\varphi}_i)^n}{V_{\omega}}\right)&=\operatorname{E}_{\omega'}^*\left(\frac{\left(\omega'+dd^c(	\operatorname{MA}_{\omega'}^{-1}\circ \operatorname{MA}_{\omega}(\tilde{\varphi}_i))\right)^n}{V_{\omega'}}\right)\\&\to\operatorname{E}_{\omega'}^*\left(\frac{\left(\omega'+dd^c(	\operatorname{MA}_{\omega'}^{-1}\circ \operatorname{MA}_{\omega}(\tilde{\varphi}))\right)^n}{V_{\omega'}}\right)= \operatorname{E}_{\omega'}^*\left(\frac{(\omega'+dd^c\tilde{\varphi})^n}{V_{\omega'}}\right),
		\end{align*}which shows the $d_{1,\omega}$-continuity of $\mathcal{F}_{\omega,\omega'}$.
		
		Let $W$ be a $d_{1,\omega}$-bounded set, then as in (\ref{minussup}), $\tilde{W}:=\left\{u-\sup_Xu:u\in W\right\}$ is also $d_{1,\omega}$-bounded. By Lemma \ref{GPT0}, $\operatorname{MA}_{\omega'}^{-1}\circ \operatorname{MA}_{\omega}(\tilde{W})$ is $d_{1,\omega'}$-bounded. Thus, the Lemma can be reduced to showing that\begin{align*}
			\mathcal{E}_{\operatorname{norm}}^1(X,\omega')\to \mathbb{R},\ \varphi\mapsto \operatorname{E}_{\omega'}^*\left(\frac{(\omega'+dd^c\varphi)^n}{V_{\omega'}}\right)=\int_X\varphi\frac{(\omega'+dd^c\varphi)^n}{V_{\omega'}}-\frac{1}{V_{\omega'}}\operatorname{E}_{\omega'}(\varphi)
		\end{align*}is bounded on any $d_{1,\omega'}$-bounded set, where the last equality follows from \cite[Theorem 4.1]{BBGZ}. This is almost immediate because by (\ref{AubinJinequality})\begin{align*}
			\int_X \varphi (\omega'+dd^c \varphi)^n-\operatorname{E}_{\omega'}(\varphi) &=I_{\omega'}(\varphi,0)-J_{\omega'}(\varphi),\\
			0 \leq I_{\omega'}(\varphi,0)-J_{\omega'}(\varphi)&\leq \frac{n}{n+1}I_{\omega'}(\varphi,0)\leq \frac{n}{n+1}\mathbf{I}_{1,\omega'}(\varphi,0).
		\end{align*}Applying Theorem \ref{Theorem3ofDarvas2} gives us the conclusion.
	\end{proof}

	\begin{theorem}\label{reducedfiniteenergyextension}
		Suppose $X$ is a compact connected K\"ahler manifold with K\"{a}hler forms $\omega_0,\cdots,\omega_m$. The reduced coupled K-energy $\mathcal{M}_{\operatorname{red}}:\mathcal{E}^1(X,\omega_0)\to \mathbb{R}\,\cup\{\infty\}$ is defined by 
			\begin{equation}\label{reducedfiniteenergyextensionformula}
			\begin{aligned}
				&\mathcal{M}_{\operatorname{red}}(u)= \mathcal{M}_{\operatorname{cscK}}(u)+\frac{\overline{S}+n}{V_0n!}\operatorname{E}_{0}(u)+\sum_{i=1}^m\left(\frac{1}{n!}\operatorname{E}_{\omega_i}^*\left(\frac{(\omega_0+dd^cu)^n}{V_0}\right)+\frac{1}{V_0(n-1)!}\operatorname{E}^{i}_{\omega_0}(u)\right),
			\end{aligned}
		\end{equation}which is $d_{1,\omega_0}$-lower semicontinuous. Additionally, $\mathcal{M}_{\operatorname{red}}$ is convex along any finite-energy geodesics in $\mathcal{E}^1(X,\omega_0)$.
	\end{theorem}
	\begin{proof}
		By Lemma \ref{StrongTopo5}, $\operatorname{E}_{\omega_i}^*\left(\frac{(\omega_0+dd^cu_0)^n}{V_0}\right)$ is finite-valued and $d_{1,\omega_0}$-continuous. So by \cite[Proposition 4.1, Proposition 4.4,  Theorem 1.2]{BDL2017GT}, $\mathcal{M}_{\operatorname{red}}$ is $d_{1,\omega_0}$-lower semicontinuous.
		
		To show convexity, let $u(t),t\in [0,1]$, be a finite-energy geodesic in $\mathcal{E}^1(X,\omega_0)$. Let $u_i(0),u_i(1)\in \mathcal{E}^1(X,\omega_i)$ be such that\begin{align*}
			\frac{(\omega_0+dd^cu(0))^n}{V_0}=\frac{(\omega_i+dd^cu_i(0))^n}{V_i},\  \frac{(\omega_0+dd^cu(1))^n}{V_0}=\frac{(\omega_i+dd^cu_i(1))^n}{V_i}.
		\end{align*}Then by \cite[Theorem 4.1]{BBGZ}, we have\begin{align*}
			\operatorname{E}_{\omega_i}^*\left(\frac{(\omega_0+dd^cu(0))^n}{V_0}\right)&=\frac{1}{V_0}\int_Xu_i(0)(\omega_0+dd^cu_0)^n-\frac{1}{V_i}\operatorname{E}_{i}(u_i(0)),\\
			\operatorname{E}_{\omega_i}^*\left(\frac{(\omega_0+dd^cu(1))^n}{V_0}\right)&=\frac{1}{V_0}\int_Xu_i(1)(\omega_0+dd^cu_0)^n-\frac{1}{V_i}\operatorname{E}_{i}(u_i(1)),
		\end{align*}and thus\begin{align*}
			\mathcal{M}_{\operatorname{red}}(u(0))=\mathcal{M}_{\operatorname{ccscK}}(u(0),u_1(0),\cdots,u_m(0)),\ \mathcal{M}_{\operatorname{red}}(u(1))=\mathcal{M}_{\operatorname{ccscK}}(u(1),u_1(1),\cdots,u_m(1)).
		\end{align*}\indent Let $u_i(t)$ be finite-energy geodesic connecting $u_i(0),u_i(1)$. Then we have\begin{align*}
			\operatorname{E}_{\omega_i}^*\left(\frac{(\omega_0+dd^cu(t))^n}{V_0}\right)&=\inf_{v\in\mathcal{E}^1(X,\omega_i)}\left\{\frac{1}{V_0}\int_Xv(\omega_0+dd^cu(t))^n-\frac{1}{V_i}\operatorname{E}_{i}(v)\right\}\\&\leq \frac{1}{V_0}\int_Xu_i(t)(\omega_0+dd^cu(t))^n-\frac{1}{V_i}\operatorname{E}_{i}(u_i(t)).
		\end{align*}So by Theorem \ref{finiteenergyextension},\begin{align*}
			\mathcal{M}_{\operatorname{red}}(u(t))&\leq \mathcal{M}_{\operatorname{ccscK}}(u(t),u_1(t),\cdots,u_m(t))\\&\leq (1-t)\mathcal{M}_{\operatorname{ccscK}}(u(0),u_1(0),\cdots,u_m(0))+t\mathcal{M}_{\operatorname{ccscK}}(u(1),u_1(1),\cdots,u_m(1))\\&=(1-t)\mathcal{M}_{\operatorname{red}}(u(0))+t\mathcal{M}_{\operatorname{red}}(u(1)).
		\end{align*}
This means that $\mathcal{M}_{\operatorname{red}}$ satisfies chord inequality along finite-energy geodesic $u(t)$. When $u(0),u(1)\in \operatorname{Ent}(X,\omega)$, we have $u(t)\in\operatorname{Ent}(X,\omega)$ by \cite[Theorem 4.10]{BDL2017GT}. Thus $\mathcal{M}_{\operatorname{red}}(u(t))$ is finite-valued. At this time, the continuity of $\mathcal{M}_{\operatorname{red}}(u(t))$ is given by chord inequality and $d_{1,\omega_0}$-lower semicontinuity.
	\end{proof}

	\begin{lemma}\label{reducedminimizer}
			There is 1-to-1 correspondence\begin{align*}
				\mathscr{M}&\leftrightarrow \mathscr{M}_{\operatorname{red}}:=\left\{u\in \mathcal{E}^1(X,\omega):\operatorname{E}_{0}(u)=0,\mathcal{M}_{\operatorname{red}}(u)=\inf_{v\in \mathcal{E}^1(X,\omega_0)}\mathcal{M}_{\operatorname{red}}(v)\right\}, \ (u_i)\mapsto u_0.
			\end{align*}
		\end{lemma}
		\begin{proof}
			The proof is straightforward by  setting inverse map as\begin{align*}
				\mathscr{M}_{\operatorname{red}}\to \mathscr{M},\ u_0\mapsto (u_i),
			\end{align*}where $u_i\in \mathcal{E}^1(X,\omega_i)\cap \operatorname{E}_{i}^{-1}(0)$ is uniquely determined by\begin{align*}
				\frac{(\omega_0+dd^cu_0)^n}{V_0}=\frac{(\omega_i+dd^cu_i)^n}{V_i}.
			\end{align*}By \cite[Theorem 4.1]{BBGZ}, this map is well-defined.
		\end{proof}
		With the support of Lemma \ref{StrongTopo5} and Theorem \ref{reducedfiniteenergyextension}, by following the proof of \cite[Proposition 3.1]{BDL2020ENS} and Proposition \ref{3.1}, we can prove the next Proposition in the reduced case:
		\begin{proposition}\label{reduced3.1}
			Assume that $\mathscr{M}$ (or $\mathscr{M}_{\operatorname{red}}$) is nonempty and $u\in \mathcal{H}_{\omega_0}\cap\operatorname{E}^{-1}_{0}(0)$. Then for any $\lambda>0$, there exists a unique minimizer $v(\lambda)$ in $\mathcal{E}^1(X,\omega_0)\cap\operatorname{E}_{0}^{-1}(0)$ of\begin{align*}
				\mathcal{M}_{\operatorname{red}}^{\lambda\omega_{0,u}}(v):=\mathcal{M}_{\operatorname{red}}(v)+\frac{1}{V_0n!}\operatorname{E}_{0}^{\lambda\omega_{0,u}}(v)-\frac{1}{V_0^2n!}\left(\int_X\lambda\omega_{0,u}\wedge\omega_0^{n-1}\right)\operatorname{E}_{0}(v).
			\end{align*}The curve $\lambda\mapsto v(\lambda)$ is $d_{1,\omega_0}$-continuous, $d_{1,\omega_0}$-bounded with $v(0)$ being the unique minimizer of $\operatorname{E}_{0}$ on $\mathscr{M}_{\operatorname{red}}$. Additionally, for any $w\in \mathcal{E}^1(X,\omega_0)\cap\operatorname{E}_{0}^{-1}(0)$, we have\begin{align}\label{reduced23}
				I_{\omega_0}(v(\lambda),u)\leq n(n+1)I_{\omega_0}(w,u).
			\end{align}
		\end{proposition}

		\begin{proof}
			Fix $\lambda>0$. Let
			$v^k$ be a minimizing sequence of $\mathcal{M}_{\operatorname{red}}^{\lambda\omega_{0,u}}$ in $\mathcal{E}^1(X,\omega)\cap \operatorname{E}_{0}^{-1}(0)$. Although $\mathcal{M}_{\operatorname{red}}$ and $\mathcal{M}_{\operatorname{red}}^{\lambda\omega_{0,u}}$ may take the value $\infty$, our sequence satisfies 
$$\mathcal{M}_{\operatorname{red}}^{\lambda\omega_{0,u}}(v^k)\to\inf_{\mathcal{E}^1(X,\omega_0)\cap \operatorname{E}_0^{-1}(0)}\mathcal{M}_{\operatorname{red}}^{\lambda\omega_{0,u}}<\infty.$$
				Thus, after discarding finitely many terms, we may assume that
				$\mathcal{M}_{\operatorname{red}}^{\lambda\omega_{0,u}}(v^k)$ is bounded above for every $k$. By \cite[(11)]{BDL2020ENS}, we have $\operatorname{E}_{0}^{\omega_{0,u}}(v^k)\geq \operatorname{E}_{0}^{\omega_{0,u}}(u)$, i.e. $\operatorname{E}_{0}^{\omega_{0,u}}(v^k)$ is bounded from below. Since $\mathscr{M}_{\operatorname{red}}\neq \varnothing$, $\mathcal{M}_{\operatorname{red}}$ is bounded form below and so is $\mathcal{M}_{\operatorname{red}}^{\lambda\omega_{0,u}}(v^k)=\mathcal{M}_{\operatorname{red}}(v^k)+\frac{\lambda}{V_0n!}\operatorname{E}_{0}^{\omega_{0,u}}(v_0^k)$ (recall that $\operatorname{E}_{0}(v^k)=0$). These lower bounds together give that both $\mathcal{M}_{\operatorname{red}}(v^k)$ and $\operatorname{E}_{0}^{\omega_{0,u}}(v^k)$ are in fact uniformly bounded.
			
			By \cite[Proposition 5.5]{DarvasRubinstein}, $d_{1,\omega_0}(0,v^k)\leq C(J_{\omega_0}(v^k)+1)$ for some $C>0$. By (\ref{AubinJinequality}), $J_{\omega_0}(v^k)\leq I_{\omega_0}(0,v^k)$. Thus by \cite[Theorem 1.8]{BBEGZ19} and \cite[(11)]{BDL2020ENS}, we have $d_{1,\omega_0}(0,v^k)\leq \max\{C,cC\}( 1+I_{\omega_0}(0,u)+I_{\omega_0}(u,v^k))\leq  \max\{C,cC\}(1+I_{\omega_0}(0,u)+\operatorname{E}_{0}^{\omega_{0,u}}(v^k)- \operatorname{E}_{0}^{\omega_{0,u}}(u))$ i.e. $d_{1,\omega_0}(0,v^k)$ is uniformly bounded.
			
			Since $\mathcal{M}_{\operatorname{red}}(v)=\operatorname{Ent}\left((\omega_0+dd^cv)^n,\omega_0^n\right)+\text{Energy part}$ with Energy part bounded on $d_{1,\omega_0}$-bounded subsets by Lemma \ref{StrongTopo5} and \cite[Proposition 4.1, Proposition 4.4]{BDL2017GT}, we have\begin{align*}
				0\leq\operatorname{Ent}\left((\omega_0+dd^cv^k)^n,\omega_0^n\right)
			\end{align*}is uniformly bounded. So by \cite[Theorem 2.17]{BBEGZ19} (see also \cite[Theorem 5.6]{DarvasRubinstein}), there exists a subsequence of $(v^k)_{k=1}^\infty$ that converges to some $v(\lambda)$. By $d_1$-lsc of $\mathcal{M}_{\operatorname{red}}$ we know that $v(\lambda)$ is a minimizer of $\mathcal{M}_{\operatorname{red}}^{\lambda\omega_{0,u}}$. Suppose that $v'$ is another minimizer of $\mathcal{M}_{\operatorname{red}}^{\lambda\omega_{0,u}}$ in $\mathcal{E}^1(X,\omega_0)\cap \operatorname{E}_{0}^{-1}(0)$. Then there exist a finite energy geodesic $u(t)$ connecting them. By Theorem \ref{reducedfiniteenergyextension} and \cite[Proposition 4.1, Proposition 4.4]{BDL2017GT}, $\mathcal{M}_{\operatorname{red}}^{\lambda\omega_{0,u}}(u(t))$ is convex and thus constant. Then $\mathcal{M}_{\operatorname{red}}(u(t))$ and $\operatorname{E}_0^{\lambda\omega_{0,u}}(u(t))$ are linear. By \cite[Theorem 4.12]{BDL2017GT}, $v(\lambda)=v'$ and thus $v(\lambda)$ is unique in $\mathcal{E}^1(X,\omega_0)\cap \operatorname{E}_{0}^{-1}(0)$.
			
			Now we prove (\ref{reduced23}). Choose any $w\in \mathscr{M}_{\operatorname{red}}$. Since $v(\lambda)$ and ${w}$ minimize $\mathcal{M}_{\operatorname{red}}^{\lambda\omega_{0,u}}$ and $\mathcal{M}_{\operatorname{red}}$ respectively, we have the following:\begin{equation}\label{reducedtrick}
				\begin{aligned}
					&\mathcal{M}_{\operatorname{red}}({w})+\frac{\lambda}{V_0n!}\operatorname{E}_{0}^{\omega_{0,u}}(v(\lambda))\leq\mathcal{M}_{\operatorname{red}}(v(\lambda))+\frac{\lambda}{V_0n!}\operatorname{E}_{0}^{\omega_{0,u}}(v(\lambda))\\=&\  \mathcal{M}_{\operatorname{red}}^{\lambda\omega_{0,u}}(v(\lambda))\leq\mathcal{M}_{\operatorname{red}}^{\lambda\omega_{0,u}}({w}) =\mathcal{M}_{\operatorname{red}}({w})+\frac{\lambda}{V_0n!}\operatorname{E}_{0}^{\omega_{0,u}}(w).
				\end{aligned}
			\end{equation}Thus $\operatorname{E}_{0}^{\omega_{0,u}}(v(\lambda))\leq \operatorname{E}_{0}^{\omega_{0,u}}(w)$. By \cite[(11)]{BDL2020ENS}, we have\begin{align*}
				\frac{1}{n(n+1)}I_{\omega_0}(v(\lambda),u)\leq \operatorname{E}_{0}^{\omega_{0,u}}(v(\lambda))-\operatorname{E}_{0}^{\omega_{0,u}}(u)\leq \operatorname{E}_{0}^{\omega_{0,u}}(w)-\operatorname{E}_{0}^{\omega_{0,u}}(u)\leq I_{\omega_0}(w,u),
			\end{align*}so we get (\ref{reduced23}).
			
			Next we prove that $(v(\lambda))$ is $d_{1,\omega_0}$-bounded and relatively $d_{1,\omega_0}$-compact. By (\ref{23}) and the quasi-triangle inequality \cite[Theorem 1.8]{BBEGZ19} of Aubin $I$-functional, we have\begin{align*}
				I_{\omega_0}(v(\lambda),0)\leq c\left(I_{\omega_0}(v(\lambda),u)+I_{\omega_0}(u,0)\right)\leq c\left(n(n+1)I_{\omega_0}(w,u)+I_{\omega_0}(u,0)\right)
			\end{align*}for any $w\in\mathscr{M}$. Thus $I_{\omega_0}(v(\lambda),0)$ is uniformly bounded for $\lambda\in (0,1]$. Since $\operatorname{E}_{0}(v(\lambda))=0$, by (\ref{9ofBDL2020ENS}) we have $\int_X v(\lambda)\omega_{0,v(\lambda)}^{n}\leq 0\leq \int_X v(\lambda)\omega_0^{n}$. From this and the definition of the Aubin $I$-functional we see that $\int_X v(\lambda)\omega_0^{n}$ is uniformly bounded. Thus \cite[Proposition 2.7]{GZ05} reveals that $\sup_Xv(\lambda)$ is uniformly
			bounded. Hence \cite[Proposition 5.5]{DarvasRubinstein} implies that $d_{1,\omega_0}(0,v({\lambda}))$
			is uniformly bounded for $\lambda>0$.
			
			Observe now that we have a trivial upper
			bound
			\[
			\mathcal{M}_{\operatorname{red}}^{\lambda\omega_{0,u}}(v(\lambda))\leq \mathcal{M}_{\operatorname{red}}^{\lambda\omega_{0,u}}(0)=\mathcal{M}_{\operatorname{red}}(0).
			\]
			Since all terms except the entropy in the expression of $\mathcal{M}_{\operatorname{red}}^{\lambda\omega_{0,u}}(v(\lambda))$ are bounded on any  $d_{1,\omega_0}$-bounded subsets by Lemma \ref{StrongTopo5} and \cite[Proposition 4.1, Proposition 4.4]{BDL2017GT}, it follows that
			\[
			0\leq \operatorname{Ent}\left((\omega_0+dd^cv(\lambda))^n,\omega_0^n\right)
			\]
			is also uniformly bounded from above, ultimately giving that
			$(v(\lambda))_{\lambda>0}$ is relatively $d_1$-compact, again by \cite[Theorem 2.17]{BBEGZ19}.
			
			We now prove the $d_{1,\omega_0}$-continuity of $v(\lambda)$ for $\lambda>0$. It suffices to prove that any limit of $v(\lambda_k)$ coincides with $v(\lambda)$ when $\lambda_k\to\lambda>0$. Note that for any ${h}\in \mathcal{E}^1(X,\omega)\cap \operatorname{E}_{0}^{-1}(0)$, we have\begin{align*}
				\mathcal{M}_{\operatorname{red}}^{\lambda_{k_j}\omega_{0,u}}(v(\lambda_{k_j}))\leq \mathcal{M}_{\operatorname{red}}^{\lambda_{k_j}\omega_{0,u}}(h).
			\end{align*}Let $j\to\infty$, by the $d_1$-lower semicontinuity of $\mathcal{M}_{\operatorname{red}}$ and the joint continuity of $(v,\lambda)\mapsto \operatorname{E}_0^{\lambda\omega_{0,u}}(v)$, we have\begin{align*}
				\mathcal{M}_{\operatorname{red}}^{\lambda\omega_{0,u}}\left(\lim_{j\to\infty}v(\lambda_{k_j})\right)\leq \mathcal{M}_{\operatorname{red}}^{\lambda\omega_{0,u}}(h).
			\end{align*}Then $\lim_{j\to\infty}v(\lambda_{k_j})=v(\lambda)$ is a minimizer of $\mathcal{M}_{\operatorname{red}}^{\lambda\omega_{0,u}}$ in $\mathcal{E}^1(X,\omega_0)\cap \operatorname{E}_0^{-1}(0)$, which is unique by the agrument in the third paragraph.
			
			Consider the case $\lambda_k\to 0$. It suffices also to prove that any limit of $v(\lambda_k)$ coincides. Suppose that ${p}$ is a limit of $v(\lambda_k)$. By the joint lower semi-continuity of $({h},\lambda)\mapsto \mathcal{M}_{\operatorname{red}}^{\lambda\omega_{0,u}}(h)$, we know that $p\in\mathscr{M}_{\operatorname{red}}$. Recall that by (\ref{reducedtrick})\begin{align*}
				\operatorname{E}_{0}^{\omega_{0,u}}(v(\lambda_k))\leq \operatorname{E}_{0}^{\omega_{0,u}}(w)
			\end{align*} for any $w\in\mathscr{M}_{\operatorname{red}}$. Let $\lambda_k\to 0$, we have\begin{align*}
				\operatorname{E}_{0}^{\omega_{0,u}}(p)\leq \operatorname{E}_{0}^{\omega_{0,u}}(w)
			\end{align*}and thus ${p}$ is a minimizer of $\operatorname{E}_{0}^{\omega_{0,u}}$ in $\mathscr{M}_{\operatorname{red}}$. Since $\mathscr{M}_{\operatorname{red}}$ is geodesically convex by Lemma \ref{2.2} (i) and Lemma \ref{reducedminimizer}. For any minimizer ${q}$ of $\operatorname{E}_{0}^{\omega_{0,u}}$ in $\mathscr{M}_{\operatorname{red}}$, there is a finite energy geodesic connecting $p$ and $q$, along which the energy $\operatorname{E}_{0}^{\omega_{0,u}}$ is constant and thus linear. So by \cite[Theorem 4.12]{BDL2017GT}, we have $p=q$.
		\end{proof}
		\begin{theorem}\label{ReducedAutJCoercive}
			Suppose that $(X,(\omega_i)_{i=0}^m)$ is a K\"ahler manifold with a tuple of coupled cscK metrics. Then there exists some $C,D>0$ that\begin{align*}
				\mathcal{M}_{\operatorname{red}}(v)\geq C\inf_{g\in\operatorname{Aut}_0(X)}\left\{d_{1,\omega_0}(0,g.v)\right\}-D,
			\end{align*}for any $v\in\mathcal{H}_{\omega_0}$.
		\end{theorem}
		\begin{proof}
			By Theorem \ref{main}, there exists some $C,D>0$ that\begin{align*}
				\mathcal{M}_{\operatorname{ccscK}}(\vec{u})\geq C\inf_{g\in\operatorname{Aut}_0(X)}\left\{\sum_{i=0}^{m}d_{1,\omega_i}(0,g.u_i)\right\}-D\geq C\inf_{g\in\operatorname{Aut}_0(X)}\left\{d_{1,\omega_0}(0,g.u_0)\right\}-D
			\end{align*}for any $\vec{u}\in\prod_{i=0}^m\mathcal{H}_{\omega_i}$. Given $v\in\mathcal{H}_{\omega_0}$, take $v_i\in\mathcal{E}^1(X,\omega_i)$ such that\begin{align*}
				\frac{(\omega_i+dd^cv_i)^n}{V_i}=\frac{(\omega_0+dd^cv_0)^n}{V_0}, \  v_0=v.
			\end{align*}Then by (\ref{reducedfiniteenergyextensionformula}), we have\begin{align*}
				\mathcal{M}_{\operatorname{red}}(v)=\mathcal{M}_{\operatorname{ccscK}}(\vec{v})\geq C\inf_{g\in\operatorname{Aut}_0(X)}\left\{d_{1,\omega_0}(0,g.v)\right\}-D,
			\end{align*}which proves the Theorem.
		\end{proof}
\boldmath
\section{Coupled $\operatorname{Aut}_0(X)_r$-uniform K-stability}\label{sec:4}
\unboldmath

\subsection{Twisted cohomological test configurations}
The following discussion generalizes the algebraic treatments in Section \ref{testconfigurations}. Related material has been mentioned in, for example, \cite{AJL2023GT,hallam2023stabilityweightedextremalmanifolds}, and possibly elsewhere in the literature. To ensure that the discussion is self-contained, we provide some details here.

In this subsection, we consider a compact subgroup $K\subset\operatorname{Aut}_0(X)$ with complexification $G=K^{\mathbb{C}}\subset\operatorname{Aut}_0(X)$, and denote by $T:=Z(G)_0$ the identity component of the center of $G$. Let $S$ be the maximal compact torus of $T$,  $N:=\operatorname{Hom}(\mathbb{C}^*,T)$ be the cocharacter lattice, and set $N_{\mathbb{K}}:=N\otimes_{\mathbb{Z}}\mathbb{K}$ for $\mathbb{K}\in\{\mathbb{Q},\mathbb{R}\}$.

\begin{definition}\label{coho_tc}
	A compactified cohomological test configuration $(\overline{\mathcal{X}},\mathcal{A})$ for $(X,\alpha)$ is called $G$-equivariant if it admits a holomorphic $G$-action $\lambda$ on $\overline{\mathcal{X}}$ preserving $\mathcal{A}$, such that:\\
	(i) Under the natural identification $\pi^{-1}(\mathbb{P}^1\backslash\{0\})\simeq X\times(\mathbb{P}^1\backslash\{0\})$, the $G$-action agrees with the product action $g.(x,\tau)=(g.x,\tau)$;\\
	(ii) The $G$-action commutes with the $\mathbb{C}^*$-action defining the test configuration.
	
	The notion of a $T$-equivariant cohomological test configuration is defined similarly, with $G$ replaced by $T$.
\end{definition}
	Consider now a (not necessarily smooth) $T$-equivariant compactified cohomological test configuration $(\overline{\mathcal{X}},\mathcal{A})$. Then, as in Section \ref{testconfigurations}, we can define $\mathcal{X}_\xi$ to be the $\xi$-twist of $\mathcal{X}$. Note that these families are isomorphic over $\mathbb{C}$ after forgetting the $\mathbb{C}^*$-actions, but their compactifications $\overline{\mathcal{X}}_\xi$ and $\overline{\mathcal{X}}$ may differ because the gluing at infinity depends on the respective actions. 
	
	Denote by $\mu:X\times(\mathbb{P}^1\backslash \{0\})\simeq\overline{\mathcal{X}}\backslash\mathcal{X}_0$ the natural $\mathbb{C}^*$-equivariant isomorphism. Take $\omega$ be a smooth $S$-invariant K\"ahler form in $\alpha$ and $\Omega$ be a smooth $S\times \mathbb{S}^1$-invariant representative of $\mathcal{A}$. Then there exists a smooth $S\times \mathbb{S}^1$-invariant $\Phi$ on $X\times(\mathbb{P}^1\backslash\{0\})$ such that $(\Omega)|_{\overline{\mathcal{X}}\backslash\mathcal{X}_0}=\mu^*\Omega=\operatorname{pr}_1^*\omega+dd^c\Phi$ by Definition \ref{cohomologicaltestconfiguration} (iii). 
	
	Note that natural $\mathbb{C}^*$-equivariant gluing $X\times\mathbb{C}^*\simeq (\mathcal{X}_\xi)_{\mathbb{C}^*}$ is given by\begin{align*}
		\mu_\xi:X\times\mathbb{C}^*\simeq(\mathcal{X}_\xi)_{\mathbb{C}^*}=\mathcal{X}_{\mathbb{C}^*},\ (x,\tau)\mapsto \mu(\exp(\log|\tau|\xi)(x),\tau).
	\end{align*}By analogy with the algebraic case, the twisted class $\mathcal{A}_\xi$ should be obtained by extending $\Omega|_{\overline{\mathcal{X}}\setminus\mathcal{X}_0}$ using the twisted action, and its restriction to $(\overline{\mathcal{X}}_\xi)_{\mathbb{P}^1\setminus\{0\}}$ should equal to $\operatorname{pr}_1^*[\omega]$ under the natural trivialization $\mu_\xi$. We will explain how to construct this extension.
	
	Set $H_\xi:X\times \mathbb{C}^*\to X\times \mathbb{C}^*,(x,\tau)\mapsto (\exp(\log|\tau|\xi)x,\tau)$ and\begin{align*}
		\Psi(x,\tau)=\Phi\circ H_\xi(x,\tau)+(\exp(\log|\tau|\xi).0)(x),
	\end{align*}where $\exp(\log|\tau|\xi).0\in \operatorname{E}_\omega^{-1}(0)$ is uniquely defined by $\exp(\log|\tau|\xi)^*\omega=\omega+dd^c(\exp(\log|\tau|\xi).0)$. On $\pi^{-1}(\mathbb{C}^*)$, we have\begin{align*}
	\mu_\xi^*\Omega&=H_\xi^*\mu^*\Omega = H_\xi^*(\operatorname{pr}_1^*\omega+dd^c\Phi)=H_\xi^*\operatorname{pr}_1^*\omega+dd^c(\Phi\circ H_\xi)\\&=\operatorname{pr}_1^*\omega+dd^c(\exp(\log|\tau|\xi).0)+dd^c(\Phi\circ H_\xi)=\operatorname{pr}_1^*\omega+dd^c\Psi.
	\end{align*}Take $\chi$ to be a smooth $\mathbb{S}^1$-invariant non-negative function on $\mathbb{P}^1$ supported in $\{[z:1],|z|\leq 1/2\}$ and equal to $1$ near $[0:1]$. Set\begin{align*}
	\Omega_\xi=\begin{cases}
		\Omega+dd^c((\chi-1)\Psi\circ \mu_\xi^{-1}), \ \text{on}\ \mathcal{X}_\xi,\\
		\operatorname{pr}_1^*\omega+dd^c(\chi\Psi), \ \text{on}\ (\overline{\mathcal{X}}_\xi)_{\mathbb{P}^1\backslash\{0\}}=X\times(\mathbb{P}^1\backslash\{0\}),
	\end{cases}
	\end{align*}which is well defined since\begin{align*}
		\mu_\xi^*(\Omega+dd^c((\chi-1)\Psi\circ \mu_\xi^{-1})=\mu_\xi^*\Omega+dd^c((\chi-1)\Psi)=\operatorname{pr}_1^*\omega+dd^c(\chi\Psi)
	\end{align*}on $X\times\mathbb{C}^*\overset{\mu_\xi}{\simeq}(\mathcal{X}_\xi)_{\mathbb{C}^*}$.
\begin{theorem}\label{twistcohomologicaltestconfiguration1}
	The cohomological class $\mathcal{A}_\xi:=[\Omega_\xi]\in H^{1,1}(\mathcal{X}_\xi,\mathbb{R})$ is independent of the choice of $\Omega,\ \omega,\ \chi,\ \Phi$.
\end{theorem}
\begin{proof}
	In this proof, we use $\Omega_\xi$ and $\Omega_\xi'$ to denote the forms obtained from the original and modified choices, respectively. Given $\Omega, \omega,\Phi$, for different $\chi,\chi'$, we have\begin{align*}
		(\chi-1)\Psi\circ \mu_\xi^{-1}-(\chi'-1)\Psi\circ \mu_\xi^{-1}=(\chi-\chi')\Psi\circ \mu_\xi^{-1},
	\end{align*}which is a smooth function vanishing near both the fibers over $0$ and $\infty$. Thus the class $[\Omega_\xi]$ is independent of $\chi$.
	
	Fix $\Omega,\ \omega,\ \chi$. For different $\Phi,\ \Phi'$ with $dd^c\Phi = dd^c\Phi'$, there exists $b:\mathbb{P}^1\backslash\{0\}\to \mathbb{C}$ such that $\Phi'= \Phi + b\circ\operatorname{pr}_1$. Thus\begin{align*}
		\Omega'_\xi-\Omega_\xi=
		\begin{cases}
			\Omega'-\Omega + dd^c((\chi-1)b\circ\operatorname{pr}_1\circ H_\xi\circ \mu_\xi^{-1})=dd^cb+dd^c((\chi-1)b)=dd^c(\chi b)\ \text{on}\ \mathcal{X}_\xi,\\
			dd^c(\chi(b\circ H_\xi))=dd^c(\chi b),\ \text{on}\ (\overline{\mathcal{X}}_\xi)_{\mathbb{P}^1\backslash\{0\}}=X\times(\mathbb{P}^1\backslash\{0\}).
		\end{cases}
	\end{align*}So $[\Omega_\xi]=[\Omega_\xi']$.
	
	Fix now $\Omega,\ \chi,\ \Phi$, for different $\omega,\ \omega'$, there exists $S$-invariant function $f$ on $X$ such that $\omega+dd^cf=\omega'$. At this time, we have\begin{align*}
		(\Omega)|_{\overline{\mathcal{X}}\backslash\mathcal{X}_0}=\mu^*\Omega=\operatorname{pr}_1^*\omega+dd^c\Phi=\operatorname{pr}_1^*\omega'+dd^c\Phi'.
	\end{align*}So we can set $\Phi'=\Phi-f\circ\operatorname{pr}_1$. On the other hand, by the cocycle identity of $\operatorname{E}$, we have\begin{align*}
	&\operatorname{E}_\omega(f+v)-\operatorname{E}_\omega(f)=\operatorname{E}_{\omega'}(v),	\\ &\operatorname{E}_\omega(g.0+f\circ g)=\operatorname{E}_\omega(g.0+f\circ g)-\operatorname{E}_\omega(g.0)=\operatorname{E}_{g^*\omega}(f\circ g)=\operatorname{E}_\omega(f).
	\end{align*}for any smooth $v$. Then\begin{align*}
	g.0'=g.0+f\circ g-f
	\end{align*}for any $g\in\operatorname{Aut}_0(X)$, where $0'$ (resp. $0$) denotes the zero potential in $\mathcal{H}(X,\omega')$ (resp. $\mathcal{H}(X,\omega)$), with the group action normalized by $\operatorname{E}_{\omega'}=0$  (resp. $\operatorname{E}_{\omega}=0$). So we have
	\begin{small}
		\begin{align*}
	\Psi'(x,\tau)&=\Phi'\circ H_\xi(x,\tau)+(\exp(\log|\tau|\xi).0')(x)\\&=\Phi'\circ H_\xi(x,\tau)+(\exp(\log|\tau|\xi).0)(x)+(f\circ \exp(\log|\tau|\xi))(x)-f(x)\\&=\Phi\circ H_\xi(x,\tau)-f\circ \operatorname{pr}_1\circ H_\xi(x,\tau)+(\exp(\log|\tau|\xi).0)(x)+(f\circ \exp(\log|\tau|\xi))(x)-f(x)\\&=\Psi(x,\tau)-f(x).
	\end{align*}
	\end{small}Thus
	\begin{align*}
		\Omega_\xi'-\Omega_\xi&=\begin{cases}
			dd^c((\chi-1)\Psi'\circ \mu_\xi^{-1})-dd^c((\chi-1)\Psi\circ \mu_\xi^{-1})=dd^c((1-\chi)f\circ \mu_\xi^{-1}),\ \text{on}\ \mathcal{X}_\xi,\\
			\operatorname{pr}_1^*(\omega'-\omega)+dd^c(\chi(\Psi'-\Psi))=dd^c((1-\chi) f),\ \text{on}\ (\overline{\mathcal{X}}_\xi)_{\mathbb{P}^1\backslash\{0\}}=X\times(\mathbb{P}^1\backslash\{0\}),
		\end{cases}
	\end{align*}i.e. they differ by $dd^c((1-\chi)f)$ for the globally defined smooth function $(1-\chi)f$.
	
	Finally, for different $S\times\mathbb{S}^1$-invariant forms $\Omega,\Omega'\in \mathcal{A}$, there exists smooth $S\times\mathbb{S}^1$-invariant function $F$ on $\overline{\mathcal{X}}$ such that $\Omega'=\Omega+dd^cF$. Then\begin{align*}
		\operatorname{pr}_1^*\omega+dd^c\Phi'=\mu^*\Omega'=(\Omega')|_{\overline{\mathcal{X}}\backslash\mathcal{X}_0}=\mu^*\Omega+\mu^*dd^cF=\operatorname{pr}_1^*\omega+dd^c\Phi+dd^cF\circ \mu.
	\end{align*}So we can choose $\Phi'=\Phi+F\circ \mu$ and thus\begin{align*}
		\Psi'=\Psi+F\circ\mu\circ H_\xi(x,\tau).
	\end{align*}At this time\begin{align*}
		\Omega_\xi'-\Omega_\xi&=\begin{cases}
			\Omega'-\Omega+dd^c((\chi-1)F\circ\mu\circ H_\xi\circ \mu_\xi^{-1})\ \text{on}\ \mathcal{X}_\xi,\\
			dd^c(\chi (F\circ\mu\circ H_\xi)),\ \text{on}\ (\overline{\mathcal{X}}_\xi)_{\mathbb{P}^1\backslash\{0\}}=X\times(\mathbb{P}^1\backslash\{0\}).
		\end{cases}
	\end{align*}Note that $\mu_\xi(x,\tau)=\mu(\exp(\log|\tau|\xi)(x),\tau)=(\mu\circ H_\xi)(x,\tau)$, so on $\mathcal{X}_\xi$\begin{align*}
		\Omega'-\Omega+dd^c((\chi-1)F\circ\mu\circ H_\xi(x,\tau)\circ \mu_\xi^{-1})=dd^cF+dd^c((\chi-1)F)=dd^c(\chi F).
	\end{align*}Thus $\Omega_\xi'-\Omega_\xi=dd^c(\chi F)$.
\end{proof}
\begin{definition}
	For any $T$-equivariant compactified cohomological test configuration $(\overline{\mathcal{X}},\mathcal{A})$ for $(X,\alpha)$ and $\xi\in N_\mathbb{Q}$ with $d\xi\in N_\mathbb{Z}$. Let $\overline{\mathcal{X}}^d$ be the normalization of the base change $\overline{\mathcal{X}}^{\prime d}$ of $\mathcal{X}$ over $z\to z^d$, i.e.
	\begin{equation}\label{dbasechange}
	\begin{tikzcd}
		\overline{\mathcal{X}} \arrow[d, "\pi"']
		& \overline{\mathcal{X}}^{\prime d} \arrow[l, "g_d"'] \arrow[d]
		& \overline{\mathcal{X}}^d \arrow[l, "\rho"'] \arrow[dl] \\
		\mathbb{P}^1
		& \mathbb{P}^1 \arrow[l, "z^d\leftarrow z"]
		&
	\end{tikzcd}
	\end{equation}We define\begin{align*}
		\mathbf{J}(\overline{\mathcal{X}}_\xi,\mathcal{A}_\xi):=\frac{1}{d}\mathbf{J}\left(
		(\overline{\mathcal{X}}^d)_{d\xi},
		\left(\rho^*g_d^*\mathcal{A}\right)_{d\xi}
		\right),
	\end{align*}where $(\overline{\mathcal{X}}^d)_{d\xi}$ and $\left(\rho^*g_d^*\mathcal{L}\right)_{d\xi}$ are defined as above.
\end{definition}
\begin{lemma}\label{Sinvariantcompatibleray}
	For any relatively K\"ahler $G$-equivariant cohomological test configuration $(\overline{\mathcal{X}},\mathcal{A})$ for $(X,\alpha)$, then\\ 
	(i) There exists a smooth $K$-invariant ray $\varphi(t)\subset \mathcal{H}(X,\omega)$ which is $\mathcal{C}^\infty$-compatible with $(\overline{\mathcal{X}},\mathcal{A})$ (see \cite[Definition 3.4]{sjostrom2020IMRN}). Here $K$-invariant means $g^*(\omega+dd^c\varphi(t))=\omega+dd^c\varphi(t)$ for all $g\in K$;\\
	(ii) If $\overline{\mathcal{X}}$ is smooth, dominating and $\omega$ is $K$-invariant, then we can further assume that $\varphi(t)$ is $\omega$-subgeodesic ray.
\end{lemma}
\begin{proof}
	(i) Take a smooth $K\times \mathbb{S}^1$-invariant representative $\Omega$ of $\mathcal{A}$ such that there exists $c>0$ such that $\Omega+c\pi^*\omega_{\operatorname{FS}}$ is K\"ahler, where $\omega_{\operatorname{FS}}$ is the Fubini-Study form on $\mathbb{P}^1$. Note that by Definition \ref{cohomologicaltestconfiguration} (iii), after taking averge, we know that there is a smooth $K\times \mathbb{S}^1$-invariant $\Phi$ on $X\times(\mathbb{P}^1\backslash\{0\})$ such that $\mu^*\Omega=\operatorname{pr}_1^*\omega+dd^c\Phi$. 
	
	Set $\varphi(t):=\Phi(\cdot,e^{-t})$, then $\varphi(t)\subset \mathcal{H}(X,\omega)\cap\operatorname{E}_\omega^{-1}(0)$ and \begin{align*}
		g^*(\omega+dd^c\varphi(t))=g^*\mu_{e^{-t}}^*\Omega=\mu_{e^{-t}}^*g^*\Omega=\omega+dd^c\varphi(t)
	\end{align*}for any $g\in K$, where $\mu_{e^{-t}}=\mu\circ (X\to X\times\{e^{-t}\})$. Furthermore, since $\Omega+c\pi^*\omega_{\operatorname{FS}}$ is K\"ahler, we know $\omega+dd^c\varphi(t)=\mu_{e^{-t}}^*\Omega=\mu_{e^{-t}}^*(\Omega+c\pi^*\omega_{\operatorname{FS}})$ is also K\"ahler. Finally, $\varphi(t)$ is $\mathcal{C}^\infty$-compatible with $(\overline{\mathcal{X}},\mathcal{A})$, since it is precisely a model example described in \cite[Example 3.5]{sjostrom2020IMRN}.
	
	(ii) Note that when $\omega$ is $K$-invariant, the $K$-invariance of $\varphi_t$ in the sense of (i) is equivalent to $dd^c(\varphi_t\circ k)=dd^c\varphi_t$ for every $k\in K$. The proof is then completed by taking the $K\times\mathbb{S}^1$-average of the subgeodesic ray constructed in \cite[Lemma 4.4]{sjostrom2018k}. 
\end{proof}
\begin{remark}
	The Lemma still holds when $(\overline{\mathcal{X}},\mathcal{A})$ is the smooth dominating resolution of a normal relatively K\"ahler test configuration, by the same argument as in \cite[Theorem 3.10]{sjostrom2020IMRN}, since the loss of positivity under pullback occurs only along the central fiber.
\end{remark}
\begin{theorem}\label{twistedJslope}
	Suppose that $(\overline{\mathcal{X}},\mathcal{A})$ is a relatively K\"ahler $T$-equivariant cohomological test configuration for $(X,\alpha)$, and fix an $S$-invariant K\"ahler form $\omega\in\alpha$. Let $\xi\in N_{\mathbb{Q}}\subset\operatorname{Lie}(T)$ and $\varphi_t\subset \mathcal{H}(X,\omega)$ a smooth ray that is $\mathcal{C}^\infty$-compatible with $(\overline{\mathcal{X}},\mathcal{A})$. Then for any smooth ray $(\varphi_t^\xi)_{t\geq 0}$ such that
	\begin{align*}
		\omega+dd^c\varphi_t^\xi=\exp(-t\xi)^*(\omega+dd^c\varphi_t).
	\end{align*}
	We have
	\begin{align*}
		\lim_{t\to\infty}\frac{J_\omega(\varphi_t^\xi)}{(\alpha^n)_X t}
		=\mathbf{J}(\overline{\mathcal{X}}_\xi,\mathcal{A}_\xi).
	\end{align*}
\end{theorem}
\begin{proof}Note that $J_\omega$ is invariant under the addition of constants, so we may take $\varphi_t^\xi\in \operatorname{E}_\omega^{-1}(0)$. Take another $\mathcal{C}^\infty$-compatible ray $\varphi_t'\subset \mathcal{H}(X,\omega)$, then $|\varphi'_i(t)-\varphi_i(t)|\leq C$, which means by \cite[Lemma 5.8]{DarvasRubinstein}
\begin{align*}
		\left|J_\omega(\varphi^\xi(t))-J_\omega(\varphi'^\xi(t))\right|\leq 2\sup_X|\varphi^\xi(t)-\varphi^{\prime\xi}(t)|=2\sup_X|\varphi(t)-\varphi'(t)|\leq 2C
	\end{align*}and thus\begin{align*}
		\lim_{t\to\infty}\frac{1}{t}J_\omega(\varphi_t^\xi)=\lim_{t\to\infty}\frac{1}{t}J_\omega(\varphi_t^{\prime\xi}).
	\end{align*}This shows that the slope is independent of the choice of $\mathcal{C}^\infty$-compatible rays. So we can choose $\varphi_t$ as in Lemma \ref{Sinvariantcompatibleray} (i) (for $G=T$), given by a smooth form $\Omega$ on $\overline{\mathcal{X}}$ and a function $\Phi$ on $X\times(\mathbb{P}^1\backslash\{0\})$ such that $\mu^*\Omega=\operatorname{pr}_1^*\omega+dd^c\Phi$. Both $\Omega,\Phi$ are $S\times \mathbb{S}^1$-invariant.
	
	Let $\overline{X}^d$ as in (\ref{dbasechange}), $f:X\times\mathbb{P}^1\to X\times\mathbb{P}^1,f(x,z)=(x,z^d)$ and $\rho_d:=g_d\circ \rho$. At this time, $\rho_d^*\Omega$ is a smooth form on the normal analytic space $\overline{X}^d$. Then under the isomorphism $\mu_{d\xi}:X\times (\mathbb{P}^1\backslash\{0\})\simeq\overline{X}^d\backslash \pi^{-1}(0)$, we have\begin{align*}
		\mu_{d\xi}^*\rho_d^*\Omega=(\mu\circ f)^*\Omega=f^*(\operatorname{pr}_1^*\omega+dd^c\Phi)=\operatorname{pr}_1^*\omega+dd^c(\Phi\circ f).
	\end{align*}Now as the setting of Theorem \ref{twistcohomologicaltestconfiguration1}, on $(\overline{\mathcal{X}}^d)_{d\xi}$, we set\begin{align*}
		(\rho_d^*\Omega)_{d\xi}=\begin{cases}
			\rho_d^*\Omega+dd^c((\chi-1)\Psi\circ \mu_{d\xi}^{-1}), \ \text{on}\ \pi^{-1}(\mathbb{C}),\\
			\operatorname{pr}_1^*\omega+dd^c(\chi\Psi), \ \text{on}\ \pi^{-1}(\mathbb{P}^1\backslash\{0\})=X\times (\mathbb{P}^1\backslash\{0\}),
		\end{cases}
	\end{align*}where $\Psi:X\times\mathbb{C}^*\to \mathbb{R}$ is defined by\begin{align*}
		\Psi(x,\tau)&=\Phi\circ f\circ H_{d\xi}(x,\tau)+(\exp(\log|\tau|d\xi).0)(x)\\&=\Phi(\exp(\log|\tau|^d\xi)x,\tau^d)+(\exp(\log|\tau|d\xi).0)(x),
	\end{align*}and $H_{d\xi}:X\times \mathbb{C}^*\to X\times \mathbb{C}^*,(x,\tau)\mapsto (\exp(\log|\tau|d\xi)x,\tau)$. Thus the ray\begin{align*}
	\psi_t(x):=(\chi\Psi)(\exp(-td\xi)x,e^{-t})=\chi(e^{-t})(\Phi(\exp(-td\xi)x,e^{-t})+(\exp(-td\xi).0)(x))
	\end{align*}is $\mathcal{C}^\infty$-compatible with $((\overline{\mathcal{X}}^d)_{d\xi},[(\rho_d^*\Omega)_{d\xi}])$ since it is precisely a model example described in \cite[Example 3.5]{sjostrom2020IMRN}.

	On the other hand, for $|\tau|=e^{-t}$ small enough, $\chi(e^{-t})=1$, so we have\begin{align*}
		((\rho_d^*\Omega)_{d\xi})|_{\pi^{-1}(\tau)}&=\omega+dd^c\Psi|_\tau=\omega+dd^c(\varphi_{dt}\circ\exp(-td\xi))+dd^c(\exp(-td\xi).0)\\&=\exp(-td\xi)^*(\omega+dd^c\varphi_{dt})=\omega+dd^c\varphi_{dt}^\xi.
	\end{align*}Thus $(\varphi_{dt}^\xi)_{t\geq 0}$ differs from $(\psi_{t})_{t\geq 0}$ by an additive constant on each fiber, which does not affect its $J_\omega$-value. By Theorem \ref{TranscendentalJslope}, we have\begin{align*}
	\lim_{t\to\infty}\frac{J_\omega(\varphi_t^\xi)}{(\alpha^n)_X t}
	=\frac{1}{d}\lim_{t\to\infty}\frac{J_\omega(\varphi_{dt}^\xi)}{(\alpha^n)_X t}=\frac{1}{d}\mathbf{J}\left((\overline{\mathcal{X}}^d)_{d\xi},\left(\rho^*g_d^*\mathcal{A}\right)_{d\xi}\right)=\mathbf{J}(\overline{\mathcal{X}}_\xi,\mathcal{A}_\xi).
	\end{align*}The proof is then finished.
\end{proof}
\subsection{Proof of main theorem}
We now prove our main theorem in the transcendental case. Unlike \cite{hisamoto2020stabilitycoercivitytoricpolarizations}, in which the author works with automorphisms of the line bundle $L$, we use pullback to set up the group action directly on K\"ahler forms on $X$:\begin{align*}
	\operatorname{Aut}_0(X)_r \curvearrowright [\omega_i],\ (g,\omega_i')\mapsto g^*\omega_i',
\end{align*}
where $\operatorname{Aut}_0(X)_r$ is the reduced automorphism subgroup of $\operatorname{Aut}_0(X)$, defined by (recall Proposition \ref{Matsushima-Lichnerowicz})\begin{align*}
	\operatorname{Lie}(\operatorname{Aut}_0(X)_r)=\mathfrak{h}_r=\{Y\in \mathfrak{h}:Y(p)=0,\mbox{}^\exists p\},
\end{align*}see for example \cite{Gauduchon2010}. Under the one-to-one correspondence $u\mapsto\omega_i+dd^c u$ between normalized potentials $\mathcal{H}(X,\omega_i)\cap\operatorname{E}_i^{-1}(0)$ and K\"ahler forms in $[\omega_i]$, this induces the action
\begin{align*}
	\operatorname{Aut}_0(X)_r\curvearrowright\mathcal{H}(X,\omega_i)\cap\operatorname{E}_i^{-1}(0) \ (g,u)\mapsto g.u,
\end{align*}
where $g.u$ is uniquely determined by $\omega_i+dd^c(g.u)=g^*(\omega_i+dd^c u)$ and $\operatorname{E}_i(g.u)=0$. For each $i$ and $u_i\in \mathcal{H}(X,\omega_i)\cap\operatorname{E}_i^{-1}(0)$, we have\begin{align}\label{smoothg.u_iformula}
	g.u_i=g.0_i+u_i\circ g,
\end{align}where $g.0_i$ denotes the normalized $\omega_i$-potential of $g^*\omega_i$ and thus depends implicitly on $i$ (see \cite[Lemma 5.8]{DarvasRubinstein}). Finally, this action can be extended $d_{1,\omega_i}$-isometrically to\begin{align*}
	\operatorname{Aut}_0(X)_r\curvearrowright\mathcal{E}^1(X,\omega_i)\cap\operatorname{E}_i^{-1}(0) \ (g,u)\mapsto g.u,
\end{align*}see \cite[Lemma 5.10]{DarvasRubinstein}.
\begin{proof}[Proof of Theorem \ref{MoreTranscendentalCoercive}]
	(i) We know that $\operatorname{Lie}K=\mathfrak{k}\cap\mathfrak{h}_r$. By Proposition \ref{Matsushima-Lichnerowicz} (ii,iv), $\operatorname{Lie}K = \tilde{\mathfrak{k}}$ and then $	\operatorname{Lie}(\operatorname{Aut}_0(X)_r)=\mathfrak{h}_r=\tilde{\mathfrak{k}}\oplus J\tilde{\mathfrak{k}}=(\operatorname{Lie}K)\oplus J(\operatorname{Lie}K)$. Thus by \cite[Proposition 6.2]{DarvasRubinstein}, $K\times \mathfrak{k}\mapsto \operatorname{Aut}_0(X)_r, (k,Y)\mapsto k\exp(JY)$ is surjective.
	
	Now suppose that $k\exp(JY)=1$, then $\exp(JY)^*\omega_i=\omega_i$. For each $i$, the vector field $Y$ is Hamiltonian and Killing with respect to $\omega_i$, so $\varphi_i(t):=\exp(tJY).0$ is a constant-speed $d_{1,\omega_i}$-geodesic ray in $\mathcal{H}(X,\omega_i)$ (see \cite[(91) and (92)]{DarvasRubinstein}). Thus $\exp(tJY)^*\omega_i=\omega_i$ and then $Y\in (J\mathfrak{k})\cap\tilde{\mathfrak{k}}=0$, by Proposition \ref{Matsushima-Lichnerowicz} (i,v). This shows $K\times \mathfrak{k}\mapsto \operatorname{Aut}_0(X)_r, (k,Y)\mapsto k\exp(JY)$ is isomorphism.
	
	(ii) This is another instance of Darvas--Rubinstein's coercivity principle \cite[Theorem 3.4]{DarvasRubinstein}. We set $
	\mathcal{R}=\prod_{i=0}^m(\mathcal{H}(X,\omega_i)\cap\operatorname{E}_i^{-1}(0))^K$ and $\overline{\mathcal{R}}=(\mathcal{E}_0^1)^K:=\prod_{i=0}^m(\mathcal{E}^1(X,\omega_i)\cap\operatorname{E}_i^{-1}(0))^K,$ where $(\mathcal{H}(X,\omega_i)\cap\operatorname{E}_i^{-1}(0))^K$ (resp. $(\mathcal{E}^1(X,\omega_i)\cap\operatorname{E}_i^{-1}(0))^K$) is the space of $K$-invariant normalized smooth (resp. finite energy) potentials. Let $G=C(\operatorname{Aut}_0(X)_r)_0$. Then \ref{A1} holds. By \cite[Corollary 3.2]{He2019Calabi} and Theorem \ref{finiteenergyextension} (iii), \ref{A2} holds. As for hypothesis \ref{P1}$\sim$\ref{P7}, it remains to check \ref{P3} and \ref{P5}. Suppose now $\vec{u}$ is a minimizer of $\mathcal{M}_{\operatorname{ccscK}}$ in $\prod_{i=0}^m(\mathcal{E}^1(X,\omega_i)^K\cap\operatorname{E}_i^{-1}(0)).$ Note that $(\omega_i)$ are $K$-invariant, the minimum in $\prod_{i=0}^m(\mathcal{E}^1(X,\omega_i)^K\cap\operatorname{E}_i^{-1}(0))$ of $\mathcal{M}_{\operatorname{ccscK}}$ equals to that in $\prod_{i=0}^m(\mathcal{E}^1(X,\omega_i)\cap\operatorname{E}_i^{-1}(0))$. So $\vec{u}$ is also a minimizer in $\mathcal{E}_0^1$. By Theorem \ref{Regularity}, we have $\vec{u}\in \mathcal{R}$ and \ref{P3} is proven. 
	
	As for \ref{P5}, let $\vec{u}$ be a minimizer of $\mathcal{M}_{\operatorname{ccscK}}$ in $\overline{\mathcal{R}}$, then $\vec{u}$ is a tuple of $K$-invariant coupled cscK potential  by above. By Theorem \ref{Regularity} and Corollary \ref{coupledMatsushimaDecomposition}, there exists $g=k\exp(JY)\in \operatorname{Aut}_0(X)$ with $k\in \operatorname{Isom}_0(X,(\omega_i))$ and $Y\in \tilde{\mathfrak{k}}$ such that $\omega_i+dd^cu_i = g^*\omega_i = \exp(JY)^*\omega_i$. We set $h=\exp(JY)$.
	
	Now consider\begin{align*}
		K'=\{g\in \operatorname{Aut}_0(X)_r:g^*(\omega_i+dd^cu_i)=\omega_i+dd^cu_i,\mbox{}^\forall i\},
	\end{align*}then $K'$ is compact. Note that $\vec{u}\in \prod_{i=0}^m(\mathcal{H}(X,\omega_i)\cap\operatorname{E}_i^{-1}(0))^K$ means  $r.\vec{u}=\vec{u}$ for any $r\in K$. Thus $K'\supset K$ and then $K'=K$. Since $\vec{u}=h.\vec{0}$, we have $h.K.h^{-1}=K'=K$ i.e. $h\in N_{\operatorname{Aut}_0(X)_r}(K)=N_{K^\mathbb{C}}(K)$. By \cite[Proposition B.1]{Li2022Invent}, $h=ck$ with $c$ locating in $T=C(\operatorname{Aut}_0(X)_r)_0$ and $k\in K$. This means $\vec{u}=c.\vec{0}$ which shows \ref{P5}. (ii) is then proved by Theorem \ref{coercivityprinciple} and \cite[Proposition 5.5]{DarvasRubinstein}.
%
\end{proof}

\begin{corollary}\label{ReducedAutRedCoercive}
	Suppose that $(X,(\omega_i)_{i=0}^m)$ is a compact K\"ahler manifold with a tuple of coupled cscK metrics. Then the following hold.\\
	(i) The reduced automorphism group $\operatorname{Aut}_0(X)_r$ is reductive, and\begin{align*}
		\operatorname{Aut}_0(X)_r=K^\mathbb{C}
	\end{align*}where $K=\{g\in \operatorname{Aut}_0(X)_r : g^*\omega_i=\omega_i\}_0$.\\
	(ii) The reduced coupled K-energy is $\operatorname{Aut}_0(X)_r$-coercive. In other words, there exist $C>0$ and $D>0$ such that\begin{align*}
		\mathcal{M}_{\operatorname{red}}(v)\geq C\inf_{g\in T}\left\{d_{1,\omega_0}(0,g.v)\right\}-D
	\end{align*}for any $K$-invariant potentials $v\in(\mathcal{H}(X,\omega_0)\cap\operatorname{E}_0^{-1}(0))^K$, where $T=C(\operatorname{Aut}_0(X)_r)_0$.
	\end{corollary}
\begin{proof}
	The proof is same as Theorem \ref{ReducedAutJCoercive} except that we need to verify the $K$-invariant version of Corollary \ref{reducedminimizer}. It is sufficient to show that for any $v_0\in (\mathcal{E}^1(X,\omega)\cap\operatorname{E}_{0}^{-1})^{K}$, there exists $\vec{v}=(v_k)_{k=0}^m$ such that $v_k\in \mathcal{E}^1(X,\omega_0)\cap\operatorname{E}_0^{-1}(0)$ satisfy\begin{align}\label{Kreducedminimizer1}
		\frac{(\omega_k+dd^cv_k)^n}{V_k}=\frac{(\omega_0+dd^cv_0)^n}{V_0},
	\end{align}and $\vec{v}\in (\mathcal{E}_0^1)^K$.

	We define $\vec{v}$ by (\ref{Kreducedminimizer1}). By taking average, we claim that there exists a sequence $v_0^j\in (\mathcal{H}(X,\omega)\cap\operatorname{E}_{0}^{-1})^{K}$ that converges to $v_0$ in $d_{1,\omega_0}$. Let $v_k^{j}\in \mathcal{H}(X,\omega_0)\cap\operatorname{E}_0^{-1}(0)$ satisfy\begin{align*}
		\frac{(\omega_k+dd^cv_k^{j})^n}{V_k}=\frac{(\omega_0+dd^cv_0^j)^n}{V_0}.
	\end{align*}By Lemma \ref{StrongTopo4}, Theorem \ref{StrongTopo2} and Lemma \ref{StrongTopo6}, we know that $d_{1,\omega_k}(v_k^j,v_k)\to 0,j\to\infty$. Now for any $g\in K$, we have\begin{align*}
		g^*\frac{(\omega_k+dd^cv_k^{j})^n}{V_k}=g^*\frac{(\omega_0+dd^cv_0^j)^n}{V_0}=\frac{(\omega_0+dd^cv_0^j)^n}{V_0}=\frac{(\omega_k+dd^cv_k^{j})^n}{V_k}.
	\end{align*}Thus $g.v^j_k=v^j_k$. By \ref{P4}, we get\begin{align*}
		d_{1,\omega_k}(g.v_k,v_k)\leq d_{1,\omega_k}(g.v_k,g.v_k^j)+d_{1,\omega_k}(g.v_k^j,v_k^j)+d_{1,\omega_k}(v_k^j,v_k)=2d_{1,\omega_k}(v_k^j,v_k),
	\end{align*}so $g.v_k=v_k$. Thus we get $\vec{v}=(v_k)_{k=0}^m\in (\mathcal{E}_0^1)^K$ and $	\mathcal{M}_{\operatorname{red}}(v_0)=\mathcal{M}_{\operatorname{ccscK}}(\vec{v})$.
\end{proof}
\begin{lemma}[\hspace*{-0.6ex}\text{\cite[(152)]{Li2022Invent}}]
	Let $T$ be an algebraic torus in $\operatorname{Aut}_0(X)$ and $S$ be its maximal compact torus. Then there exists $C>0$ such that for any $i\in \{0,\cdots,m\}$, $u\in \mathcal{E}^1(X,\omega_i)\cap\operatorname{E}_i^{-1}(0)$ and $\xi,\eta\in \operatorname{Lie}S\subset \mathfrak{h}$, we have\begin{align}\label{Li2022Invent(152)formula}
		|J_i(\exp(J\xi).u)-J_i(\exp(J\eta).u)|\leq 2||\xi-\eta||+C,
	\end{align}where $||*||$ is a norm on $\operatorname{Lie}S$.
\end{lemma}
\begin{proof}
	By \cite[Proposition 2.7]{GZ05}, there exists $C>0$ such that\begin{align*}
		J_i(u)=\int_Xu\omega_i^n\leq \sup_Xu\leq \int_Xu\omega_i^n+C=J_i(u)+C
	\end{align*}for any $u\in \mathcal{E}^1(X,\omega_i)\cap\operatorname{E}_i^{-1}(0)$. Suppose first that $u$ is smooth, then we have\begin{align*}
		J_i(g.u)\leq \sup_X(g.u)\overset{\text{(\ref{smoothg.u_iformula})}}{=}\sup_X(g.0_i+u\circ g)\leq \sup_X(g.0_i)+\sup_Xu\leq J_i(g.0_i)+J_i(u)+2C.
	\end{align*}Similarly we have $J_i(u)\leq J_i(g^{-1}.0_i)+J_i(g.u)+2C$. Take $v$ be a $S$-invariant K\"ahler potential in $\mathcal{H}(X,\omega_i)\cap\operatorname{E}_i^{-1}(0)$, then by \cite[Proposition 5.5]{DarvasRubinstein} all the above means\begin{align*}
		|J_i(g.u)-J_i(u)|&\leq J_i(g.0_i)+J_i(g^{-1}.0_i)+2C \leq 2d_{1,\omega_i}(0_i,g.0_i)+2C\\ &\leq2(d_{1,\omega_i}(v,g.v)+d_{1,\omega_i}(0_i,v)+d_{1,\omega_i}(g.0_i,g.v))+2C=2d_{1,\omega_i}(v,g.v)+2C'.
	\end{align*}
	
	Now let $g=\exp(J\xi)$ and $g'=\exp(J\eta)$ in above, we have\begin{align*}
		|J_i(\exp(J\xi).u)-J_i(\exp(J\eta).u)|\leq 2d_{1,\omega_i}(\exp(J(\xi-\eta)).v,v)+2C.
	\end{align*}Since $\xi,\eta$ and $\zeta=\xi-\eta$ are Hamiltonian and Killing with respect to $\omega_{i,v}=\omega_i+dd^cv$,
	we know that $\exp(tJ(\zeta)).v$ is a $d_{1,\omega_i}$-geodesic ray (see \cite[(91) and (92)]{DarvasRubinstein}). Furthermore, take $v(t)=\exp(tJ(\zeta)).v$ and $f:4\pi\iota_{\zeta}\omega_{i,v}=df$, normalized by $\int_Xf\omega_{i,v}^n=0$, then  $\dot{v}(s)=f\circ\exp(sJ(\zeta))$ and\begin{align*}
		d_{1,\omega_i}(\exp(J(\xi-\eta)).v,v)&=\int_X\left|\dot{v}(0)\right|(\omega_i+dd^cv)^n=\int_X|f|(\omega_i+dd^cv)^n
	\end{align*}by \cite[Theorem 3.5]{Darvas2}. Thus we complete the proof by taking $\|Y\|:=\int_X|h_Y|\omega_{i,v}^n$, where $h_Y$ is the unique Hamiltonian function satisfying $4\pi\iota_Y\omega_{i,v}=dh_Y$ and $\int_X h_Y\omega_{i,v}^n=0$.
\end{proof}
\begin{theorem}\label{coupledtwistedJslope}Let $T$ be an algebraic torus in $\operatorname{Aut}_0(X)$, $N_{\mathbb{K}}(T):=T\otimes_{\mathbb{Z}}\mathbb{K},\mathbb{K}\in\{\mathbb{Q},\mathbb{R}\}$ and $S$ be its maximal compact torus. Let $(\varphi_i(t))\subset \prod_{i=0}^{m}\mathcal{H}(X,\omega_i)\cap\operatorname{E}_i^{-1}(0)$ be a tuple of $S$-invariant smooth rays. Suppose that\begin{align*}
		\lim_{t\to\infty}\frac{J_i(\exp(t\xi).\varphi_i(t))}{t}=J_i^{\operatorname{NA}}(\varphi_i^{\xi})
	\end{align*}exists for any $i$ and $\xi\in N_{\mathbb{Q}}(T)\subset J\operatorname{Lie}S\subset \mathfrak{h}$, then\begin{align*}
		\lim_{t\to\infty}\frac{1}{t}\inf_{g\in T}\left\{\sum_{i=0}^{m}J_i(g.\varphi_i(t))\right\}=\inf_{\xi\in N_{\mathbb{Q}}(T)}\left\{\sum_{i=0}^{m}J_i^{\operatorname{NA}}(\varphi_i^{\xi})\right\}.
	\end{align*}
\end{theorem}
\begin{proof}
	The proof is based on and generalizes the argument in \cite[Proof of Theorem 3.14]{Li2022Invent}. By polar decomposition, $T=N_\mathbb{R}(T)\cdot(\mathbb{S}^1)^r$ for $r=\operatorname{dim}_{\mathbb{C}}T$. For any $\xi\in N_{\mathbb{Q}}(T)\subset \mathfrak{h}$, we have
		\begin{align*}
			\lim_{t\to\infty}\frac{1}{t}\inf_{g\in T}\left\{\sum_{i=0}^mJ_{i}(g.\varphi_i(t))\right\}\leq \lim_{t\to\infty}\frac{1}{t}\left(\sum_{i=0}^{m}J_{i}(\exp(t\xi).\varphi_i(t))\right)=\sum_{i=0}^{m}J_i^{\operatorname{NA}}(\varphi_i^{\xi}).
		\end{align*}So we get the `$\leq$'-direction.
		
		For another direction, since $\varphi_i(s)$ are $S$-invariant, for any $\xi\in N_{\mathbb{R}}(T)$, $t\mapsto\exp(t\xi).\varphi_i(s)$ is smooth $d_{1,\omega_i}$-geodesic in $\mathcal{H}(X,\omega_i)$ (see \cite[(91) and (92)]{DarvasRubinstein}). Thus the function $N_{\mathbb{R}}(T)\mapsto\mathbb{R},\ \xi\mapsto d_1(0,\exp(\xi).\varphi_i(s))$ is proper. By \cite[Proposition 5.5]{DarvasRubinstein}, $\xi\mapsto J_{i}(\exp(\xi).\varphi_i(s))$ is also proper (see also \cite[Lemma 2.8]{hisamoto2020stabilitycoercivitytoricpolarizations} and \cite[Lemma 2.15]{Li2022Invent}). Thus there exists $\eta_s\in N_{\mathbb{R}}(T)$ such that\begin{align*}
			\inf_{g\in T}\left\{\sum_{i=0}^mJ_{i}(g.\varphi_i(s))\right\}=\sum_{i=0}^mJ_{i}(\exp(\eta_{s}).\varphi_i(s)).
		\end{align*}\indent On the other hand, using \cite[Proposition 5.5]{DarvasRubinstein} we have
		\begin{align*}
			\sum_{i=0}^md_{1,\omega_i}(0,\exp(\eta_{s}).\varphi_i(0))\leq &\  \sum_{i=0}^m(d_{1,\omega_i}(0,\exp(\eta_{s}).\varphi_i(s))+d_{1,\omega_i}(\exp(\eta_{s}).\varphi_i(s)),
			\exp(\eta_{s}).0)\\& \qquad  +  d_{1,\omega_i}(\exp(\eta_{s}).0,\exp(\eta_{s}).\varphi_i(0)))\\
			=&\  \sum_{i=0}^m(d_{1,\omega_i}(0,\exp(\eta_{s}).\varphi_i(s))+d_{1,\omega_i}(\varphi_i(s),0) +  d_{1,\omega_i}(0,\varphi_i(0)))\\
			 \leq&\  C\sum_{i=0}^{m}(1+J_{i}(\exp(\eta_{s}).\varphi_i(s))+J_{i}(\varphi_i(s)))\\ \leq&\ C\sum_{i=0}^{m}(1+J_{i}(\varphi_i(s)))\leq C\sum_{i=0}^{m}(sJ_i^{\operatorname{NA}}(\varphi_i)+1).
		\end{align*}This means $\frac{\|\eta_s\|}{s}\leq C$. Let $\xi_s=\eta_s/s$. Choose $\mu_1,\cdots,\mu_N\in N_{\mathbb{Q}}(T)$ such that for any $s$, there exists $j$ such that $\|\mu_{j}-\xi_s\|\leq \varepsilon$. Then by (\ref{Li2022Invent(152)formula}) we have
		\begin{align*}
				\lim_{s\to\infty}\frac{1}{s}\inf_{g\in T}\left\{\sum_{i=0}^mJ_{i}(g.\varphi_i(s))\right\}&=	\lim_{s\to\infty}\frac{1}{s}\sum_{i=0}^mJ_{i}(\exp(s\xi_{s}).\varphi_i(s))\\ &\geq	\lim_{s\to\infty}\frac{1}{s}\left(\min_{j}\left\{\sum_{i=0}^mJ_{i}(\exp(s\mu_j).\varphi_i(s))\right\}-C\right)-C\varepsilon\\&=\min_j\left\{\sum_{i=0}^{m}J_i^{\operatorname{NA}}(\varphi_i^{\mu_j})\right\}-C\varepsilon\geq \inf_{\xi\in N_{\mathbb{Q}}(T)}\left\{\sum_{i=0}^{m}J_i^{\operatorname{NA}}(\varphi_i^{\xi})\right\}-C\varepsilon.
		\end{align*}The proof is then finished.
\end{proof}
\begin{corollary}[\hspace*{-0.6ex}\text{\cite[(8)]{fujita2024coupleddingstabilityyautiandonaldson}}]\label{TranscendentalFujitaHashimoto(8)}
	Suppose that $(X,(\omega_i)_{i=0}^m)$ is a compact K\"ahler manifold with a tuple of coupled cscK metrics. Let $T=C(\operatorname{Aut}_0(X)_r)_0$, $N=\operatorname{Hom}(\mathbb{C}^*,T)$, $N_{\mathbb{K}}=T\otimes_{\mathbb{Z}}\mathbb{K},\ \mathbb{K}\in \{\mathbb{Q},\mathbb{R}\}$ and $(\overline{\mathcal{X}}_i,\mathcal{A}_i)$ be relatively K\"ahler cohomological $T$-equivariant test configurations for $(X,\alpha_i)$ respectively. Then for any smooth ray $\varphi_i(t)\subset\mathcal{H}(X,\omega_i)$ that is $\mathcal{C}^\infty$-compatible with $(\overline{\mathcal{X}}_i,\mathcal{A}_i)$, we have
	\begin{align*}
		\lim_{t\to\infty}\frac{1}{t}\inf_{g\in T}\left\{\sum_{i=0}^mJ_{i}(g^*(\omega_{i,\varphi_i(t)}))\right\}=\inf_{\xi\in N_{\mathbb{Q}}}\left\{\sum_{i=0}^{m}\mathbf{J}_{i}(\overline{\mathcal{X}}_{i,\xi},\mathcal{A}_{i,\xi})\right\}.
	\end{align*}Here the $J$-functional $J_i$ descends to $\mathcal{H}(X,\omega_i)$, since it is invariant under the addition of constants to the potential.
\end{corollary}
\begin{proof}
	Since $(\omega_i)_{i=0}^m$ is a tuple of coupled cscK metrics, $\omega_i$ are all $S$-invariant. Then same as the proof of Theorem \ref{twistedJslope}, we can choose $\varphi_i(t)$ to be $S$-invariant, as in Lemma \ref{Sinvariantcompatibleray}, without changing the asymptotic slopes of the left hand side. By Theorem \ref{twistedJslope},\begin{align*}
		\lim_{t\to\infty}\frac{J_i(\exp(-t\xi)^*\omega_{i,\varphi_i(t)})}{t}
	\end{align*}exists and equals to $\mathbf{J}_{i}(\overline{\mathcal{X}}_{i,\xi},\mathcal{A}_{i,\xi})$ for any $i$ and $\xi\in N_{\mathbb{Q}}(T)\subset J\operatorname{Lie}S\subset \mathfrak{h}$. The proof is then finished by Theorem \ref{coupledtwistedJslope}.
\end{proof}
\begin{proof}[Proof of Theorem \ref{TranscendentalUniformStability}]
	Take $G=\operatorname{Aut}_0(X)_r$ and $K,T,S$ as in Theorem \ref{MoreTranscendentalCoercive} and Corollary \ref{TranscendentalFujitaHashimoto(8)}. By Theorem \ref{finiteenergyextension} (vi), for any subgeodesic ray $\varphi_i(t)\subset \mathcal{H}(X,\omega_i)$ that is $\mathcal{C}^\infty$-compatible with $(\overline{\mathcal{X}}_i,\mathcal{A}_i)$, we have\begin{equation*}
		\begin{aligned}
			\lim_{t\to\infty}\frac{\mathcal{M}_{\operatorname{ccscK}}(\vec{\varphi}(t))}{t}&=\operatorname{M}^{\operatorname{NA}}(\overline{\mathcal{X}}_0, \mathcal{A}_0)+\frac{S}{V_0(n+1)!}(\mathcal{A}_0^{n+1})\\ &\quad -\sum_{i=1}^m\frac{1}{V_i(n+1)!}(\mathcal{A}_{i}^{n+1})+\frac{1}{V_0n!}\sum_{i=1}^m(\mathcal{A}_i\cdot\mathcal{A}_0^n)\leq 	\operatorname{DF}_c((\overline{\mathcal{X}}_i,\mathcal{A}_i)_{i=0}^m).
		\end{aligned}
	\end{equation*}By Lemma \ref{Sinvariantcompatibleray} (ii), we can take $\varphi_i(t)$ to be $K$-invariant, i.e. $k^*(\omega_i+dd^c\varphi_i(t))=\omega_i+dd^c\varphi_i(t)$ for all $k\in K$. So by Theorem \ref{MoreTranscendentalCoercive}, we have\begin{align*}
		\operatorname{DF}_c((\overline{\mathcal{X}}_i,\mathcal{A}_i)_{i=0}^m)\geq \lim_{t\to\infty}\frac{1}{t}\inf_{g\in T}\left\{\sum_{i=0}^mJ_{i}(g^*(\omega_{i,\varphi_i(t)}))\right\}.
	\end{align*}The proof follows from Corollary \ref{TranscendentalFujitaHashimoto(8)}.
\end{proof}
\subsection{Algebraic case}
	Let us discuss the results in the algebraic setting. In this section, we denote by $\mathcal{H}(L_i)$ the space of smooth Hermitian metrics with positive curvature on the ample line bundle $L_i$. We represent a metric by its local weight $\phi$, suppressing its dependence on the choice of local trivialization. The curvature form $dd^c\phi$ is independent of this choice. Similarly, $\mathcal{E}^1(L_i)$ denotes the space of singular Hermitian metrics with semipositive curvature and finite Monge-Amp\`ere energy.
	
	Fixing a reference metric $\phi_i\in\mathcal{H}(L_i)$ with $\omega_i=dd^c\phi_i$, we naturally identify $\mathcal{H}(L_i)$ with $\mathcal{H}(X,\omega_i)$ via $\psi\mapsto\psi-\phi_i$. The same correspondence identifies $\mathcal{E}^1(L_i)$ with $\mathcal{E}^1(X,\omega_i)$. The coupled K-energy and $J_{\omega_i}$ can therefore be regarded as a functional on $\prod_{i=0}^{m}\mathcal{H}(L_i)$ and then  $\prod_{i=0}^{m}\mathcal{E}^1(L_i)$; we denote them by $\mathcal{M}_{\operatorname{ccscK}}$ and $J_{\phi_i}$ respectively.
	
	Now, arguing as in the proofs of Theorems \ref{MoreTranscendentalCoercive} and \ref{TranscendentalUniformStability}, we have:
	\begin{theorem}\label{MoreCoercive}
		Suppose that $(X,(L_i)_{i=0}^m)$ is a compact K\"ahler manifold with a tuple ample line bundles on it. If $\omega_i=dd^c\phi_i,i=0,\cdots,m$ is a tuple of coupled cscK metrics, then\\
		(i) The group $\operatorname{Aut}_0(X,(L_i)_{i=0}^m)$ defined by\begin{align*}
			\operatorname{Aut}_0(X,(L_i)_{i=0}^m):=\{(g,(g_i)_{i=0}^m):g_i\in \operatorname{Aut}(X,L_i),\ \text{every\ }g_i \ \text{covers the same}\ g\in\operatorname{Aut}(X)\}_0
		\end{align*}is reductive. Moreover, $\operatorname{Aut}_0(X,(L_i)_{i=0}^m)=K^{\mathbb{C}}$ where\begin{align*}
			K:=\{(g,(g_i)_{i=0}^m)\in \operatorname{Aut}_0(X,(L_i)_{i=0}^m):g_i^*\phi_i=\phi_i\}_0.
		\end{align*}
		(ii) Fix a tuple reference metric $\vec{\phi}$ whose curvature is a tuple coupled cscK metrics, then the coupled K-energy is $\operatorname{Aut}_0(X,(L_i)_{i=0}^m)$-coercive. In other words, there exist $C>0$ and $D>0$ such that\begin{align}\label{MoreCoerciveformula}
			\mathcal{M}_{\operatorname{ccscK}}(\vec{\psi})\geq C\inf_{(g,g_0,\cdots,g_m)\in T}\left\{\sum_{i=0}^mJ_{\phi_i}(g_i^*\psi_i)\right\}-D
		\end{align}for any $K$-invariant metrics $\vec{\psi}\in \prod_{i=0}^m\mathcal{H}(L_i)^K$, where $T=C(\operatorname{Aut}_0(X,(L_i)_{i=0}^m))_0$.
	\end{theorem}
	\begin{theorem}\label{UniformStability}
		For any $(X,(L_i)_{i=0}^m)$ a compact K\"ahler manifold with a tuple ample line bundles on it. If there is a tuple of coupled cscK metrics, then $(X,(L_i)_{i=0}^m)$ is coupled $\operatorname{Aut}_0(X,(L_i)_{i=0}^m)$-uniformly K-stable. In other words, for any tuple of ample algebraic $\operatorname{Aut}_0(X,(L_i)_{i=0}^m)$-equivariant test configurations $(\mathcal{X}_i,\mathcal{L}_i)_{i=0}^m$ of $(X,L_i)$, we have\begin{align*}
			\operatorname{DF}_c((\mathcal{X}_i,\mathcal{L}_i)_{i=0}^m)\geq C\inf_{\xi\in N_{\mathbb{Q}}}\left\{\sum_{i=0}^{m}\mathbf{J}_{i}(\mathcal{X}_{i,\xi},\mathcal{L}_{i,\xi})\right\}
		\end{align*}for some $C>0$.
	\end{theorem}
\color{black}
\bibliographystyle{spmpsci.bst}
\bibliography{references}

\begin{thebibliography}{10}
\providecommand{\url}[1]{{#1}}
\providecommand{\urlprefix}{URL }
\expandafter\ifx\csname urlstyle\endcsname\relax
  \providecommand{\doi}[1]{DOI~\discretionary{}{}{}#1}\else
  \providecommand{\doi}{DOI~\discretionary{}{}{}\begingroup
  \urlstyle{rm}\Url}\fi

\bibitem{Agranovich1994}
Agranovich, M.S.: Elliptic operators on closed manifolds.
\newblock In: Y.V. Egorov, M.A. Shubin (eds.) Partial Differential Equations
  VI: Elliptic and Parabolic Operators, pp. 1--130. Springer Berlin Heidelberg,
  Berlin, Heidelberg (1994)

\bibitem{AJL2023GT}
Apostolov, V., Jubert, S., Lahdili, A.: Weighted {K}-stability and coercivity
  with applications to extremal {K}\"ahler and {S}asaki metrics.
\newblock Geom. Topol. \textbf{27}(8), 3229--3302 (2023)

\bibitem{BedfordTaylor76}
Bedford, E., Taylor, B.A.: The {D}irichlet problem for a complex
  {M}onge-{A}mp{\`e}re equation.
\newblock Invent. Math. \textbf{37}, 1--44 (1976)

\bibitem{BedfordTaylor82}
Bedford, E., Taylor, B.A.: A new capacity for plurisubharmonic functions.
\newblock Acta Math. \textbf{149}, 1--40 (1982)

\bibitem{BB17}
Berman, R.J., Berndtsson, B.: Convexity of the {$K$}-energy on the space of
  {K}\"ahler metrics and uniqueness of extremal metrics.
\newblock J. Amer. Math. Soc. \textbf{30}(4), 1165--1196 (2017)

\bibitem{BBEGZ19}
Berman, R.J., Boucksom, S., Eyssidieux, P., Guedj, V., Zeriahi, A.:
  K\"ahler-{E}instein metrics and the {K}\"ahler-{R}icci flow on log {F}ano
  varieties.
\newblock J. Reine Angew. Math. \textbf{751}, 27--89 (2019)

\bibitem{BBGZ}
Berman, R.J., Boucksom, S., Guedj, V., Zeriahi, A.: A variational approach to
  complex {M}onge-{A}mp\`ere equations.
\newblock Publ. Math. Inst. Hautes \'Etudes Sci. \textbf{117}, 179--245 (2013)

\bibitem{BDL2017GT}
Berman, R.J., Darvas, T., Lu, C.H.: Convexity of the extended {K}-energy and
  the large time behavior of the weak {C}alabi flow.
\newblock Geom. Topol. \textbf{21}(5), 2945--2988 (2017)

\bibitem{BDL2020ENS}
Berman, R.J., Darvas, T., Lu, C.H.: Regularity of weak minimizers of the
  {$K$}-energy and applications to properness and {$K$}-stability.
\newblock Ann. Sci. \'Ec. Norm. Sup\'er. (4) \textbf{53}(2), 267--289 (2020)

\bibitem{Błocki2012}
B{\l}ocki, Z.: The {C}alabi--{Y}au theorem.
\newblock In: V.~Guedj (ed.) Complex Monge--Amp{\`e}re Equations and Geodesics
  in the Space of K{\"a}hler Metrics, pp. 201--227. Springer Berlin Heidelberg,
  Berlin, Heidelberg (2012)

\bibitem{BBEGZ10}
Boucksom, S., Eyssidieux, P., Guedj, V., Zeriahi, A.: Monge-{A}mp\`ere
  equations in big cohomology classes.
\newblock Acta Math. \textbf{205}(2), 199--262 (2010)

\bibitem{boucksom2017uniform}
Boucksom, S., Hisamoto, T., Jonsson, M.: Uniform {K}-stability,
  {D}uistermaat--{H}eckman measures and singularities of pairs.
\newblock Ann. Inst. Fourier (Grenoble) \textbf{67}, 743--841 (2017)

\bibitem{boucksom2019}
Boucksom, S., Hisamoto, T., Jonsson, M.: Uniform {K}-stability and asymptotics
  of energy functionals in {K}\"ahler geometry.
\newblock J. Eur. Math. Soc. (JEMS) \textbf{21}, 2905--2944 (2019)

\bibitem{BoucksomJonsson2025}
Boucksom, S., Jonsson, M.: Measures of finite energy in pluripotential theory:
  a synthetic approach.
\newblock In: Convex and complex: perspectives on positivity in geometry,
  \emph{Contemp. Math.}, vol. 810, pp. 159--208. Amer. Math. Soc., Providence,
  RI (2025)

\bibitem{chen2000lower}
Chen, X.: On the lower bound of the {M}abuchi energy and its application.
\newblock Int. Math. Res. Not. \textbf{12}, 607--623 (2000)

\bibitem{Chen2000JDG}
Chen, X.: The space of {K}\"ahler metrics.
\newblock J. Differential Geom. \textbf{56}(2), 189--234 (2000)

\bibitem{ChenCheng}
Chen, X., Cheng, J.: On the constant scalar curvature {K}\"ahler metrics
  ({I})---{A} priori estimates.
\newblock J. Amer. Math. Soc. \textbf{34}(4), 909--936 (2021)

\bibitem{ChenChengII}
Chen, X., Cheng, J.: On the constant scalar curvature {K}\"ahler metrics
  ({II})---{E}xistence results.
\newblock J. Amer. Math. Soc. \textbf{34}(4), 937--1009 (2021)

\bibitem{Darvas2}
Darvas, T.: The {M}abuchi geometry of finite energy classes.
\newblock Adv. Math. \textbf{285}, 182--219 (2015)

\bibitem{DarvasRubinstein}
Darvas, T., Rubinstein, Y.A.: Tian's properness conjectures and {F}insler
  geometry of the space of {K}\"ahler metrics.
\newblock J. Amer. Math. Soc. \textbf{30}(2), 347--387 (2017)

\bibitem{datar2020coupled}
Datar, V.V., Pingali, V.P.: On coupled constant scalar curvature {K}\"ahler
  metrics.
\newblock J. Symplectic Geom. \textbf{18}(4), 961--994 (2020)

\bibitem{DDN22}
Deruelle, A., Di~Nezza, E.: Uniform estimates for csc{K} metrics.
\newblock Ann. Fac. Sci. Toulouse Math. (6) \textbf{31}(3), 975--993 (2022)

\bibitem{Dervan2016}
Dervan, R.: Uniform stability of twisted constant scalar curvature {K}\"ahler
  metrics.
\newblock Int. Math. Res. Not. IMRN (15), 4728--4783 (2016)

\bibitem{Nezza2016}
Di~Nezza, E.: Finite pluricomplex energy measures.
\newblock Potential Anal. \textbf{44}(1), 155--167 (2016)

\bibitem{Dinew2009}
Dinew, S.a.: Uniqueness in {\exomega}.
\newblock J. Funct. Anal. \textbf{256}(7), 2113--2122 (2009)

\bibitem{Donaldson1997Fields}
Donaldson, S.K.: Remarks on gauge theory, complex geometry and {$4$}-manifold
  topology.
\newblock In: Fields {M}edallists' lectures, \emph{World Sci. Ser. 20th Century
  Math.}, vol.~5, pp. 384--403. World Sci. Publ., River Edge, NJ (1997)

\bibitem{donaldson2002scalar}
Donaldson, S.K.: Scalar curvature and stability of toric varieties.
\newblock J. Differential Geom. \textbf{62}, 289--349 (2002)

\bibitem{DouglisNirenberg1955}
Douglis, A., Nirenberg, L.: Interior estimates for elliptic systems of partial
  differential equations.
\newblock Comm. Pure Appl. Math. \textbf{8}, 503--538 (1955)

\bibitem{fujiki1992moduli}
Fujiki, A.: Moduli space of polarized algebraic manifolds and {K}{\"a}hler
  metrics.
\newblock Sugaku expositions \textbf{5}(2), 173--191 (1992)

\bibitem{fujita2024coupleddingstabilityyautiandonaldson}
Fujita, K., Hashimoto, Y.: On the coupled {D}ing stability and the
  {Y}au--{T}ian--{D}onaldson correspondence for {F}ano manifolds (2024).
\newblock Preprint, arXiv: 2412.04028

\bibitem{futaki2026kenergycoupledconstantscalar}
Futaki, A., Shi, J.: K-energy for the coupled constant scalar curvature
  {K}\"{a}hler equation, {I}: {S}lope formula and semistability (2026).
\newblock Preprint, arXiv: 2610.34145

\bibitem{futaki2026kenergycoupledconstantscalar3}
Futaki, A., Shi{\noopsort{b}}, J.: K-energy for the coupled constant scalar
  curvature {K}\"{a}hler equation, {III}: {A} priori estimates and existence
  results.
\newblock to appear

\bibitem{Gauduchon2010}
Gauduchon, P.: {Calabi}'s extremal metrics: an elementary introduction (2010).
\newblock Manuscript

\bibitem{GZ05}
Guedj, V., Zeriahi, A.: Intrinsic capacities on compact {K}\"ahler manifolds.
\newblock J. Geom. Anal. \textbf{15}(4), 607--639 (2005)

\bibitem{GZ07}
Guedj, V., Zeriahi, A.: The weighted {M}onge-{A}mp\`ere energy of
  quasiplurisubharmonic functions.
\newblock J. Funct. Anal. \textbf{250}(2), 442--482 (2007)

\bibitem{GZ17}
Guedj, V., Zeriahi, A.: Degenerate complex {M}onge-{A}mp\`ere equations,
  \emph{EMS Tracts in Mathematics}, vol.~26.
\newblock European Mathematical Society (EMS), Z\"urich (2017)

\bibitem{hallam2023stabilityweightedextremalmanifolds}
Hallam, M.: Stability of weighted extremal manifolds through blowups (2023).
\newblock Preprint arXiv:2309.02279

\bibitem{He2019Calabi}
He, W.: On {C}alabi's extremal metric and properness.
\newblock Trans. Amer. Math. Soc. \textbf{372}(8), 5595--5619 (2019)

\bibitem{hisamoto2020stabilitycoercivitytoricpolarizations}
Hisamoto, T.: Stability and coercivity for toric polarizations (2020).
\newblock Preprint arXiv:1610.07998

\bibitem{hultgren2019coupled}
Hultgren, J., Witt~Nystr{\"o}m, D.: Coupled {K}{\"a}hler--{E}instein metrics.
\newblock Internat. Math. Res. Notices \textbf{2019}(21), 6765--6796 (2019)

\bibitem{Kolodziej98}
Ko{\l}odziej, S.: The complex {M}onge-{A}mp\`ere equation.
\newblock Acta Math. \textbf{180}(1), 69--117 (1998)

\bibitem{Kolodziej08}
Ko{\l}odziej, S.: H\"older continuity of solutions to the complex
  {M}onge-{A}mp\`ere equation with the right-hand side in {$L^p$}: the case of
  compact {K}\"ahler manifolds.
\newblock Math. Ann. \textbf{342}(2), 379--386 (2008)

\bibitem{LeBrunSimanca1994}
LeBrun, C., Simanca, S.R.: Extremal {K}\"ahler metrics and complex deformation
  theory.
\newblock Geom. Funct. Anal. \textbf{4}(3), 298--336 (1994)

\bibitem{lempert2013geodesics}
Lempert, L., Vivas, L.: Geodesics in the space of {K}\"ahler metrics.
\newblock Duke Math. J. \textbf{162}(7), 1369--1381 (2013)

\bibitem{Li2022Invent}
Li, C.: {$G$}-uniform stability and {K}\"ahler-{E}instein metrics on {F}ano
  varieties.
\newblock Invent. Math. \textbf{227}(2), 661--744 (2022)

\bibitem{Lichnerowicz1958}
Lichnerowicz, A.: Transformations analytiques et isom\'etries d'une
  vari\'et\'e{} k\"ahl\'erienne compacte.
\newblock C. R. Acad. Sci. Paris \textbf{247}, 855--857 (1958)

\bibitem{Mabuchi1987}
Mabuchi, T.: Some symplectic geometry on compact {K}\"ahler manifolds. {I}.
\newblock Osaka J. Math. \textbf{24}(2), 227--252 (1987)

\bibitem{Matsushima1957}
Matsushima, Y.: Sur la structure du groupe d'hom\'eomorphismes analytiques
  d'une certaine vari\'et\'e{} k\"ahl\'erienne.
\newblock Nagoya Math. J. \textbf{11}, 145--150 (1957)

\bibitem{Murach2008}
Murach, A.A.: Douglis-{N}irenberg elliptic systems in the refined scale of
  spaces on a closed manifold.
\newblock Methods Funct. Anal. Topology \textbf{14}(2), 142--158 (2008)

\bibitem{Sem92}
Semmes, S.: Complex {M}onge-{A}mpère and symplectic manifolds.
\newblock American Journal of Mathematics \textbf{114}(3), 495--550 (1992)

\bibitem{sjostrom2018k}
Sj{\"o}str{\"o}m~Dyrefelt, Z.: K-semistability of csc{K} manifolds with
  transcendental cohomology class.
\newblock J. Geom. Anal. \textbf{28}, 2927--2960 (2018)

\bibitem{sjostrom2020IMRN}
Sj\"ostr\"om~Dyrefelt, Z.: On {K}-polystability of csc{K} manifolds with
  transcendental cohomology class.
\newblock Int. Math. Res. Not. IMRN (9), 2769--2817 (2020).
\newblock With an appendix by Ruadha\'i\ Dervan

\bibitem{székelyhidi2006extremalmetricskstabilityphd}
Székelyhidi, G.: Extremal metrics and k-stability (phd thesis) (2006).
\newblock Preprint arXiv:0611002

\bibitem{Tian1994}
Tian, G.: The {$K$}-energy on hypersurfaces and stability.
\newblock Comm. Anal. Geom. \textbf{2}(2), 239--265 (1994)

\bibitem{Tian2000}
Tian, G.: Canonical metrics in {K}\"ahler geometry.
\newblock Lectures in Mathematics ETH Z\"urich. Birkh\"auser Verlag, Basel
  (2000)

\bibitem{trusiani2026solutionyautiandonaldsonconjecturespecial}
Trusiani, A.: A solution to the {Y}au-{T}ian-{D}onaldson {C}onjecture through
  {S}pecial {F}ujita {A}pproximations (2026).
\newblock Preprint, arXiv:2605.30063

\bibitem{XuKstabilitybook}
Xu, C.: K-stability of Fano Varieties.
\newblock New Mathematical Monographs. Cambridge University Press (2025)

\end{thebibliography}
\end{document}